\documentclass[a4paper, 11pt]{article} 
\usepackage[a4paper, left=3cm,top=3cm,right=3cm,bottom=3cm]{geometry}
\usepackage[T1]{fontenc}
\usepackage[utf8]{inputenc}
\usepackage[colorlinks,linkcolor=blue,citecolor=blue,urlcolor=blue]{hyperref}
\usepackage{authblk}
\usepackage{comment}
\usepackage{subfiles}

\usepackage[english]{babel}
\usepackage{amsthm,amsmath,amsfonts,amssymb,mathabx}
\usepackage[numbers]{natbib}
\usepackage[colorlinks,linkcolor=blue,citecolor=blue,urlcolor=blue]{hyperref}
\usepackage{thmtools}
\usepackage{graphicx}
\usepackage{subcaption}

\usepackage{algorithm}
\usepackage{algpseudocode}
\usepackage{enumitem}

\theoremstyle{plain}
\newtheorem{theorem}{Theorem}[section]
\newtheorem{lemma}[theorem]{Lemma}

\theoremstyle{definition}
\newtheorem{definition}[theorem]{Definition}
\newtheorem{remark}[theorem]{Remark}

\newtheorem{assumption}[theorem]{Assumption}

\def\bs{\boldsymbol}

\def\leqst{\leq_{\rm st}}
\def\leqlr{\leq_{\rm lr}}

\def\tp{\text{TP}_2}
\def\mtp{\text{MTP}_2}

\def\1{\mathbf{1}}

\def\Ex{\mathbb{E}}

\def\R{\mathbb{R}}

\def\N{\mathbb{N}}

\def\Q{\bs{Q}}

\def\x{\bs{x}}
\def\X{\bs{X}}
\def\y{\bs{y}}

\def\z{\bs{z}}

\def\FF{{\cal F}}
\def\GG{{\cal G}}

\def\PP{{\cal P}}

\def\XX{{\cal X}}
\def\YY{{\cal Y}}

\def\bea{\begin{eqnarray*}}
\def\eea{\end{eqnarray*}}
\def\be{\begin{equation}}
\def\ee{\end{equation}}
\def\bean{\begin{eqnarray}}
\def\eean{\end{eqnarray}}
\def\barr{\begin{array}}
\def\earr{\end{array}}
\def\bdes{\begin{description}}
\def\edes{\end{description}}

\def\hat{\widehat}

\def\argmax{\mathop{\rm arg\,max}}
\def\argmin{\mathop{\rm arg\,min}}

\def\interior{{\rm int}}
\def\conv{\mathop{\rm conv}\nolimits}

\def\dom{\mathop{\rm dom}\nolimits}

\def\supp{{\rm supp}}

\def\Unif{{\rm Unif}}

\def\LCM{\mathop{\rm LCM}\nolimits}

\title{Maximum Likelihood Estimation of a Likelihood Ratio Ordered Family of Log-Concave Distributions}
\author{Philip A. Stange and Lutz Dümbgen}
\affil{University of Bern}

\begin{document}

\maketitle
\begin{abstract}
Imposing a nonparametric shape constraint such as log-concavity has proven to be a useful regularization technique and a powerful alternative to classical smoothness constraints in density estimation.
Building on this idea, we study the problem of estimating the conditional distributions $\mathcal{L}(Y \mid X = x)$ of a real response $Y$, given a covariate $X \in \mathcal{X} \subset \mathbb{R}$, under the assumptions that 1) these conditional distributions have log-concave densities and 2) are isotonic in $x$ with respect to the likelihood ratio order.
Our approach follows the maximum likelihood (Kullback-Leibler minimization) paradigm, under which we study the existence and uniqueness of the maximum likelihood estimator. In particular, the log-concavity constraint is essential to guarantee boundedness of the likelihood function.
The estimator can be computed via a variant of the pool-adjacent-violators algorithm. We evaluate its predictive performance, in terms of the continuous ranked probability score, and compare it with other isotonic distributional regression approaches. To enable this comparison, we also discuss interpolation procedures that preserve both the likelihood ratio order and log-concavity.

\noindent
\\
\textit{Keywords}: Log-concave densities, likelihood ratio order, isotonic distributional regression, CRPS
\end{abstract}

\tableofcontents

\section{Introduction}
Consider a univariate regression setting, where we observe pairs $(X_1, Y_1), \ldots, (X_n, Y_n)$ in $\XX \times \R$ for some given subset $\XX \subset \R$. We assume that conditional on the covariates $X_1,\ldots,X_n$, the responses $Y_1,\ldots,Y_n$ are independent with conditional distribution $\mathcal{L}(Y_i \mid X_1,\ldots,X_n) =: Q_{X_i}$, where $(Q_x)_{x \in \XX}$ is an unknown family of distributions.
Estimating the full conditional distribution $Q_x = \mathcal{L}(Y \mid X = x)$, rather than just its mean or a specific regression functional, has become a central objective in modern statistics.
This \textit{distributional regression} perspective is essential whenever one is not only interested in the relationship between the covariates and the expected outcome, but rather in quantities that convey the uncertainty of the estimation or prediction, such as quantiles or tail behavior of the distributions. Therefore, distributional regression offers a much more detailed view on the otherwise hidden empirical characteristics and enables downstream tasks such as prediction intervals, risk quantification, and decision-making under uncertainty; see \cite{Klein2024} and \cite{Kneib2023} for recent reviews.

The approach of estimating the family $(Q_x)_{x \in \XX}$ under the sole assumption that the mapping $x \mapsto Q_x$ is isotonic (order-preserving or nondecreasing), with respect to some partial order on the space of probability measures, is called \textit{isotonic distributional regression} (IDR). It provides a flexible and tuning parameter-free approach to distributional regression.
In \cite{Henzi2021} and \cite{duembgen_moesching_2020} it is shown that it is possible to do this by using the usual stochastic order $\leqst$ as a partial order on the space of probability measures, where $Q_{x_1} \leqst Q_{x_2}$ means $Q_{x_1}((-\infty,y]) \geq Q_{x_2}((-\infty,y])$ for all $y \in \R$.

The likelihood ratio order $\leqlr$ is a further natural and well-studied partial order on the space of probability measures. Here, $Q_{x_1} \leqlr Q_{x_2}$ if there exist densities $f_{x_1}$ and $f_{x_2}$ with respect to some dominating measure such that $f_{x_2}/f_{x_1}$ is isotonic (nondecreasing) on $\{f_{x_1} + f_{x_2} > 0\}$.
In particular, the likelihood ratio order is a stronger partial order than the usual stochastic order and implies it, see \cite{shaked_shanthikumar}.
In the past, estimation of distributions under a likelihood ratio order constraint has been a frequent topic of interest, see \cite{DardanoniForcina1998}, \cite{Dykstra1995} and \cite{duembgen_moesching_2022b}.
Reference \cite{duembgen_moesching_2022b} uses an \textit{empirical maximum likelihood} approach under the likelihood ratio order. 
To make this approach possible, the authors establish in the companion paper \cite{duembgen_moesching_2022a} that the likelihood ratio order, which is classically defined for distributions with densities, extends naturally to general probability measures.
The resulting estimator assigns probability only to a finite superset of the observed data points and thus produces estimates with finite support.

In this paper we study distributional regression under two specific constraints on the family $(Q_x)_{x \in \XX}$ of conditional distributions $Q_x$:

The first is a \textit{monotonicity} constraint: the mapping $x \mapsto Q_x$ is \textit{isotonic with respect to the likelihood ratio order}, meaning $Q_{x_1} \leqlr Q_{x_2}$ whenever $x_1 \leq x_2$ for $x_1,x_2 \in \XX$.

The second is a \textit{shape} constraint: for each $x \in \mathcal{X}$, the distribution $Q_x$ is \textit{log-concave}, meaning that it has a density $f_x$  with respect to the Lebesgue measure satisfying
\[
f_x\!\left(\lambda y_1 + (1-\lambda) y_2\right) \geq f_x(y_1)^\lambda f_x(y_2)^{1-\lambda}
\]
for all $\lambda \in (0,1)$ and $y_1, y_2 \in \{ f_x > 0\}$.
Log-concavity is a flexible shape constraint that encompasses a wide variety of unimodal distributions, including the normal, Laplace, logistic, and uniform families. 

Note that it is only mildly restrictive to assume the existence of a Lebesgue density. In \cite[Definition~2.4]{saumard2014} the authors start with a density-free definition for log-concave distributions on $\R^d$, but establish in \cite[Theorem~2.7]{saumard2014} the existence of a log-concave density, if the affine hull of the support of the distribution is full dimensional. Following their definition, the distribution $Q_x$ is log-concave, if it either is an absolutely continuous measure with log-concave Lebesgue density $f_x$, or a Dirac measure. 
Note that including Dirac measures is necessary to make the family of log-concave distributions on $\R$ weakly closed. For a density-free notion of likelihood ratio order, see \cite[Theorem~2.1]{duembgen_moesching_2022a}.

We call a family $(f_x)_{x \in \mathcal{X}}$ of (Lebesgue) densities satisfying both constraints a \textit{log-concave likelihood ratio ordered} (LCLR) family.
A maximum likelihood estimator (MLE) for the class $\mathcal{F}$ of LCLR families indexed by $\mathcal{X}$ is a maximizer of the conditional log-likelihood
\begin{align}
\label{eq:LCLR.family}
    \frac{1}{n}\sum_{k=1}^n \log f_{X_k}(Y_k).
\end{align}
The paper makes the following contributions.

\begin{enumerate}
    \item \textbf{Existence of the MLE.}
    We show that existence of the MLE depends on the \textit{min-max closure} of the set of observations $\{(X_k,Y_k): 1 \leq k \leq n \}$ having at least two distinct response values in every row at an observed covariate (Theorem~\ref{thm:existence} and Lemma~\ref{lem:non_existence_MLE}). Moreover, we propose a well-defined IDR estimator for the case that no MLE exists.
    
    \item \textbf{Uniqueness and interpolation.}
    Non-uniqueness of the estimator between observed $X$-values is an inherent structural feature of isotonic distributional regression, shared by all existing IDR methods \cite{Henzi2023}, \cite{Henzi2021} and  \cite{duembgen_moesching_2022b}. We tackle this issue by developing and analyzing an interpolation procedure that extends the estimator from observed $X$-values to the full covariate domain $\XX$ while preserving log-concavity and the likelihood ratio order.

    \item \textbf{Computational solution.}
    We present a computational algorithm for the MLE based on a quadratic approximation of the objective function that leads to a least squares problem under bimonotonicity constraints. This can be solved by a variant of the pool-adjacent-violators algorithm (PAVA).

    \item \textbf{Empirical evaluation.}
    We assess the predictive performance of the LCLR estimator in terms of the continuous ranked probability score (CRPS) through simulations and two case studies, and compare it with other isotonic distributional regression approaches.
\end{enumerate}

The fundamental obstruction to a classical, fully nonparametric MLE under the likelihood ratio order alone is that the log-likelihood \eqref{eq:LCLR.family} is unbounded over the class of likelihood ratio-ordered families: one can concentrate mass near individual data points arbitrarily, causing the log-likelihood to diverge.
Log-concavity is a shape constraint that addresses this issue. It is sufficiently restrictive to yield a bounded likelihood and an MLE in the case described in item 1.
Moreover, log-concavity does not require the selection of any bandwidth or tuning parameter, preserving the fully data-driven character of the method. A number of basic properties of the estimator can be derived using arguments analogous to those in \cite{Rufibach2009} and \cite{R_logcondens} or are extensions of results therein.

Finally, we briefly discuss the connection to density estimation in the setting of independent observations $(X_1, Y_1), \ldots, (X_n, Y_n)$, each distributed according to $\mathcal{L}(X, Y)$, with joint density $(x, y) \mapsto f(x,y)$.
The authors of \cite{duembgen_moesching_2022a} show that the family $(f_x)_{x \in \XX}$ of conditional densities $f_x := f(\cdot \mid X = x)$ is isotonic with respect to the likelihood ratio order if and only if $f$ is \textit{totally positive of order~2} ($\mathrm{TP}_2$). Total positivity is a classical notion of positive dependence introduced in \cite{karlin1968}, where $f$ is called $\tp$ if for any real numbers $x_1 < x_2, y_1 < y_2$ it holds that
\[
f(x_1,y_2) f(x_2,y_1) \leq f(x_1,y_1) f(x_2,y_2). 
\]
The approach in the present paper translates to imposing a log-concavity constraint on the mapping $y \mapsto f(x,y)$ for fixed $x \in \XX$ to obtain an estimator via a classical maximum likelihood approach.
However, the aforementioned non-uniqueness and non-existence of the estimator without additional data-driven constraints on the support would still be considered as a drawback in traditional density estimation. 
Two recent papers that studied nonparametric density estimation of $\tp$ and multivariate $\tp$ ($\mtp$) functions introduced even stronger shape or smoothness constraints to overcome these obstacles.
In \cite{rigollet2020} the authors studied the problem of estimating a $\tp$ probability mass function on a fixed finite $2$-dimensional grid and a $\beta$-Hölder smooth $\tp$ density on the unit square $[0,1]^2$. The paper also follows a maximum likelihood approach and focuses on the minimax rate of convergence (in the squared Hellinger distance) for $\beta$-Hölder smooth $\tp$ densities.
A similar approach to ours was taken in \cite{robeva2021}, where the authors maximized a log-likelihood functional over the set of all densities $f:\R^d \to [0,\infty)$ such that $f$ is $\mtp$ and log-concave. If the observation pairs $(X, Y)$ have a joint density $f$ satisfying these properties, then the corresponding conditional densities $f_x$ are log-concave and likelihood ratio ordered. However, the log-concavity of $f_x$ does not, in general, imply the log-concavity of the joint density $f$, so the assumptions of \cite{robeva2021} are strictly more restrictive than those of the present paper. In fact, the assumptions in the aforementioned paper can be interpreted as a symmetrized counterpart to the assumptions in the present work.
Since our main goal is to develop an isotonic distributional regression approach, these stronger assumptions, especially the log-concavity assumption of the joint density of $(X,Y)$, would be too restrictive and rule out many natural regression scenarios in which the conditional shape of $f_x$ varies with $x$. Therefore, we target the conditional structure directly, without any constraint on the marginal distribution of $X$.

The rest of the paper is organized as follows.
Section~\ref{sec:MLE} addresses existence and uniqueness of the LCLR MLE and formulates the data-adaptive support restriction that is necessary for the LCLR IDR estimator. It also discusses a suitable interpolation procedure.
Section~\ref{sec:Comp.Aspects} presents the computational algorithm based on a version of the pool-adjacent-violators algorithm.
Section~\ref{sec:Comparison} contains a simulation and two case studies, one based on child growth chart data and the other on UK household food expenditure data.
The LCLR IDR estimator is compared with competing IDR methods in terms of their predictive performance, i.e. in terms of the CRPS, and quantile curves.

\newpage
\section{From MLE to IDR}
\label{sec:MLE}

\subsection{Existence and Uniqueness of the MLE}
\label{sec:MLE.exists}
%
Let $(X_1, Y_1), \ldots, (X_n, Y_n) \in \XX \times \R$, with given $\XX \subset \R$, be a set of observation pairs in the aforementioned univariate regression setting.
Let $ x_{1:\ell} := \{x_1,\ldots,x_{\ell}\}$ be the set of (increasingly) ordered unique $X$--values and $ y_{1:m} := \{y_1,\ldots,y_{m} \}$ be the set of ordered unique $Y$--values with $\ell := \ell(n) \leq n$ and $m := m(n) \leq n$. Write $[b] := \{1,\ldots ,b \}$ for integers $b \geq 1$, we denote the relative frequency of observing $(x_i,y_j)$ for $i \in [\ell]$ and $j \in [m]$ by 
\[
w_{i,j} := \frac{|\{k \in [n] \mid  (x_i,y_j) = (X_k,Y_k) \}|}{n} \in [0,1].
\]

\begin{definition}
    We say that a subset $M \subset \R^2$ is \textit{min-max closed} if $(x_1,y_1),(x_2,y_2) \in M$ implies that $(x_1,y_1) \wedge (x_2,y_2), (x_1,y_1)\vee(x_2,y_2) \in M$, where $\wedge$ and $\vee$ denote the component-wise minimum and maximum of two elements in $\R^2$, respectively. Furthermore, we call a set $M  \subset \R^2$ the \textit{min-max closure} of a finite set $A \subset \R^2$ if $M$ is the intersection of all min-max closed sets containing $A$. 
\end{definition}

We denote by $\mathcal{M}$ the min-max closure of the unique observations 
\[
\mathcal{D} := \left\{ (x_i,y_j) \mid  i \in [\ell], j \in [m], w_{i,j} > 0 \right\}
\]
for the underlying data set $(X_1,Y_1),\ldots,(X_n,Y_n)$. Moreover, we define 
\[
\mathcal{M}_{i} := \{ y_j \mid j \in [m], (x_i,y_j) \in \mathcal{M}\} \quad \text{for} \  i \in [\ell].
\]

\begin{definition}
    \label{def:LCMR}
    Let $\mathcal{A} \subset \R$ be an arbitrary set and $(f_x)_{x \in \mathcal{A}}$ be a family of upper semicontinuous (u.s.c.) functions $f_x: \R \to [0,\infty)$. Then $(f_x)_{x \in \mathcal{A}}$ is called a \textit{log-concave monotone ratio (LCMR) family} if  
    \begin{itemize}
    \item[1)] the ratio $f_{x_2}/f_{x_1}$ is an isotonic function on $\{f_{x_1} +  f_{x_2} > 0\}$ for any $x_1,x_2 \in \mathcal{A}$ with $x_1 \leq x_2$, 
    
    \item[2)] the function $f_x$ is log-concave for any $x \in \mathcal{A}$, meaning that for any $\lambda \in (0,1)$ and $y_1,y_2 \in \{ f_x > 0\}$ it holds that $f_x ( \lambda y_1 +(1-\lambda)y_2) \geq  f_x(y_1)^\lambda f_x(y_2)^{1-\lambda}$, and

    \item[3)] $|\{ f_x > 0\}| \geq 1$ for $x \in \mathcal{A}$.
\end{itemize}
    If each $f_x$ is a probability density, then $(f_x)_{x \in \mathcal{A}}$ is called a \textit{log-concave likelihood ratio ordered (LCLR) family} and we write the constraint in 1) as $f_{x_1} \leqlr f_{x_2}$.
\end{definition}

Denote by $\mathcal{F}$ the set of all LCLR families $(f_x)_{x \in \XX}$.
Unfortunately, the uniqueness of the maximizer of \eqref{eq:LCLR.family} over the set $\FF$, assuming that the maximizer exists, need not extend beyond observed covariates $ x_{1:\ell}$. 
The objective function depends only on the values of $x_{1:\ell}$ and the constraints are not strong enough to uniquely define $f_x$ for $x \in \XX \setminus x_{1:\ell}$. 
Indeed, in Section~\ref{sec:Interpolation} we will discuss different options to extend a LCLR family $(f_{x_i})_{i \in [\ell]}$ to a LCLR family $(f_x)_{x \in \XX}$.

\begin{theorem}
\label{thm:existence} 
    Assume that $|\mathcal{M}_i| > 1$ for all $i \in [\ell]$. There exists a unique maximizer $\hat f$ of
    \[
    \frac{1}{n}\sum_{k=1}^n \log f_{X_k}(Y_k)
    \]
    over the set 
    \[
    \mathcal{F}_\ell := \left\{ f := (f_{x_i})_{i \in [\ell]} \ \middle| \ f \ \text{is a LCLR family} \right\}.
    \]
\end{theorem}
The remaining part of this subsection is committed to proving the existence of the unique MLE $\hat f$ defined in Theorem~\ref{thm:existence}. Lemmas~\ref{lem:eq.OP} --~\ref{lem:convex.loss} give rise to the finite-dimensional reduction described in Remark~\ref{rem:finite.dim.problem}, which is at the very heart of Theorem~\ref{thm:existence} and the construction of the computational algorithm presented in Section~\ref{sec:Comp.Aspects}. Finally, Theorem~\ref{thm:MLE.characterization} gives an alternative characterization of the MLE. 

\begin{lemma}
\label{lem:min.max.structure}
    It holds that 
    \[
    \mathcal{M}
    = 
    \bigcup_{i \in [\ell]} \left\{ (x_i,y_j) \mid m_i \leq j \leq M_i\right\},
    \]
    where
    \begin{align*}
        m_i &:= \min \{j \in [m] \mid w_{i',j} > 0 \ \text{for some} \ i'  \geq i\}, \\ 
        M_i &:= \max \{j \in [m] \mid w_{i',j} > 0 \ \text{for some} \ i'  \leq i\}.
    \end{align*}
    Moreover, $m_i \leq M_i$ for $i \in [\ell]$, $1 = m_1 \leq \ldots \leq m_\ell$, $M_1 \leq \ldots \leq M_\ell =m$ and
    \[
    \mathcal{M}_i = \{y_j \mid m_i \leq j \leq M_i \}.
    \]
\end{lemma}

\begin{proof}
Denote the union on the right hand side by $\mathcal{R}$.
As in the proof of \cite[Lemma~1]{duembgen_moesching_2022b}, it follows that $(x_{i_1},y_{j_2}),(x_{i_2},y_{j_1}) \in \mathcal{D}$ with $i_1 \leq  i_2$ and $j_1 \leq j_2$ implies $(x_i,y_j) \in \mathcal{M}$ for $i_1\leq i\leq i_2,\ j_1\leq j\leq j_2$. This already yields $\mathcal{M} \supseteq \mathcal{R}$.

For the reverse inclusion it suffices to show that $\mathcal{R}$ is min-max closed, which is a direct consequence of the isotonicity of the vectors $(m_i)_{i \in [\ell]}$ and $(M_i)_{i \in [\ell]}$.
\end{proof}

\begin{remark}
    \label{rem:finite.loss}
    The log-likelihood \eqref{eq:LCLR.family} is finite for a family $f \in \FF_\ell$ if and only if $\mathcal{M}_i \subset \{ f_{x_i} > 0 \}$ for all $i \in [\ell]$. This follows by Lemma~\ref{lem:min.max.structure} and \cite[Lemma~1~a)]{duembgen_moesching_2022b}, since for $i,i' \in [\ell]$ and $y,y' \in \R$ with $i<i'$ and $y < y'$ it holds that
    \[
    f_{x_i}(y) f_{x_{i'}}(y') \geq f_{x_i}(y') f_{x_{i'}}(y)
    \]
    by the likelihood ratio order constraint in Definition~\ref{def:LCMR}~1).
\end{remark}

\begin{remark}
    \label{rem:log.constraints}
    Constraints 1) and 2) in Definition~\ref{def:LCMR} can equivalently be defined for the $\log$-densities $\varphi_x := \log f_x$ for $x \in \XX$, where $\varphi_x:\R \to [-\infty, \infty)$. Let $\dom (\varphi_{x}) := \{\varphi_{x} > -\infty \}$ be the domain of $\varphi_x$ and recall that it is an interval in $\R$.
    By \cite[Theorem~2.1]{duembgen_moesching_2022a}, the first constraint is equivalent to \textit{supermodularity} of the mapping $(x,y) \mapsto \varphi_x(y)$, meaning that for $x_1,x_2 \in \XX$ with $x_1 \leq x_2$ and $y_1,y_2 \in \R$ with $y_1 \leq y_2$ it holds that
    \[
    \varphi_{x_1}(y_1) + \varphi_{x_2}(y_2) \geq \varphi_{x_2}(y_1) + \varphi_{x_1}(y_2),
    \]
    or equivalently that $\varphi_{x_2} - \varphi_{x_1}$ is nondecreasing on $\dom (\varphi_{x_1}) \cup \dom (\varphi_{x_2})$.
    The second constraint means that $\varphi_x$ is a concave function.
\end{remark}

\begin{assumption}
\label{asm:minmax_closure}
    For the remainder of this subsection we assume $|\mathcal{M}_i| > 1$ for all $i \in [\ell]$.
\end{assumption} 

\begin{lemma}
\label{lem:eq.OP}
    Maximizing \eqref{eq:LCLR.family} over the set $\FF_\ell$ is equivalent to minimizing the loss function
    \begin{align*}
         \mathcal{L}(\varphi) := -\sum_{i=1}^{\ell} \sum_{j=1}^{m} w_{i,j} \left( \varphi_{x_i}(y_j) - \int_{\R}\exp\varphi_{x_i}(y) \, dy \right),
    \end{align*}
    with the convention $0 \cdot (-\infty) = 0$, over the set 
    \[
    \GG_\ell := \left\{ \varphi := (\varphi_{x_i})_{i \in [\ell]} \ \middle| \  \varphi_{x_i} : \R \to [-\infty, \infty) \ \text{and} \ \exp \varphi \ \text{is a LCMR family} \right\}.
    \]
\end{lemma}
\begin{proof}
    Let $\varphi \in \GG_\ell$ with $\mathcal{L}(\varphi) < \infty$. Then each function $\exp \varphi_{x_i}$ is integrable and by Remark~\ref{rem:finite.loss} it holds that $\mathcal{M}_i \subset \dom(\varphi_{x_i})$. Under Assumption~\ref{asm:minmax_closure}, the interior of $\dom(\varphi_{x_i})$ is nonempty by concavity of $\varphi_{x_i}$,
    whence $0 < \int \exp \varphi_{x_i}(y) \, dy < \infty$ for all $i \in [\ell]$. 
    
    We can now follow the ideas in \cite[Theorem 3.1]{silverman1982}.
    If we add a constant term $c_{x_i} \in \R$ to the function $\varphi_{x_i}$ for $i \in [\ell]$, then this does not affect the imposed shape constraints, whence $\varphi + c = (\varphi_{x_i} + c_{x_i})_{i \in [\ell]} \in \GG_\ell$. Consequently, we can take $c_{x_i} = -\log \int_\R \exp \varphi_{x_i} (y) \, dy$ for $i \in [\ell]$, implying
    \[
    \mathcal{L}(\varphi + c) = \mathcal{L}(\varphi) + \sum_{i=1}^{\ell} w_{i,+} \left( 1 - \int_{\R} \exp\varphi_{x_i}(y) \, dy
     + \ \log\int_{\R}\exp\varphi_{x_i}(y) \, dy \right) \leq \mathcal{L}(\varphi),
    \]
    where $w_{i, +} := \sum_{j=1}^{m} w_{i, j}$ is positive for $i \in [\ell]$. Equality holds only if $\int_{\R}\exp \varphi_{x_i}(y)\, dy = 1$ for all $i \in [\ell]$, since $t-\log t \geq 1$ for $t>0$ with equality only if $t=1$. 
\end{proof}

\begin{lemma}
    \label{lem:MLE.support}
    If $\varphi = (\varphi_{x_i})_{i \in [\ell]}$ is a minimizer of $\mathcal{L}$ over $\GG_\ell$, then it holds for $i \in [\ell]$ that
    \[
    \dom(\varphi_{x_i}) = [\min \mathcal{M}_i, \max \mathcal{M}_i].
    \]
    Moreover, $\varphi_{x_i}$ is piecewise linear on $[\min \mathcal{M}_i, \max \mathcal{M}_i]$ with possible changes of slope only at the points in $\mathcal{M}_i$.
\end{lemma}
\begin{proof}
    Let $\varphi \in \GG_\ell$ with $\mathcal{L}(\varphi) < \infty$. Then each function $\exp \varphi_{x_i}$ is integrable and by Remark~\ref{rem:finite.loss} it holds that $\mathcal{M}_i \subset \dom(\varphi_{x_i})$. The latter implies by concavity and upper semicontinuity of $\varphi_{x_i}$ that
    \[
    \conv(\mathcal{M}_i) = [\min \mathcal{M}_i, \max \mathcal{M}_i] \subseteq \dom(\varphi_{x_i}).
    \]

    Assume now that $[\min \mathcal{M}_i, \max \mathcal{M}_i] \neq \dom(\varphi_{x_i})$. Define $\tilde \varphi = (\tilde \varphi_{x_i})_{i \in [\ell]}$ by $\tilde \varphi_{x_i}(y) = \varphi_{x_i}(y) + \log \1_{[\min \mathcal{M}_i, \max \mathcal{M}_i]}(y)$ and note that $\tilde \varphi \in \GG_\ell$. 
    Indeed, by Lemma~\ref{lem:min.max.structure}, the vectors $(m_i)_{i \in [\ell]}$ and $(M_i)_{i \in [\ell]}$ are nondecreasing so the truncated family still satisfies 1) in Definition~\ref{def:LCMR}.
    Defining the set 
    \[
    N_i = \dom(\varphi_{x_i}) \setminus [\min \mathcal{M}_i, \max \mathcal{M}_i],
    \]
    it follows that
    \[
    \mathcal{L}(\tilde \varphi) = \mathcal{L}(\varphi) - \sum_{i=1}^{\ell} w_{i,+} \int_{N_i} \exp(\varphi_{x_i}(y)) \, dy  \leq \mathcal{L}(\varphi)
    \]
    with equality if and only if $N_i$ is a Lebesgue--null set for $i \in [\ell]$, by continuity of the functions $ \varphi_{x_i}$ on its domain.

    For the second claim, define $\tilde \varphi = (\tilde \varphi_{x_i})_{i \in [\ell]}$ to be the family of functions such that $\tilde \varphi_{x_i}(y) = \varphi_{x_i}(y)$ for $y \in \mathcal{M}_i$ and linear between successive elements in $\mathcal{M}_i$. Then $\tilde \varphi_{x_i}$ is again concave for each $i \in [\ell]$ and the family $\exp \tilde \varphi$ is likelihood ratio ordered. 
    To see that the likelihood ratio order is preserved, it suffices by the first part to note that for $y_j,y_{j+1} \in \dom(\varphi_{x_{i}}) \cap \dom(\varphi_{x_{i'}})$ with $1 \leq i < i' \leq \ell$ and $y_j \leq y < y' \leq y_{j+1}$,
        \begin{align*}
        0 &\leq \varphi_{x_{i'}} (y_{j+1}) - \varphi_{x_i}(y_{j+1}) - \varphi_{x_{i'}} (y_j) + \varphi_{x_i}(y_j)
    \end{align*}
    implies that
    \begin{align*}
        0 
        &\leq \frac{y' - y}{y_{j+1}-y_j} (\varphi_{x_{i'}} (y_{j+1}) - \varphi_{x_i}(y_{j+1}) - \varphi_{x_{i'}} (y_j) + \varphi_{x_i}(y_j)) \\
        &= \tilde \varphi_{x_{i'}} (y') - \tilde \varphi_{x_i}(y') - \tilde \varphi_{x_{i'}} (y) + \tilde \varphi_{x_i}(y).
    \end{align*}
    By concavity of $\varphi_{x_i}$ we have $\tilde \varphi_{x_i} \leq \varphi_{x_i}$ for all $i \in [\ell]$. Consequently,
    \[
    \mathcal{L}(\tilde \varphi)  = \mathcal{L}(\varphi) - \sum_{i=1}^{\ell} w_{i,+}\int_{\R}  \left(  \exp(\varphi_{x_i}(y)) - \exp(\tilde \varphi_{x_i}(y)) \right) \, dy  \leq \mathcal{L} (\varphi)
    \]
    with equality only if $\tilde \varphi = \varphi$ by strict monotonicity of the exponential function.
\end{proof}

    \begin{figure}[htbp]
        \includegraphics[width=0.8\textwidth]{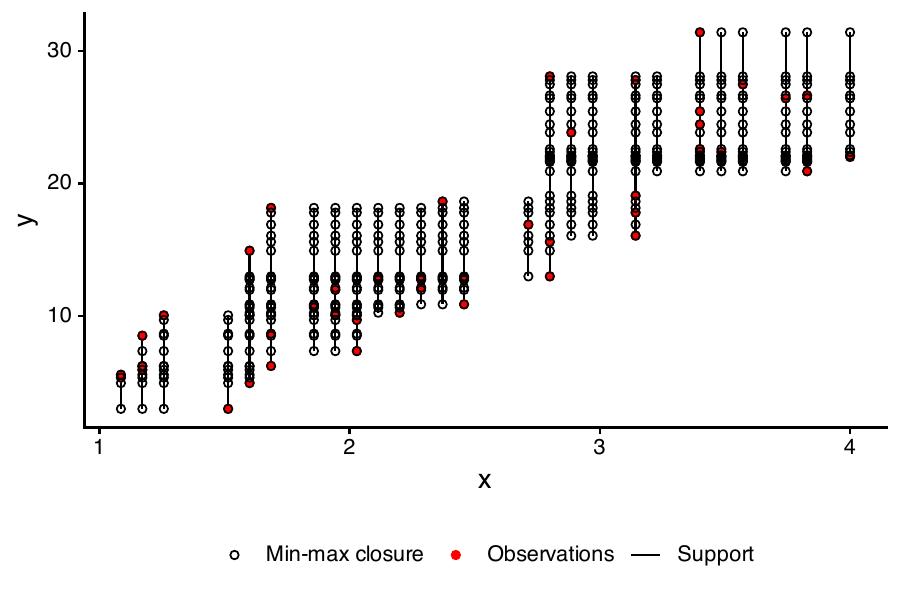}
        \centering
        \caption{Illustration of an underlying data set consisting of $50$ observations $(X,Y)$, with $\ell = 35$ and $m = 50$. The red points represent the set of unique observations  $\mathcal{D}$, while the black circles indicate its min-max closure $\mathcal{M}$. For each fixed $x_i$, the vertical segments are defined by the corresponding $y$--coordinates in the set $\mathcal{M}_i$, which indicate the locations where the slope of $\varphi_{x_i}$ may change. The vertical black lines represent the domain $[\min \mathcal{M}_i, \max \mathcal{M}_i]$ of $\varphi_{x_i}$.} 
        \label{fig:support_exp}
    \end{figure}

\begin{remark}[Finite-dimensional parametrization]
    \label{rem:finite.dim.problem}
    By the previous Lemma~\ref{lem:MLE.support}, we see that it is sufficient to consider $\varphi \in \GG_\ell $  such that $\varphi_{x_i}$ is piecewise linear with possible changes of slope only at $\mathcal{M}_i$ and $ \dom(\varphi_{x_i}) = [\min \mathcal{M}_i, \max \mathcal{M}_i]$ in order to find a minimizer of $\mathcal{L}$. Figure~\ref{fig:support_exp} shows an example for $n = 50$ observations.
    This entails that the optimization problem of minimizing $\mathcal{L}$ over the set $\mathcal{G}_\ell$ can be reduced to a finite-dimensional optimization problem. Therefore, we will in the following refrain from working with the sets $\mathcal{M}$ and $\mathcal{M}_i$ and use instead the index sets
    \begin{align*}
        \mathcal{P} := \left\{(i,j) \in [\ell] \times [m] \mid  (x_i,y_j) \in \mathcal{M} \right\}, \  \mathcal{P}_i := \left\{j \in [m] \mid m_i \leq j \leq M_i \right\}, \ \mathcal{P}^o_i := \mathcal{P}_i \setminus \{ m_i \},
    \end{align*}
    where $m_i$ and $M_i$ for $i \in [\ell]$ are defined as in Lemma~\ref{lem:min.max.structure}. Note that $\mathcal{P}^o_i \neq  \emptyset$ for any $i \in [\ell]$ by Assumption~\ref{asm:minmax_closure}. 
    Let $\varphi = (\varphi_{x_i})_{i \in [\ell]}$ be a function in $\GG_\ell$ such that $\varphi_{x_i}$ is piecewise linear on $\dom(\varphi_{x_i}) = [\min \mathcal{M}_i, \max \mathcal{M}_i]$ with possible changes of slope only at $\mathcal{M}_i$. Then the family of functions $\varphi$ is uniquely determined by the vector 
    \begin{align*}
        \bs \varphi := \left( \varphi_{i,j} \right) \in \R^{\mathcal{P}} \quad \text{with} \quad  \varphi_{i,j} := \varphi_{x_i}(y_j)
    \end{align*}
    and it holds that $\exp \varphi$ is an LCMR family if and only if $\bs \varphi \in \Phi$, where 
    \[
    \Phi = \left\{\bs \varphi \in \R^{\mathcal{P}} \mid \bs \varphi \text{ satisfies 1') and 2')}\right\}
    \]
    with
    \begin{itemize}
        \item[1')] for every $(i,j-1),(i,j+1) \in \mathcal{P}$ it holds that $$\frac{\varphi_{i,j+1} -\varphi_{i,j}}{y_{j+1} - y_{j}} \leq \frac{\varphi_{i,j} -\varphi_{i,j-1}}{y_{j} - y_{j-1}},$$
        
        \item[2')] for every $(i+1,j),(i,j+1) \in \mathcal{P}$ it holds that $$\varphi_{i,j+1} -\varphi_{i,j} \leq \varphi_{i+1,j+1} -\varphi_{i+1,j}.$$
    \end{itemize}
    The fact that it suffices to consider adjacent indices in 2') follows by \cite[Lemma~1~c)]{duembgen_moesching_2022b}. The corresponding likelihood ratio inequalities for arbitrary real arguments then follow from linear interpolation and the monotonicity of the support endpoints.

    Conversely, we can construct a family $(\varphi_{x_i})_{i \in [\ell]} \in \GG_\ell$ from an element $\bs \varphi \in \Phi$ via linear interpolation by
    \begin{align*}
        \varphi_{x_i}(y) = 
        \begin{cases}
            \frac{y_{j} - y}{y_{j}-y_{j-1}} \varphi_{i,j-1} + \frac{y-y_{j-1}}{y_{j}-y_{j-1}}\varphi_{i,j} &,\ y \in [y_{j-1}, y_{j}] \ \text{for} \ j \in \mathcal{P}^o_i, \\
            -\infty &,\ \text{else}.
        \end{cases}
    \end{align*}
    
     Since $\Phi$ is defined by finitely many homogeneous linear inequalities, it is a closed convex polyhedral cone in the Euclidean space $\R^{\mathcal{P}}$ with inner product $$\langle \x, \y \rangle = \sum_{(i,j) \in \mathcal{P}} x_{i,j}y_{i,j}$$ and corresponding norm $\| \x\| = \langle \x, \x \rangle^{1/2}$. Note also that the integrals in the Lagrange term of the loss function $\mathcal{L}$ can in this case be written for each $i \in [\ell]$ as
    \begin{align*}
        \int_\R \exp \varphi_{x_i}(y) \ dy
        = \sum_{j \in \PP^o_i} (y_{j} - y_{j-1})\exp(\varphi_{i,j}) \frac{1-\exp(-(\varphi_{i,j} - \varphi_{i,j-1}))}{\varphi_{i,j} - \varphi_{i,j-1}},
    \end{align*}
    with the continuous extension of $u \mapsto (1-e^{-u})/u$ at $u=0$ by 1.

    To express the loss function $\mathcal{L}$ in a more compact way for the above reduction to a finite-dimensional problem, we utilize a function that was already studied in \cite{DuembgenMoeschingStraehl2021}:  
    Let $J: \R \times \R \to \R$ be the smooth and strictly convex function
    \begin{align*}
        J(r,s) := \int_0^1 \exp((1-t)r + t s) \, dt = \exp(s) \cdot 
        \begin{cases}
            (1 - \exp (-(s-r)))/(s-r) &, \ \text{if} \ r \neq s, \\
             1 &, \ \text{if} \ r = s.
        \end{cases}
    \end{align*}
    Defining $\delta_j := y_{j} - y_{j-1}$ for $2 \leq j \leq m$, we note that $\mathcal{L}(\varphi)$, for some $\varphi \in \GG_\ell$ as in Lemma~\ref{lem:MLE.support} with corresponding $\bs \varphi \in \Phi$, coincides with
    \begin{align*}
        L(\bs \varphi)
        := -\sum_{(i,j) \in \mathcal{P}} w_{i,j}  \varphi_{i,j} + \sum_{i=1}^{\ell} w_{i,+} \sum_{j \in \PP^o_i} \delta_j J(\varphi_{i,j-1},\varphi_{i,j}),
    \end{align*}
    defining the objective function $L:\R^\mathcal{P} \to \R$.
\end{remark}

\begin{lemma}
    \label{lem:convex.loss}
    The loss function $L$ is strictly convex on
    $\R^\mathcal{P}$. In particular, it is strictly convex
    on the closed convex cone $\Phi \subset \R^\mathcal{P}$.
\end{lemma}
\begin{proof}
    By strict convexity of the exponential function, for
    any $r,r',s,s' \in \R$ and $\lambda \in (0,1)$,
    \begin{align*}
        J(\lambda r + (1-\lambda) r', \lambda s + (1-\lambda) s') \leq \lambda J(r,s) + (1-\lambda)J(r',s'),
    \end{align*}
    with equality if and only if $(r,s) = (r',s')$.

    Since the first term in the definition of $L$ is linear
    and $w_{i,+}\delta_j > 0$ for all $i \in [\ell]$ and
    $j \in \mathcal{P}_i^o$, it follows that
    \begin{align*}
        L(\lambda \bs \phi + (1-\lambda)\bs \phi')
        \leq \lambda L(\bs \phi)
        + (1-\lambda)L(\bs \phi')
    \end{align*}
    for all $\bs \phi,\bs \phi' \in \R^\mathcal{P}$,
    with equality if and only if $(\phi_{i,j-1},\phi_{i,j}) = (\phi'_{i,j-1},\phi'_{i,j})$ for all $i \in [\ell]$ and $j \in \mathcal{P}_i^o$. Since $\mathcal{P}_i^o \neq \emptyset$ for every $i \in [\ell]$, we have
    \[
    \bigcup_{j \in \mathcal{P}_i^o} \{j-1,j\} = \mathcal{P}_i.
    \]
    Hence, equality holds if and only if $\bs \phi = \bs \phi'$, which proves strict convexity of $L$.
\end{proof}

\begin{proof}[Proof of Theorem~\ref{thm:existence}] 
    By Remark~\ref{rem:finite.dim.problem} it suffices to show that $L$ has a unique minimizer over the set $\Phi$ to prove the existence of a unique minimizer $\hat \varphi$ of $\mathcal{L}$ over the set $\GG_\ell$. The statement then follows by Lemma~\ref{lem:eq.OP} with the unique maximizer given by $\hat f = \exp \hat \varphi$.

    The function $\bs \varphi \mapsto L(\bs \varphi)$ is infinitely often differentiable and by Lemma~\ref{lem:convex.loss}, the existence of the minimizer follows if we can show that $L$ is coercive, meaning that 
    \[
    L(\bs \varphi) \to \infty, \ \text{if} \ \|\bs \varphi\| \to \infty.
    \]
    Let $\left( \bs{\varphi}^{k} \right)_{k \in \N}$ be a sequence of vectors in $\Phi$ with $\|\bs{\varphi}^{k}\| \to \infty$ as $k \to \infty$ and assume that $\left( L \left( \bs{\varphi}^{k}  \right)\right)_{k \in \N}$ is bounded. Taking
    \[
    \bs{u}^{k} := \bs{\varphi}^{k}/r_k \ \text{with} \ r_k := \| \bs{\varphi}^{k}\|
    \]
    we may assume without loss of generality that $\bs{u}^{k} \to \bs{u} \in \Phi$ with $\| \bs{u}\| = 1$. By Lemma~\ref{lem:convex.loss} we have for $t>0$ and sufficiently large $k \in \N$ that 
    \begin{align*}
        L(\bs{\varphi}^{k}) 
        &= L(t \bs{u}^{k} ) + (L(r_k \bs{u}^{k} ) - L(t\bs{u}^{k} )) \\
        &\geq L(t \bs{u}^{k} ) + (r_k - t)  \frac{\partial L(t \bs{u}^k)}{\partial t}.
    \end{align*}
    By continuity of $L$ and its derivative, we conclude that 
    \[
    \frac{\partial L(t \bs{u})}{\partial t} \leq 0 \quad  \text{for all} \ t >0.
    \]
    On the other hand, it holds
    \begin{align*}
        \frac{\partial L(t \bs u)}{\partial t} = -\sum_{(i,j) \in \mathcal{P}} w_{i,j} u_{i,j} 
        + \sum_{i=1}^{\ell} w_{i,+} \sum_{j \in \PP^o_i } \delta_j J'(tu_{i,j-1},tu_{i,j}),
    \end{align*}
    where 
    \begin{align*}
        \frac{d}{dt}J(tu_{i,j-1},tu_{i,j})
        = 
        \begin{cases}
            \frac{(tu_{i,j}-1)\exp (tu_{i,j}) -(tu_{i,j-1}-1)\exp (tu_{i,j-1}) }{t^2  (u_{i,j} - u_{i,j-1})}&, \ \text{if} \   u_{i,j} \neq u_{i,j-1}, \\
            u_{i,j}\exp (tu_{i,j}) &, \ \text{if} \   u_{i,j} = u_{i,j-1}.
        \end{cases}
    \end{align*}
    Considering the case $u_{i,j} \geq 0$, $u_{i,j-1} \geq 0$, we can also write
    \begin{align*}
        &\frac{(tu_{i,j}-1)\exp (tu_{i,j}) -(tu_{i,j-1}-1)\exp (tu_{i,j-1}) }{t^2  (u_{i,j} - u_{i,j-1})} \\
        &= \exp (tu_{i,j})  \frac{(tu_{i,j}-1) -(tu_{i,j-1}-1)\exp(-t(u_{i,j} - u_{i,j-1})) }{t^2(u_{i,j} - u_{i,j-1})},
    \end{align*}
    if $u_{i,j} \neq u_{i,j-1}$, so it is straightforward to check that
    \[
    \frac{d}{dt}J(tu_{i,j-1},tu_{i,j}) \xrightarrow[t \to \infty]{} 
    \begin{cases}
        0 &,\ \text{if} \ u_{i,j} \leq 0,  \ u_{i,j-1} \leq 0, \\
        \infty &,\ \text{else}.
    \end{cases}
    \]
    However, this implies that 
    \[
     \frac{\partial L(t \bs u)}{\partial t} \xrightarrow[t \to \infty]{} 
     \begin{cases}
     -\sum_{(i,j) \in \mathcal{P}} w_{i,j} u_{i,j} &, \ \text{if} \ \bs u \in (-\infty,0]^{\mathcal{P}}, \\
          
         \infty &, \ \text{else},
     \end{cases}
    \] 
    which already shows that $u_{i,j} = 0$, whenever $w_{i,j} > 0$. If $(i_1,j_2),(i_2,j_1) \in \{ (i,j) \in \mathcal{P} \mid u_{i,j} = 0\}$ with $i_1 < i_2$ and $j_1 < j_2$, then we have by
    \begin{align*}
        0 = u_{i_1,j_2} + u_{i_2,j_1} \leq u_{i_1,j_1} + u_{i_2,j_2}
    \end{align*}
    that $u_{i_1,j_1} = u_{i_2,j_2} = 0$. This means $\{ (i,j) \in \mathcal{P} \mid u_{i,j} = 0\}$ is min-max closed and contains $\{(i,j)\mid (x_i,y_j) \in \mathcal{D} \}$, whence it also contains $\mathcal{P} = \{(i,j)\mid (x_i,y_j) \in \mathcal{M} \}$.
    Consequently, $\bs{u} = \bs{0}$, which contradicts $\| \bs{u}\| = 1$.
    %

    The fact that the minimizer is unique results from the strict convexity of $L$ in Lemma~\ref{lem:convex.loss}.
\end{proof}

\begin{theorem}
    \label{thm:MLE.characterization}
    Let $\tilde \varphi \in \GG_\ell$ be such that $\tilde \varphi_{x_i}$ has domain $[\min \mathcal{M}_i, \max \mathcal{M}_i]$ and is piecewise linear with possible change of slope only on $\mathcal{M}_i$. Then, $\hat \varphi = \tilde \varphi$ if and only if for any family $\Delta = (\Delta_{x_i})_{i \in [\ell]}$ of real-valued functions such that $\exp( \tilde \varphi +t\Delta)$ is an LCMR family for some $t>0$,
    \begin{align*}
        \sum_{i=1}^\ell \sum_{j=1}^m w_{i,j} \Delta_{x_i}(y_j) \leq \sum_{i=1}^\ell w_{i,+} \left( \int_\R \Delta_{x_i}(y) \exp \tilde \varphi_{x_i} (y) \, dy \right). 
    \end{align*}
\end{theorem}

\begin{proof}
    Let $\hat \varphi$ be the unique minimizer of $\mathcal{L}$ over $\mathcal{G}_\ell$ and $\Delta$ be such that $\exp( \hat \varphi +t\Delta)$ is a LCMR family for some $t>0$. Then,
    \begin{align*}
        0& \leq \lim_{t \downarrow 0 } \frac{\mathcal{L}( \hat \varphi +t\Delta) - \mathcal{L}( \hat \varphi)}{t} \\
        &= -\sum_{i=1}^\ell \sum_{j=1}^m w_{i,j} \Delta_{x_i}(y_j) + \sum_{i=1}^\ell w_{i,+} \left( \lim_{t \downarrow 0 } \int_\R \frac{\exp(\hat \varphi_{x_i}(y) +t\Delta_{x_i}(y)) - \exp  \hat \varphi_{x_i}(y)}{t} \, dy \right) \\
        &= -\sum_{i=1}^\ell \sum_{j=1}^m w_{i,j} \Delta_{x_i}(y_j) + \sum_{i=1}^\ell w_{i,+} \left( \int_\R \Delta_{x_i}(y) \exp \hat \varphi_{x_i} (y) \, dy \right).
    \end{align*}
    
    For the other direction, let $\tilde \varphi$ be as described in the statement and note that $\mathcal{L}(\tilde \varphi) < \infty$. Define for $i \in [\ell]$ the real-valued functions
    \[
    \Delta_{x_i}(y) := (\hat \varphi_{x_i}(y) - \tilde \varphi_{x_i}(y)) \1_{[\min \mathcal{M}_i, \max \mathcal{M}_i]}(y).
    \]
    Then it holds for each $i \in [\ell]$ that
    \begin{align*}
        \int_\R \exp \hat \varphi_{x_i}(y) \, dy &=  \int_{\R} \exp \Delta_{x_i}(y) \exp \tilde \varphi_{x_i}(y)\, dy \\ 
        &\geq \int_{\R} (1 + \Delta_{x_i}(y)) \exp \tilde \varphi_{x_i}(y)\, dy \\
        &= \int_\R \exp \tilde \varphi_{x_i}(y) \, dy + \int_{\R} \Delta_{x_i}(y) \exp \tilde \varphi_{x_i}(y) \, dy,
    \end{align*}
    where we use $\exp(x) \geq 1+x$ for $x \in \R$.
    The family $\exp( \tilde \varphi +\Delta)$ with $\Delta := (\Delta_{x_i})_{i \in [\ell]}$ from above is an LCMR family and the assumption yields
    \begin{align*}
        \mathcal{L}(\hat \varphi) - \mathcal{L}( \tilde \varphi) &= \sum_{i=1}^\ell \sum_{j=1}^m w_{i,j} \left( \int_\R \exp \hat \varphi_{x_i}(y) \, dy - \int_\R \exp \tilde \varphi_{x_i}(y) \, dy - \left( \hat \varphi_{x_i} (y_j) - \tilde \varphi_{x_i}(y_j) \right)\right) \\
        &\geq \sum_{i=1}^\ell \sum_{j=1}^m w_{i,j} \left(  \int_\R \Delta_{x_i}(y)\exp \tilde \varphi_{x_i}(y) \, dy -  \Delta_{x_i} (y_j)   \right) \\
        &\geq 0.
    \end{align*}
    We conclude $\tilde \varphi = \hat \varphi$, since the minimizer of $\mathcal{L}$ over $\GG_\ell$ is unique.
\end{proof}

\begin{remark}[Distribution and quantile function]
    \label{rem:distribution.function}
    Let $\hat \varphi = (\hat \varphi_{x_i})_{i \in [\ell]}$ be the solution from Theorem~\ref{thm:existence} and $\hat f_{x_i} = \exp \hat \varphi_{x_i}$ the corresponding maximizer of \eqref{eq:LCLR.family} over $\FF_\ell$.
    
    Let $x_i$ for some $i \in [\ell]$ be fixed and define $\hat \varphi_{i,j} := \hat \varphi_{x_i}(y_{j})$ for $j \in [m]$ as well as $m_i = \min \mathcal{P}_i$ and $M_i = \max \mathcal{P}_i$. For the distribution function $\hat F_{x_i}$ of $ \hat f_{x_i}$ we have $\hat F_{x_i}(y) = 0$ for $y < y_{m_i}$ and $\hat F_{x_i}(y) = 1$ for $y > y_{M_i}$.
    Using the function $J$ from Remark~\ref{rem:finite.dim.problem}, we can write the distribution function for each $y \in [y_{m_i},y_{M_i}]$ with $y_{k-1} \leq y \leq  y_{k}$ for some $m_i < k \leq M_i$ as
    \begin{align*}
        \hat F_{x_i}(y) 
        &= \int_{-\infty}^{y_{k-1}} \exp \hat \varphi_{x_i}(z) \ dz + \int_{y_{k-1}}^y \exp \hat \varphi_{x_i}(z) \ dz\\
        &= \sum_{j=m_i + 1}^{k-1} \delta_j J(\hat \varphi_{i,j-1}, \hat \varphi_{i,j}) + \exp(\hat \varphi_{i,k-1}) \int_{y_{k-1}}^{y} \exp(\lambda(z) (\hat \varphi_{i,k} - \hat \varphi_{i,k-1})) \ dz \\
        &= \sum_{j=m_i + 1}^{k-1} \delta_j J(\hat \varphi_{i,j-1}, \hat \varphi_{i,j}) \\
        &\quad  + \exp(\hat \varphi_{i,k-1})
        \begin{cases}
            \delta_k( \exp(\lambda(y) (\hat \varphi_{i,k} - \hat \varphi_{i,k-1})) - 1 )/(\hat \varphi_{i,k} - \hat \varphi_{i,k-1}) &, \ \hat \varphi_{i,k} \neq \hat \varphi_{i,k-1} \\
           (y - y_{k-1}) &, \ \hat \varphi_{i,k} = \hat \varphi_{i,k-1},
        \end{cases} \\
        &= \sum_{j=m_i + 1}^{k-1} \delta_j J(\hat \varphi_{i,j-1}, \hat \varphi_{i,j}) + (y-y_{k-1})J(\hat \varphi_{i,k-1}, \hat \varphi_{i,k-1} + \lambda(y) (\hat \varphi_{i,k} - \hat \varphi_{i,k-1})),
    \end{align*}
    where $\lambda(y) := (y-y_{k-1})/(y_k -y_{k-1})$ for $y_{k-1} \leq y \leq y_k$. The latter sum is understood to vanish for the case $k = m_i + 1$.
    
    The quantile function is then for $\hat F_{x_i}(y_{k-1}) < \beta < \hat F_{x_i}(y_{k})$ given by 
    \begin{align*}
        \hat F^{-1}_{x_i}(\beta) = y_{k-1} + (y_k - y_{k-1})G^{-1}_{(\hat \varphi_{i,k} - \hat \varphi_{i,k-1})} \left( (\beta - \hat F_{x_i}(y_{k-1}))/(\hat F_{x_i}(y_{k}) - \hat F_{x_i}(y_{k-1})) \right),
    \end{align*}
    where 
    \[
    G^{-1}_\theta(u) = 
    \begin{cases}
        \log \left(1 + (e^\theta- 1)u \right)/\theta &, \ \theta \neq 0, \\
        u &, \ \theta = 0.
    \end{cases}
    \]
    See \cite{R_logcondens} for further computational details and a Taylor approximation for $ \theta \mapsto G^{-1}_\theta(u)$ with $u \in [0,1]$ fixed that is also used in the implementation when $|\theta|$ is close to zero.
\end{remark}

\subsection{Interpolation}
\label{sec:Interpolation}
Recall that the function $\LCM(h): \R \to [-\infty,\infty)$ is called the \textit{least concave majorant (LCM)} of a function $h:\R \to [-\infty,\infty)$ if it is the minimal concave function lying entirely above $h$. 
For completeness, we provide in Appendix~\ref{sec:LCM} several mostly elementary results regarding the LCM that we will use in the proofs below.


In the following let $f,g: \R \to [-\infty,\infty)$ be two concave, u.s.c. and strongly coercive functions with non-empty domains $\dom(f)$ and $\dom(g)$. Furthermore, assume $g-f$ is isotonic on $\dom(f) \cup \dom(g)$. 

\begin{lemma}
\label{lem:LCM_1}
Assume neither $f \leq  g$ nor $g \leq  f$ holds. Then there exist $a \in \dom(f)$ and $b \in \dom(g)$ with $a \leq b$ and $\alpha, \beta \in \R$ such that
    \begin{align}
    \label{eq:LCM}
        \LCM( \max(f,g))(x) = 
        \begin{cases}
         f(x)  &, \ x \leq  a, \\
        \alpha + \beta x &, \ x \in (a,b), \\
         g(x) &, \ x \geq b,
        \end{cases}
    \end{align}
    where $(a,b) = \{ \LCM( \max(f,g)) >  \max(f,g)\}$.

    If $a < b$, then $\beta = ( g(b) - f(a))/(b-a)$, $ f'(a-) \geq \beta \geq f'(a+)$ and $g'(b-) \geq \beta \geq  g'(b+)$. If $a = b$, then $ f'(a-) \geq  g'(a+)$.
\end{lemma}

\begin{proof}
    Define $h := \max(f,g)$ and $\varphi := \LCM(h)$. By the assumptions on $f$ and $g$, the points $a_o := \sup \{f > g \}$ and $b_o := \inf \{g > f \}$ are real-valued with $a_o \leq b_o$ and 
    \[
    h = \begin{cases}
        f &, \ \text{on} \ (-\infty ,a_o], \\
        g &, \ \text{on} \ [b_o, \infty).
    \end{cases}
    \]
    If $\varphi = h$ then \eqref{eq:LCM} holds with any $a=b \in [a_o,b_o]$ and $ f'(a-) \geq  g'(a+)$ follows by the concavity of $\varphi$.

    Assume that $h(x_o) < \varphi(x_o)$ for some $x_o \in \R$. By Lemma~\ref{lem:LCM_1d},
    \[
    \varphi(x_o) = \frac{b-x_o}{b-a} h(a) + \frac{x_o-a}{b-a} h(b)
    \]
    for suitable $a,b \in \dom(h)$ such that $a < x_o < b$. If $(h(a),h(b))$ was equal to $(f(a),f(b))$ or $(g(a),g(b))$, then concavity of $f$ and $g$ would imply $h(x_o) \geq \varphi(x_o)$. If $(h(a),h(b)) = (g(a),f(b))$, then $g(a)> f(a)$ and $g(b) < f(b)$ would contradict the isotonicity of $g-f$. Thus, $\varphi(x_o)$ equals
    \[
    \phi(x_o,a,b) := \frac{b-x_o}{b-a} f(a) + \frac{x_o-a}{b-a} g(b) = f(a) + \beta(x_o - a) = g(b) + \beta(x_o - b),
    \]
    where $\beta = (g(b) - f(a))/(b-a)$. Since $g-f$ is isotonic on $\dom(h)$, this implies that $g \leq f = \varphi$ on $(-\infty,a]$ and $f \leq g = \varphi$ on $[b,\infty)$. Furthermore, since $\varphi$ is concave and $[a,b]\ni x \mapsto \phi(x,a,b)$ is affine, we may conclude that
    \[
    \varphi(x) =
    \begin{cases}
        f(x) &, \ \text{if} \ x \leq a, \\
        \phi(x,a,b) &, \ \text{if} \ x \in (a,b], \\
        g(x) &, \ \text{if} \ x > b. 
    \end{cases}
    \]
    From this one can verify that
    \[
    \lim_{b' \to b\pm} \frac{\phi(x_o,a,b') - \phi(x_o,a,b)}{b'-b} = \frac{x_o-a}{b-a}(g'(b\pm) - \beta)
    \]
    and optimality of $b$ in the expression of $\varphi$ from Lemma~\ref{lem:LCM_1d} yields
    \[
    g'(b-) \geq \beta \geq g'(b+).
    \]
    With similar arguments it follows that 
    \[
    f'(a-) \geq \beta \geq f'(a+).
    \]
    
    On the other hand, assume that $\tilde \varphi: \R \to [-\infty,\infty)$ is a function satisfying the stated properties. Then, for arbitrary points $x < y$ such that $x \in [a,b]$ or $y \in [a,b]$,
    \[
    \tilde \varphi (y) - \tilde \varphi(x) = \int^y_x \tilde \varphi'(t) \, dt,
    \]
    where 
    \[
    \tilde \varphi'(t) =
    \begin{cases}
        f'(t) &, \ \text{if} \ t \leq a, \\
        \beta &, \ \text{if} \ t \in (a,b], \\
        g'(t) &, \ \text{if} \ t > b. 
    \end{cases}
    \]
    The assumptions on $f$ and $g$ imply that $\tilde \varphi'(t)$ is non-increasing with $f' \leq \tilde \varphi' \leq g'$, which yields $\tilde \varphi = h$ on $(-\infty,a] \cup [b, \infty)$. If $a =b$, this already shows $\tilde \varphi = \varphi$ and if $a < b$, it follows from concavity of $\varphi$ and affinity of $\tilde \varphi$ on $[a,b]$ that $h \leq \tilde \varphi \leq \varphi$, so $\varphi = \tilde \varphi$ by the minimality of $\varphi$.
\end{proof}

\begin{lemma}
    \label{lem:LCM_2}
    Let $\varphi_c := \LCM(\max(f,g+c))$ for $c \in \R$. Then $D := \conv(\dom(f) \cup \dom(g)) = \dom(\varphi_c)$ for any $c \in \R$. Moreover, for $c_1 < c_2$, the difference $\varphi_{c_2} - \varphi_{c_1}$ is isotonic on $D$ with values in $[0,c_2-c_1]$. Finally, we have the pointwise convergence
    \[
    \lim_{c \to -\infty} \varphi_c = f \quad \text{and} \quad \lim_{c \to \infty} (\varphi_c -c)= g.
    \]
\end{lemma}
\begin{proof}
    Define $h_c := \max(f,g+c)$. Since $\dom(h_c) = \dom(h_0)$, the claim $D = \dom(\varphi_c)$ follows by Lemma~\ref{lem:LCM_1d}.

    Let now $c_1 < c_2$. Since $\varphi_{c_2}$ and $\varphi_{c_1}+c_2 - c_1$ are concave functions with 
    \begin{align*}
        &\varphi_{c_2} \geq \max(f,g+c_2) \geq \max(f,g+c_1), \ \text{and}\\
        &\varphi_{c_1}+c_2 - c_1 \geq \max(f,g+c_1) +c_2 -c_1 \geq \max(f,g+c_2)
    \end{align*}
    it follows that $\varphi_{c_2} \geq \varphi_{c_1}$ and $\varphi_{c_2} \leq \varphi_{c_1} + c_2 - c_1$. Thus, $0 \leq \varphi_{c_2} - \varphi_{c_1} \leq c_2 - c_1$ on $D$.

    To show that $\varphi_{c_2} - \varphi_{c_1}$ is isotonic on $D$, it suffices by Remark~\ref{rem:LCM.derivatives} and Lemma~\ref{lem:LCM_1d} to show that 
    \begin{align*}
        h_{c_1}(b) - h_{c_1}(a) \leq h_{c_2}(b) - h_{c_2}(a)
    \end{align*}
    whenever $a < b$ such that $a \in \dom(h_0)$ or $b \in \dom(h_0)$. Note that for any $c \in \R$, there are three possibilities for the values of $h_c(a)$ and $h_c(b)$:
    \begin{align*}
        &P1(c): \ h_c(a) = f(a) \geq g(a) + c \quad \text{and} \quad h_c(b) = f(b) \geq g(b) + c. \\
        &P2(c): \ h_c(a) = f(a) \geq g(a) + c \quad \text{and} \quad h_c(b) = g(b) + c > f(b). \\
        &P3(c): \ h_c(a) = g(a) + c  > f(a) \quad \text{and} \quad h_c(b) = g(b) + c > f(b).
    \end{align*}
    Note that $h_c(a) = g(a) + c > f(a)$ and $h_c(b) = f(b) \geq g(b) + c$ is impossible, since it would imply that $g(a) -f(a) > -c \geq g(b) - f(b)$. The following table summarizes the values of $h_{c_2}(b) - h_{c_2}(a) - h_{c_1}(b) + h_{c_1}(a)$ for each configuration and yields the claim:
    \begin{center}
        \begin{tabular}{l||c|c|c}
          & $P1(c_2)$ & $P2(c_2)$ & $P3(c_2)$ \\
          \hline \hline
          $P1(c_1)$ & $0$ & $g(b) + c_2 - f(b) > 0$ & $g(b) - f(b) - g(a) + f(a) \geq 0$ \\ \hline 
          $P2(c_1)$ & impossible & $c_2 - c_1 > 0$ & $f(a) - g(a) - c_1 \geq 0$ \\ \hline
          $P3(c_1)$ & impossible & impossible & $0$ \\ 
        \end{tabular}
    \end{center}

    Let $l$ be an affine majorant of $f$. Because $g$ is strongly coercive, so is $g-l$. Thus, $M_l := \sup_{x \in \R} (g(x) - l(x)) \in \R$. This means $l$ is an affine majorant of $f$ and $g-M_l$, so $\varphi_c \leq l$ for any $c \leq -M_l$. Since $f$ is the pointwise infimum over its affine majorants, we conclude $\varphi_c \to f$ as $c \to -\infty$. The remaining claim follows by the same arguments applied to $g$ and $\varphi_c - c$, which is the LCM of $\max(f-c,g)$.
\end{proof}

\begin{theorem}
\label{thm:interpolation}
    Let $f_0$ and $f_1$ be u.s.c. log-concave densities with compact support and assume $f_0 \leq_{\text{lr}} f_1$, $f_0 \neq f_1$.
    For $t \in (0,1)$, define 
    \begin{align*}
        h_t := \max((1-t)f_0, tf_1 ), \quad \varphi_t := \LCM( \log h_t), \quad C_t := \int_\R \exp \varphi_t(x) \, dx.
    \end{align*}
    Then $0 < C_t < \infty$, and 
    \[
    f_t := \frac{\exp \varphi_t}{C_t}
    \]
    is a log-concave density. Moreover, for $0 \leq s < t \leq 1$, we have $f_s \leq_{\text{lr}} f_t$.
\end{theorem}
\begin{proof}
    The functions $\log f_0$ and $\log f_1$ are concave, u.s.c. and strongly coercive with non-empty domains. 
    If $(1-t)f_0 \leq  tf_1$ or $(1-t)f_0 \geq  tf_1$, the claim is trivial.
    Otherwise, the representation from Lemma~\ref{lem:LCM_1} immediately implies $C_t \in (0, \infty)$. Positivity is clear because $h_t$ is positive on a set of positive Lebesgue measure. Finiteness follows because $\varphi_t = \log h_t$ outside some interval $(a,b)$ and $f_0$ and $f_1$ are densities with integrable tails, while $\varphi_t$ is bounded on $(a,b)$ because it is affine on this bounded interval. Consequently, $f_t$ is a well-defined log-concave density.

    For the remaining part define $c(t) := \log(t/(1-t))$ and note that
    \[
    \varphi_t = \log(1-t) + \LCM(\max(\log f_0,\log f_1 + c(t))),
    \]
    since the LCM commutes with adding real-valued constants. By Lemma~\ref{lem:LCM_2} and strict isotonicity of $(0,1) \ni t \mapsto c(t)$ it follows that $\varphi_t - \log C_t - (\varphi_s - \log C_s)$ is isotonic on $\conv(\{f_0 > 0 \} \cup \{ f_1 > 0\})$. Consequently, $f_s \leqlr f_t$ for $0<s<t<1$.
    The claims $f_0 \leqlr f_t$ and $f_s \leqlr f_1$ for $s,t \in (0,1)$ follow from Lemma~\ref{lem:LCM_2} by taking the limits $s \to 0$ and $t \to 1$.
\end{proof}

\begin{theorem}
    \label{thm:interpolation_2}
    Let $f_0,f_1$ and $f_t$ for $t \in (0,1)$ be the functions from Theorem~\ref{thm:interpolation}.
    If $f$ is a log-concave density with $f_0 \leqlr f \leqlr f_1$ and 
    \[
    \int_\R x f(x) \, dx =  \int_\R x f_t(x) \, dx
    \]
    for some $t \in (0,1)$, then $f \leq_{\text{cx}} f_t$, where $\leq_{\text{cx}}$ is the convex order, that is 
    \[
     \int_\R \psi(x) f(x) \, dx \leq  \int_\R \psi(x) f_t(x) \, dx
    \]
    for all convex functions $\psi$ for which the integrals are well defined.
\end{theorem}

\begin{proof}
    For the function $f_t$ from Theorem~\ref{thm:interpolation} it holds that
    \[
    \log f_t = \varphi_t (x) - \log C_t= 
    \begin{cases}
    \log (1-t) - \log C_t + \varphi_0(x)  &, \ x \leq  a_t, \\
    \alpha_t - \log C_t + \beta_t x &, \ x \in (a_t,b_t), \\
    \log t - \log C_t + \varphi_1(x)  &, \ x \geq b_t,
    \end{cases}
    \]
    where $\varphi_0 = \log f_0$, $\varphi_1 = \log f_1$.
    Let $\varphi := \log f$. Then $f_0 \leqlr f \leqlr f_1$ implies that $\varphi'(x -) \geq \varphi'_0(x -)$ for $x \in (-\infty,a_t]$ and $\varphi'_1(x -) \geq \varphi'(x -)$ for $x \in [b_t,\infty)$, so there exists an $x_* \in [a_t,b_t]$ with
    \[
    \varphi'(x -) 
    \begin{cases}
        \geq \varphi_t'(x -) &, \text{for} \ x \in (-\infty,x_*], \\
        \leq \varphi_t'(x -) &, \text{for} \ x \in (x_*, \infty),
    \end{cases}
    \]
    since $\varphi_1'(b_t+) \leq \beta_t \leq \varphi_0'(a_t-)$ and $\varphi'(\cdot-)$ is nonincreasing.
    Hence, $\varphi - \varphi_t$ is nondecreasing on $ (-\infty,x_*] \cap \{f + f_t > 0\}$ and decreasing on $(x_*, \infty)\cap \{f + f_t > 0\}$, so $\{ f \geq f_t \}$ is an interval in $\{f + f_t > 0\}$. If $f \neq f_t$, equality of total masses prevents $f - f_t$ from having only one sign, so $a \in [-\infty, x_*)$ and $b \in (x_*, \infty]$ with at least one finite, where 
    \[
    a := \inf \{ f \geq f_t\} \quad \text{and} \quad b := \sup \{ f \geq f_t\}.
    \]
    To see that $a,b \in \R$, assume $b = \infty$. Then $(x-a)(f(x) -f_t(x)) \geq 0$ for $x \in \R$ with strict positivity on  $(-\infty,a)$, but this contradicts
    \[
    \int_\R (x-a)(f(x) - f_t(x)) \, dx = \int_\R x(f(x) - f_t(x)) \, dx - a \int_\R(f(x) - f_t(x)) \, dx = 0.
    \]
    A similar contradiction follows from assuming $a = - \infty$.
    Now, let $h$ be an arbitrary convex function and $l_{a,b}$ be the affine function through $(a,h(a))$ and $(b,h(b))$. By convexity, $h - l_{a,b} \leq 0$ on $(a,b)$ and $h - l_{a,b} \geq 0$ on $\R \setminus (a,b)$, whence
    \[
    \int_\R h(x) (f(x) - f_t(x)) \, dx =  \int_\R (h(x) - l_{a,b}(x)) (f(x) - f_t(x)) \, dx \leq 0.
    \]
\end{proof}

\begin{remark}
    \label{rem:interpolation.procedure}
    It remains to interpolate the obtained MLE 
    \[
    \hat f = ( \hat f_{x_i} )_{i \in [\ell]} \in \mathcal{F}_{\ell}
    \]
    from the previous subsection to an estimator $\tilde f = (\tilde f_{x})_{x \in \XX}$ with covariate values in the whole covariate space $\XX$ and $\tilde f_x = \hat f_x$ for $x \in \x_{1:\ell}$. Denote by $\tilde \varphi_x = \log \tilde f_x$ for $x \in \x_{1:\ell}$ the log-densities.
    Outside the interval $[x_1,x_{\ell}]$ this can be done by taking $\tilde \varphi_x = \tilde \varphi_{x_1}$, for $x \in \XX$ with $x < x_1$ and $\tilde \varphi_x = \tilde \varphi_{x_{\ell}}$, for $x \in \XX$ with $x > x_{\ell}$. For $x_i < x < x_{i+1}$, we take $\tilde \varphi_x := \tilde \varphi_{x_i}$, if $\tilde \varphi_{x_i} = \tilde \varphi_{x_{i+1}}$, and
    \begin{align}
        \label{eq:LCM_interpolation}
        \tilde \varphi_x := \LCM( \max(\log(1-t(x)) + \tilde \varphi_{x_i}, \log t(x) + \tilde \varphi_{x_{i+1}} ) ) -\log(C_x),
    \end{align}
    if $\tilde \varphi_{x_i} \neq \tilde \varphi_{x_{i+1}}$, where $t(x) := (x - x_i)/(x_{i+1} - x_i)$ and  $C_x > 0$ is a normalizing constant. 
    In fact, this interpolation corresponds to taking the closed convex hull of the hypographs of $ \log (1-t(x)) + \tilde \varphi_{x_i}$ and $\log t(x) + \tilde \varphi_{x_{i+1}} $ and translating the resulting hypograph vertically so that the exponential of its upper boundary integrates to one. Theorem~\ref{thm:interpolation} shows that the resulting family $\tilde f := (\exp \tilde \varphi_x)_{x \in \XX}$ is likelihood ratio ordered and each $\exp \tilde  \varphi_x$ is a log-concave density. 
    Moreover, if $x \in \XX$ is such that $x_i < x < x_{i+1}$ for some $i \in [\ell-1]$, then it holds by Lemma~\ref{lem:LCM_1} that the interpolated log-density $\tilde \varphi_x$ is piecewise linear with
    \[
    \dom(\tilde \varphi_x) = [\min \mathcal{M}_i, \max \mathcal{M}_{i+1}]
    \]
    and possible changes of slope only at points in $\mathcal{M}_i \cup \mathcal{M}_{i+1}$.
\end{remark}

\begin{remark}
    We briefly discuss two alternative interpolation methods.
    \begin{itemize}
        \item[1)]\label{rem:interpolation.product} 
        At first glance, linear interpolation of the log-densities $\varphi_x$ seems to be a natural alternative for extending a family $(\varphi_{x_i})_{i \in [\ell]} \in \GG_\ell$ to a family $(\varphi_x)_{x \in \XX}$ without violation of the constraints. Indeed, if $f_0$ and $f_1$ are log-concave densities, $\varphi_0 := \log f_0$, $\varphi_1 := \log f_1$ with $ \interior (\dom(\varphi_0) \cap \dom(\varphi_1)) \neq \emptyset$ and $f_0 \leqlr f_1$, then it is straightforward to check that for $t \in (0,1)$,
        \[
        f_t := \frac{\exp \varphi_t}{C_t} \quad 
        \text{with} \ \varphi_t :=  (1-t) \varphi_0 + t \varphi_1, \ C_t := \int_\R \exp \varphi_t(y) \, dy,
        \]
        is again a log-concave density and $f_s \leqlr f_t$ for $0<s<t<1$. Note that by Hölder's inequality,
        \begin{align*}
            \int_{\R} \exp \varphi_t(y)\ dy 
            \leq \left( \int_{\R} f_{0}(y) \ dy \right)^{1-t} \left( \int_{\R} f_{1}(y) \ dy \right)^{t} 
            = 1
        \end{align*}
        with equality if and only if $f_0 = f_1$ almost surely. The unnormalized interpolation $\exp \varphi_t$ generally does not integrate to one, so $C_t \neq 1$ unless $f_0 = f_1$.
        Note that $\dom(\varphi_t) = \dom(\varphi_0) \cap \dom(\varphi_1)$, which can be very small, and that the necessary normalization of the function $\exp \varphi_t$ might lead to spiking.

    \item[2)] \label{rem:interpolation.vincentization}
        It is clear that given two log-concave densities $f_0$, $f_1$ and some $t \in (0,1)$, the convex combination $(1-t)F_0 + t F_1$ of the corresponding distribution functions $F_0$, $F_1$ need not have a log-concave density. Alternatively, we could consider the convex combination $Q_{t} = (1-t)Q_0 + t Q_1$ of the quantile functions  (generalized inverses) $Q_i(u) = \inf\{ x \in \R \mid F_i(x) \geq u\}$, $u \in (0,1)$, for $i \in \{0,1\}$. Note that this is equivalent to taking the \textit{(constant speed) Wasserstein geodesic} between the probability measures $P_0$ and $P_1$ with densities $f_0$ and $f_1$, see \cite[Chapter~7]{Ambrosio2008}. Indeed, if $P_0$ and $P_1$ have finite $k$th moments, then we have for $t <s$,
        \begin{align*}
            W_k(P_s,P_t) 
            &= \min_{\mu \in \Pi(P_s,P_t)} \left( \int_{\R^2} |x-y|^k \, \mu (d(x,y)) \right)^{1/k} \\
            &= \left( \int_0^1 |Q_s(u) - Q_t(u)|^k \, du \right)^{1/k} \\
             &= \left( \int_0^1 |(t-s)(Q_0(u)-Q_1(u))|^k \, du \right)^{1/k} \\
             &= (s-t) W_k(P_0,P_1), 
        \end{align*}
        where $P_t$ is the probability measure with quantile function $(1-t)Q_0 + t Q_1$ and $\Pi(P_s,P_t)$ is the set of couplings.
        
        Under suitable regularity, the resulting quantile function $Q_t$ corresponds to a log-concave density $f_t$. This follows from \cite[Proposition~2.21]{saumard2014} and
        \[
        f_{t}(Q_{t}(u)) = \psi_{t}\left(f_0(Q_0(u)), f_1(Q_1(u))\right),
        \]
        where $\psi_t(x,y) = ((1-t)x^{-1} + t y^{-1})^{-1}$ is a concave function for $x,y > 0$.
        
        However, the following counterexample shows that if $f_0 \leqlr f_1$, then it does not necessarily follow that $f_0 \leqlr f_{1/2} \leqlr f_1$:
        Let $f_0(x) = 2(1+x)$, $x \in [-1,0]$, and $f_1(x) = 2(1-x)$, $x \in [0,1]$. The average of the quantile functions is given by $Q_{1/2}(u) = (\sqrt{u} - \sqrt{1-u})/2$ and the corresponding density is 
        \[
        f_{1/2}(x) = \left(Q_{1/2}'(F_{1/2}(x))\right)^{-1} = \frac{2(1-4x^2)}{\sqrt{2-4x^2}} \1_{[-1/2,1/2]}(x).
        \] 
        It follows that $(f_{1/2}/f_0)'(0-) = - 2^{-1/2} < 0$, so $f_{1/2}/f_0$ cannot be nondecreasing. 
    \end{itemize}
\end{remark}

\subsection{Constructing an IDR estimator}
\begin{lemma}
    \label{lem:non_existence_MLE}
    Assume that $|\mathcal{M}_i| = 1$ for some $i \in [\ell]$. Then there exists no maximizer of 
    \[
    \frac{1}{n}\sum_{k=1}^n \log f_{X_k}(Y_k)
    \]
    over the set $\FF_\ell$.
\end{lemma}

\begin{proof}
    Let $(m_i)_{i \in [\ell]}$ and $(M_i)_{i \in [\ell]}$ be the vectors from Lemma~\ref{lem:min.max.structure} and $y_1, \ldots, y_m$ be the ordered unique $Y$--observations. Define for $\varepsilon > 0$ and $i \in [\ell]$ the log-concave and u.s.c density
    \[
    f^{(\varepsilon)}_{{x_i}}(y) := (y_{M_i}-y_{m_i} + \varepsilon)^{-1} \1_{[y_{m_i}-\varepsilon/2, \ y_{M_i}+\varepsilon/2]}(y).
    \]
    Since $(m_i)_{i \in [\ell]}$ and $(M_i)_{i \in [\ell]}$ are isotonic, the family $(f^{(\varepsilon)}_{{x_i}})_{i \in [\ell]}$ is likelihood ratio ordered. 
    Moreover, 
    \[
    \frac{1}{n}\sum_{k=1}^n \log f^{(\varepsilon)}_{X_k}(Y_k) =  \sum_{i=1}^\ell -w_{i,+} \log(y_{M_i}-y_{m_i} + \varepsilon) > -\infty
    \]
    for each $\varepsilon > 0$. However, 
    \[
    -w_{i,+}\log(y_{M_i}-y_{m_i} + \varepsilon) = -w_{i,+}\log(\varepsilon) \xrightarrow[\varepsilon \to 0]{} \infty
    \]
    for each $i \in \{i \in [\ell] \mid |\mathcal{M}_i| = 1\}$, since $w_{i,+} > 0$ for all $i \in [\ell]$.
\end{proof}

\begin{remark}
    Let $\mathcal{M}_d$ be the set of probability measures $Q$ on $\R^d$ satisfying
    \[
    \int_{\R^d} \| x \| \, Q(dx) < \infty \quad \text{and} \quad Q(H) < 1 \ \text{for all affine hyperplanes} \ H \subset \R^d.
    \]
    In \cite[Theorem~2.2]{Duembgen_2011} it is shown that for $Q \in \mathcal{M}_d$ there exists a unique
    \[
    \psi(\cdot \mid Q) \in \argmax_{\phi \in \Phi} L(\phi,Q), \quad L(\phi,Q) := \int\phi \, dQ - \int e^{\phi(x)} \, dx, 
    \]
    where $\Phi$ is the set of all functions from $\R^d$ to $[-\infty,\infty)$ that are concave, u.s.c. and coercive.
    Let $\mathcal{P}_{d}$ denote the set of all log-concave probability measures with (Lebesgue) density and $d_{W,1}$ the $1$-Wasserstein metric. 
    It follows by Theorem~2.15 and Remark~2.16 in \cite{Duembgen_2011} that the mapping $\Psi: (\mathcal{M}_d,d_{\text{W},1}) \to (\mathcal{P}_{d},d_{\text{W},1})$, where $\Psi(Q)$ is the probability measure with $\Psi(Q)(dx) = \exp( \psi(x \mid Q)) \, dx$, is continuous.

    In the case $d=1$, the closures with respect to the Wasserstein-1 metric of the probability measure spaces $\mathcal{M}_1$ and $\mathcal{P}_1$ are given by
    \[
    \overline{\mathcal{M}}_1 = \mathcal{M}_1 \cup \{\delta_x: x \in \R \} \quad \text{and} \quad \overline{\mathcal{P}}_{1} = \mathcal{P}_{1} \cup \{\delta_x: x \in \R \}.
    \]
    In fact,
    \[
    \overline \Psi : (\overline{\mathcal{M}}_1,d_{\text{W},1}) \to (\overline{\mathcal{P}}_{1},d_{\text{W},1}), \ \overline \Psi(Q) := 
    \begin{cases}
        \Psi(Q) &, \ Q \in \mathcal{M}_1, \\
        \delta_x &, \ Q = \delta_x,
    \end{cases}
    \]
    is again a continuous mapping. To see this, let $(Q_n)_{n \in \N} \subset \mathcal{M}_1$ be a sequence with $d_{\text{W},1}(Q_n,\delta_x) \to 0$ as $n \to \infty$.
    Since $y \mapsto |y-x|$ is convex, we have by \cite[Remark~2.3]{Duembgen_2011}, 
    \[
    d_{\text{W},1}(\overline \Psi(Q_n),\overline \Psi(\delta_x)) = \int_\R |y-x| \, \Psi(Q_n)(dy) \leq \int_\R |y-x| \, Q_n(dy) = d_{\text{W},1}(Q_n,\delta_x) \xrightarrow[n \to \infty]{} 0.
    \]

    Thus, if Assumption~\ref{asm:minmax_closure} does not hold and there exists some $i \in [\ell]$ with $|\mathcal{M}_i| = 1$, it is the natural choice to estimate $Q_{x_i}$ by the Dirac measure $\delta_{y_j}$, if $y_j$ is the unique value in $\mathcal{M}_i$. 
    %
\end{remark}

\subsubsection*{Isotonic distributional regression under log-concavity and LR order constraints}

Let $\bs D_n$ be the sample of observation pairs in a univariate regression setting as described in the Introduction.
The maximum likelihood approach can be embedded into the isotonic distributional regression framework introduced in \cite{Henzi2021}. Let $\mathfrak{P}$ be the family of all log-concave distributions (including Dirac measures) equipped with the likelihood ratio order. For a scoring rule 
\[
S: \mathfrak{P} \times \R \to (-\infty,\infty],
\]
a family of distributions $\hat \Q = (\hat Q_1,\ldots,\hat Q_n)$ is called an S-based isotonic regression of $(Y_1,\ldots,Y_n) \in \R^n$ on $ (X_1,\ldots,X_n) \in \R^n$ (under the likelihood ratio order), if it is a minimizer of
\[
\ell_S(\Q) := n^{-1}\sum_{i=1}^n S(Q_i,Y_i) 
\]
over all families $\Q = (Q_1,\ldots,Q_n)$ that are ordered with respect to the likelihood ratio order, meaning $Q_i \leqlr Q_j$ if $X_i \leq X_j$. 
If $\{x_1,\ldots,x_\ell \}$ denote the ordered unique $X$--observations and $\{y_1,\ldots,y_m \}$ the ordered unique $Y$--observations, this is equivalent to minimizing
\[
\ell_S(\Q) := \sum_{i=1}^\ell \sum_{j=1}^m w_{i,j} S(Q_i,y_j),
\]
with convention $0 \cdot \infty = 0$,
over families $\Q = (Q_1,\ldots,Q_\ell)$ with $Q_i \leqlr Q_j$ if $i \leq j$ and the connection to Section~\ref{sec:MLE.exists} is immediate by choosing the scoring rule
\[
S(Q,y) :=
\begin{cases}
    - \log p(y) &,\ \text{if} \ Q \text{ has pmf } p, \\
    - \log f(y) &,\ \text{if} \ Q \text{ has density } f.
\end{cases}
\]
However, $S$ is in general not a proper scoring rule on $ \mathfrak{P}$ and the existence of a minimizer $\hat \Q$ of $\ell_S$ over the set of likelihood ratio ordered families $\Q$ depends on the min-max closure of the observations by Lemma~\ref{lem:non_existence_MLE}. 
A solution to both of these problems would be to require that, for $1 \leq i \leq \ell$, $Q_i$ belongs to the data-dependent set of probability measures
\[
\mathfrak{P}_{i} :=  \mathfrak{P}_i(\bs D_n) := \{Q \in \mathfrak{P} \mid \supp \, Q = [\min \mathcal{M}_{i},\max \mathcal{M}_{i}] \}.
\]
Indeed, $S$ is a proper scoring rule on each $\mathfrak{P}_i$ and there exists a unique minimizer $\hat \Q$ of $\ell_S$ over the set 
\begin{align*}
    \mathfrak{P}_{\uparrow}^{\ell} 
    &=\left\{ \Q = (Q_{1},\ldots,Q_{\ell}) \in \mathfrak{P}_1 \times \ldots\times \mathfrak{P}_\ell \ \middle| \   Q_{i} \leqlr Q_{j} \text{ if } i \leq j\right\} \\
    &= \left\{ \Q = (Q_{1},\ldots,Q_{\ell}) \in \mathfrak{P}^{\ell}  \ \middle| \  Q_{i} \leqlr Q_{j} \text{ if } i \leq j, \ \supp \, Q_{i}  = [\min \mathcal{M}_{i},\max \mathcal{M}_{i}]\right\},
\end{align*}
where $Q_{i} \leqlr Q_{j}$ is meant as in \cite[Theorem~2.1]{duembgen_moesching_2022a}.
We call $\hat \Q$ the LCLR (log-concave likelihood ratio ordered) IDR estimator. 
To compute $\hat \Q$, we split the data set into $\bs D_n = (\bs D_n \setminus \bs E_n) \cup \bs E_n$ with 
\[
\bs E_n = \{ (X_k,Y_k)_{1 \leq k \leq n} \mid X_k = x_i \ \text{with} \ |\mathcal{M}_i| = 1 \ \text{for some} \ i \in [\ell]\}.
\]
For the observations in the data set $\bs D_n \setminus \bs E_n$, there exists a unique MLE $\hat f$ as shown in Theorem~\ref{thm:existence}. 
We take $\hat Q_i := \hat Q_{x_i}$ as the probability measure corresponding to the probability density $\hat f_{x_i}$, if $X_k = x_i$ for some $(X_k,Y_k) \not \in \bs E_n$. Otherwise, there must be some $(X_k,Y_k) \in \bs E_n$ with $X_k = x_i$ and we take $\hat Q_i := \delta_{Y_k}$. 
The resulting family $\hat \Q$ is indeed an element in $\mathfrak{P}_{\uparrow}^{\ell}$ by Lemma~\ref{lem:min.max.structure}.
Note that $\hat \Q$ coincides with the minimizer of $\ell_S$ over the set
\[
\left\{ \Q = (Q_{1},\ldots,Q_{\ell}) \in \mathfrak{P}^{\ell}  \ \middle| \  Q_{i} \leqlr Q_{j} \text{ if } i \leq j\right\},
\]
if the latter exists. 

\begin{remark}
    It remains to extend the family $(Q_{x_i})_{ i \in [\ell]}$  to a family $(Q_{x})_{x \in \XX}$. Although Theorem~\ref{thm:interpolation} is not explicitly formulated to include Dirac measures, the interpolation procedure described in Remark~\ref{rem:interpolation.procedure} extends to this case by representing a Dirac measure $Q_{x_i} = \delta_{y_j}$ for some $i \in [\ell]$ and $j \in [m]$ by the function
    \[
    f_{x_i}(y) := \1_{ \{y_j \}}(y) = 
    \begin{cases}
        1 &, \ \text{if} \ y = y_j, \\
        0 &, \ \text{if} \ y \neq y_j.
    \end{cases}
    \]
    Indeed, the function $\log f_{x_i}$ is concave, u.s.c. and strongly coercive with non-empty domain, so that Lemmas~\ref{lem:LCM_1}~and~\ref{lem:LCM_2} remain applicable. Whenever the two distributions to be interpolated are distinct, the domain of $\varphi_t$ is a non-degenerate compact interval, whence \(0<C_t<\infty\). The likelihood ratio ordering of the interpolated densities follows as in the proof of Theorem~\ref{thm:interpolation}, while the ordering with respect to possible Dirac measures follows from the ordering of the supports. If the two distributions coincide, we take the constant interpolation.
\end{remark}

\newpage
\section{Computational Aspects}
\label{sec:Comp.Aspects}
In this section we discuss the computation of the unique minimizer
\begin{align*}
    \argmin_{\bs \varphi \in \Phi} L(\bs \varphi) \quad  \text{with} \ 
    L(\bs \varphi) := -\sum_{(i,j) \in \mathcal{P}} w_{i,j}  \varphi_{i,j} + \sum_{i=1}^{\ell} w_{i,+} \sum_{j \in \PP^o_i} \delta_j J(\varphi_{i,j-1},\varphi_{i,j}),
\end{align*}
introduced in Remark~\ref{rem:finite.dim.problem}. An important observation is that both constraints in Remark~\ref{rem:log.constraints} on the log-family $\varphi$ are second-order constraints. This means that if the corresponding map $\widebar{\varphi}: (x,y) \mapsto \varphi_{x}(y)$ is twice differentiable in both arguments, then the supermodularity constraint can be written as $(\partial^2 \widebar{\varphi} / \partial x \partial y)(x,y) \geq 0 $ and the concavity constraint as $(\partial^2 \widebar{\varphi} / \partial y^2)(x,y) \leq 0 $ for all $(x,y) \in \XX \times \R$.
In the finite-dimensional setting of Remark~\ref{rem:finite.dim.problem} this translates as follows.

For $i \in [\ell]$, denote by $m_i$ and $M_i$ the indices from Lemma~\ref{lem:min.max.structure}, and define the index set 
\begin{align*}
    \mathcal{P}^o 
    := \bigcup_{i \in [\ell]} \{(i,j) \mid j \in \PP^o_i \} 
    =\mathcal{P} \setminus \{ m_i \mid i \in [\ell] \}.
\end{align*}
For $\y = (y_j) \in \R^{m}$ fixed and $\delta_j := y_{j} - y_{j-1}$ for $2 \leq  j \leq m$, define the linear bijection $T: \R^{\mathcal{P}} \to  \R^{\mathcal{P}}$ for $\bs \varphi = \left( \varphi_{i,j} \right) \in \R^{\mathcal{P}}$ by 
\[
T(\bs{\varphi})_{i,j} := 
\begin{cases}
    \frac{\varphi_{i,j} - \varphi_{i,j-1}}{\delta_j} &,\ \text{if} \  m_i < j \leq M_i, \\
\varphi_{i,j} &, \ \text{if} \  j=m_i.
\end{cases}
\]
For $\bs \theta = T(\bs{\varphi})$, the intercept vector $\bs \theta^{(1)} := (\theta_{1,m_1},\ldots,\theta_{\ell,m_{\ell}}) \in \R^{\ell}$ represents a free vertical shift, i.e. it can be chosen so that each density integrates to one. This normalization preserves the log-concavity and likelihood ratio order constraints. The constraints 1') and 2') in Remark~\ref{rem:finite.dim.problem} can be summarized as $\bs \theta^{(2)} \in \R_{\uparrow \downarrow}^{\mathcal{P}^o}$, where
\[
\bs \theta^{(2)} :=  \left( 
\theta_{i,j}\right)_{(i,j) \in \mathcal{P}^o}
\]
is a slope vector and $\R_{\uparrow \downarrow}^{\mathcal{P}^o}$ denotes the set of all bimonotone vectors, meaning all vectors $(\theta_{i,j})_{(i,j) \in \mathcal{P}^o} \in \R^{\mathcal{P}^o}$ with
\begin{align*}
    \theta_{i+1,j} &\geq \theta_{i,j} \quad , \ \text{if} \ (i,j),(i+1,j) \in \mathcal{P}^o, \\
    \theta_{i,j+1} &\leq \theta_{i,j} \quad , \ \text{if} \ (i,j),(i,j+1) \in \mathcal{P}^o.
\end{align*}
We denote by $\Theta$ the set of all $\bs \theta = (\bs \theta^{(1)},\bs \theta^{(2)}) \in \R^\PP$ with $\bs \theta^{(1)} \in \R^\ell$ and $\bs \theta^{(2)} \in \R_{\uparrow \downarrow}^{\mathcal{P}^o}$.
With this reparameterization, we have $L(\bs \varphi) = \tilde{L}(\bs \theta)$, where $\tilde{L}: \R^{\mathcal{P}} \to \R$ is defined by
\begin{align*}
    \tilde{L}(\bs \theta) 
    :=& \ \sum_{i=1}^{\ell} \left( -\sum_{j = m_i}^{M_i} \overline{w}_{i,j} \theta_{i,j} 
    + \exp \left( \theta_{i,m_i} \right) \overline{w}_{i,m_i} \sum_{j = m_i+1}^{M_i} \delta_j J\left( S_{i,j-1}, S_{i,j}\right) \right),
\end{align*}
with the weights
\[
\overline{w}_{i,j} := 
\begin{cases}
    \delta_j \sum_{ k = j}^{M_i} w_{i,k} &, \ \text{if} \ m_i < j \leq M_i,\\
     w_{i,+}  &, \ \text{if} \ j = m_i,
\end{cases}
\]
and the partial sums
\[
S_{i,j} := 
\begin{cases}
    \sum_{k=m_i +1}^j \delta_k\theta_{i,k} &, \ \text{if} \ m_i < j \leq M_i,\\
    0  &, \ \text{if} \ j = m_i.
\end{cases}
\]

We are looking for a minimizer of $\tilde{L}$ over all $\bs \theta \in \Theta$. Write, 
\begin{equation}
    \label{eq:abbrev.part.deriv.}
    \partial^{(1)}_{i,j}(\bs \theta) :=  \frac{\partial }{\partial \theta_{i,j}} \tilde{L}(\bs \theta)
    \quad \text{and} \quad 
    \partial^{(2)}_{i,j}(\bs \theta) :=  \frac{\partial^2 }{\partial \theta^2_{i,j}} \tilde{L}(\bs \theta)
\end{equation}
for the first- and diagonal second-order partial derivatives of $\tilde{L}$.
For a given $\bs \theta \in \R^\mathcal{P} $, we can approximate $\tilde{L}(\x)$ for $\x \in \R^\mathcal{P}$ near $\bs \theta$ by the (diagonal) quadratic approximation
\begin{align*}
    \x \mapsto \ &\tilde{L}(\bs \theta) + \langle \nabla  \tilde{L}(\bs \theta), \x - \bs \theta \rangle + \frac{1}{2} \sum_{(i,j) \in \mathcal{P}}  \partial^{(2)}_{i,j} (\bs \theta) (x_{i,j} - \theta_{i,j})^2 \\
    &= \tilde{L}(\bs \theta) - \langle \nabla  \tilde{L}(\bs \theta), \bs \theta \rangle + \frac{1}{2} \sum_{(i,j) \in \mathcal{P}}  \partial^{(2)}_{i,j} (\bs \theta)(x_{i,j}^2 - 2 x_{i,j} \gamma_{i,j}(\bs \theta) + \theta_{i,j}^2) \\
    &= c(\bs \theta) + \frac{1}{2} \sum_{(i,j) \in \mathcal{P}}  \partial^{(2)}_{i,j} (\bs \theta)(x_{i,j} - \gamma_{i,j}(\bs \theta))^2 \\
    &= c(\bs \theta) + \frac{1}{2} \sum_{i=1}^{\ell}  \partial^{(2)}_{i,m_i} (\bs \theta)(x_{i,m_i} - \gamma_{i,m_i}(\bs \theta))^2 + \frac{1}{2} \sum_{(i,j) \in \mathcal{P}^o}  \partial^{(2)}_{i,j} (\bs \theta)(x_{i,j} - \gamma_{i,j}(\bs \theta))^2
    ,
\end{align*}
where the second equality follows by completing the square with
\[
\gamma_{i,j}(\bs \theta) := \theta_{i,j} - \partial^{(2)}_{i,j}(\bs \theta)^{-1} \partial^{(1)}_{i,j}(\bs \theta)
\]
and
\[
c(\bs \theta) := \tilde{L}(\bs \theta) - \frac{1}{2}\langle \nabla  \tilde{L}(\bs \theta), \bs \theta \rangle + \frac{1}{2} \sum_{(i,j) \in \mathcal{P}} \partial^{(1)}_{i,j}(\bs \theta) \gamma_{i,j} (\bs \theta) = \tilde{L}(\bs \theta) - \sum_{(i,j) \in \mathcal{P}} \frac{ \left( \partial^{(1)}_{i,j}(\bs \theta) \right)^2}{2 \partial^{(2)}_{i,j}(\bs \theta)}.
\]
In Section~\ref{sec:partial.derivatives} we develop explicit formulae for these partial derivatives. The expressions also show that the diagonal second-order partial derivatives of $\tilde{L}$ are always positive.
This approximation of $\tilde{ L}$ in $\bs \theta$ is minimized for $x_{i,m_i} = \gamma_{i,m_i}(\bs \theta)$ for $i \in [\ell]$, and $(x_{i,j})_{(i,j) \in \PP^o}$ being the minimizer of
\begin{align*}
    (x_{i,j})_{(i,j) \in \PP^o} \mapsto \sum_{(i,j) \in \mathcal{P}^o}  \partial^{(2)}_{i,j} (\bs \theta)(x_{i,j} - \gamma_{i,j}(\bs \theta))^2
\end{align*}
over the set $\R_{\uparrow \downarrow}^{\PP^o}$. This minimizer can be computed using a generalization of the procedure in \cite{BeranDuembgen2010} to the case in which $\mathcal P^o$ is not a full rectangle.
For completeness, we outline the algorithm in Section~\ref{sec:BiRegAlg}.
Furthermore, see \cite[Appendix]{duembgen_moesching_2022b} for theoretical results on minimizing convex functions via (diagonal) quadratic approximations.

For a fixed underlying data set and linear bijection $T: \R^{\mathcal{P}} \to  \R^{\mathcal{P}}$, we can use $\Theta = T(\Phi), \bs \theta = T(\bs \varphi)$ and $\tilde L = L \circ T^{-1}$ to show that for arbitrary $\bs \varphi' \in \R^\mathcal{P}$ and $ \bs \theta' = T(\bs \varphi')$,
\[
\langle \nabla \tilde L(\bs \theta), \bs \theta - \bs \theta' \rangle = \langle \nabla L(\bs \varphi), \bs \varphi - \bs \varphi' \rangle.
\]
The function $\Psi(\bs \varphi) := T^{-1}(\bs \theta_*(T(\bs \varphi)))$ with
\begin{align*}
    \bs \theta_*(\bs \theta) := \argmin_{\x \in \Theta} \sum_{(i,j) \in \mathcal{P}}  \partial^{(2)}_{i,j} (\bs \theta)(x_{i,j} - \gamma_{i,j}(\bs \theta))^2 \quad, \ \text{for} \ \theta \in \Theta,
\end{align*}
and the related value 
\[
\delta(\bs \theta) := \langle \nabla \tilde L(\bs \theta), \bs \theta - \bs \theta_*(\bs \theta) \rangle
\]
have some useful properties, summarized in \cite[Lemma~2]{duembgen_moesching_2022b}, that are straightforward to verify in the present setting. They motivate the final algorithm, outlined in Algorithm~\ref{alg:DistReg}, which stops when the value $\delta(\bs \theta^{(s)})$ of the $s$th iteration is not larger than some predefined stopping criterion $\delta_0 > 0$.
Numerical experiments suggest that normalizing the iterates $\bs \theta^{(s)}$ after each iteration improves numerical performance. By normalization, we mean choosing $\bs \theta^{(s)}$ such that $\bs \varphi^{(s)} := T^{-1}(\bs \theta^{(s)})$ is the unique family of piecewise linear concave log-densities with the given slopes and unit integrals. Indeed, for a fixed slope vector, changing the intercept vector is only a vertical shift and choosing the shift so the density integrates to one also minimizes the objective.

\begin{algorithm}[H]
\caption{\textsc{LCLRDistReg}}
\label{alg:DistReg}
\begin{algorithmic}[1]
  \State Initialize: $\bs \theta \gets \bs \theta^{(0)}$
  \State $\delta \gets \infty$
  \While{$\delta > \delta_0$}
    \State $(\bs \eta, \delta) \gets (\bs \theta_*(\bs \theta), \langle \nabla \tilde L(\bs \theta), \bs \theta - \bs \theta_*(\bs \theta))$
    \State $\rho \gets \delta$
    \While{$\tilde L (\bs \eta) > \tilde L (\bs \theta) $}
        \State $(\bs \eta, \rho) \gets (2^{-1}(\bs \eta + \bs \theta), 2^{-1} \rho)$
    \EndWhile
    \State $t_* \gets \min \left(1,2^{-1} \rho/\left( \rho - \tilde L (\bs \theta) + \tilde L (\bs \eta) \right) \right)$
    \State $\bs \theta \gets (1-t_*) \bs \theta + t_* \bs \eta$
    \State $\bs \theta \gets$ normalized $\bs \theta$
  \EndWhile
  \State \Return approximate minimizer $\bs \varphi = T^{-1} (\bs \theta)$ of $L$
\end{algorithmic}
\end{algorithm}

\newpage

\section{Numerical Experiments and Comparison}
\label{sec:Comparison}
In this section we compare the predictive performance of our method with two established isotonic distributional regression (IDR) methods. Let $\Q^\text{EMP}$ be the family of empirical estimates, where $Q_x^\text{EMP}$ is the empirical distribution of responses having exactly $X=x$. We denote by $\Q^{\text{ST}}$ the estimate that is obtained by IDR under the usual stochastic order (ST) developed in \cite{Henzi2021, duembgen_moesching_2020}, by $\Q^{\text{LR}}$ the one under likelihood ratio order (LR) developed in \cite{duembgen_moesching_2022b} and by $\Q^{\text{LCLR}}$ the estimator proposed here. Furthermore, we denote by
\[
\tilde{\Q} \in \left\{\Q^{\text{EMP}},\Q^{\text{ST}},\Q^{\text{LR}}, \Q^{\text{LCLR}} \right\},
\]
an estimate from any of the four IDR methods to be compared.

\begin{remark}[Interpolation]
    Note that the estimates $Q_x^{\text{EMP}}, Q_x^{\text{ST}}$ and $Q_x^{\text{LR}}$ are discrete distributions and only uniquely defined on the set of $X$--observations $x_{1:\ell}$. To obtain the complete families $\Q^{\text{EMP}}, \Q^{\text{ST}}$ and $\Q^{\text{LR}}$, the authors in \cite{Henzi2021} and \cite{duembgen_moesching_2022b} used linear interpolation of the distribution functions with constant extrapolation, which is not an option for our approach due to the log-concavity constraint, so we need the interpolation scheme in Section~\ref{sec:Interpolation}.
\end{remark}

\subsection{Simulation Study}
\label{subsec:simulation.study}
Let $\XX = [1,4]$ and $(Q_x)_{x \in \XX} = (\text{Gamma}(a(x),b(x)))_{x \in \XX}$ be a family of Gamma distributions with densities
\begin{align*}
    f_x(y) = \frac{b(x)^{-a(x)}}{\Gamma(a(x))}y^{a(x)-1} \exp \left( \frac{-y}{b(x)}\right), \quad y >0,
\end{align*}
where the shape and scale functions $a,b:\XX \to (0,\infty)$ are defined by
\begin{align*}
    a(x) = 2 +(x+1)^2 \quad \text{and} \quad b(x) = 1 - \exp(-10x). 
\end{align*}
The mapping $y \mapsto f_{x_2}(y)/f_{x_1}(y)$ for $x_1,x_2 \in \XX$ with $x_1 \leq x_2$ is isotonic if and only if the functions $a$ and $b$ are isotonic, which is clearly satisfied. Recall also that the likelihood ratio order implies the usual stochastic order, so the family $(Q_x)_{x \in \XX}$ is ordered with respect to both partial orders on the space of probability distributions. Finally, recall that the Gamma distribution is log-concave if and only if the shape parameter is at least $1$, which is the case for all $x \in \XX$.

To sample data pairs $(X,Y)$ with $\mathcal{L}(Y \mid X) = Q_X$, we first limit the number of possible $X$--values to $\ell_0 \in \N$ and define the finite grid
\[
\XX_0 := 1 + \frac{3}{\ell_0} \cdot \{1,\ldots,\ell_0 \} \subseteq \XX.
\]
For $n \in \N$ we generate the data pairs $(X_1,Y_1),\ldots,(X_n,Y_n)$ with $\mathcal{L}(Y \mid X) = Q_X$ by first sampling $X_k \sim \Unif(\XX_0)$ independently from each other and then sampling $Y_k \sim Q_{X_k}$ independently. 

\subsubsection*{$L^1$-risk of quantile curves}
In the following we denote by (lower) quantile curve for $\beta \in (0,1)$, the function 
\begin{align*}
    x \mapsto F^{-1}_x(\beta) = \inf \{y \in \R \mid  F_x(y) \geq \beta \},
\end{align*}
where $F_x$ is the distribution function of $Q_x$ belonging to some family $(Q_x)_{x \in \XX}$. 
Note that the lower quantile curve can differ from the upper quantile curve (where the inequality in the above definition is strict) if $Q_x$ is a discrete distribution. To bridge that gap, we compute a 'taut string', see \cite{Duembgen_2009}, between the lower and upper quantile curves, if they do not coincide.  

\begin{figure}[htbp]
\includegraphics[width=0.8\textwidth]{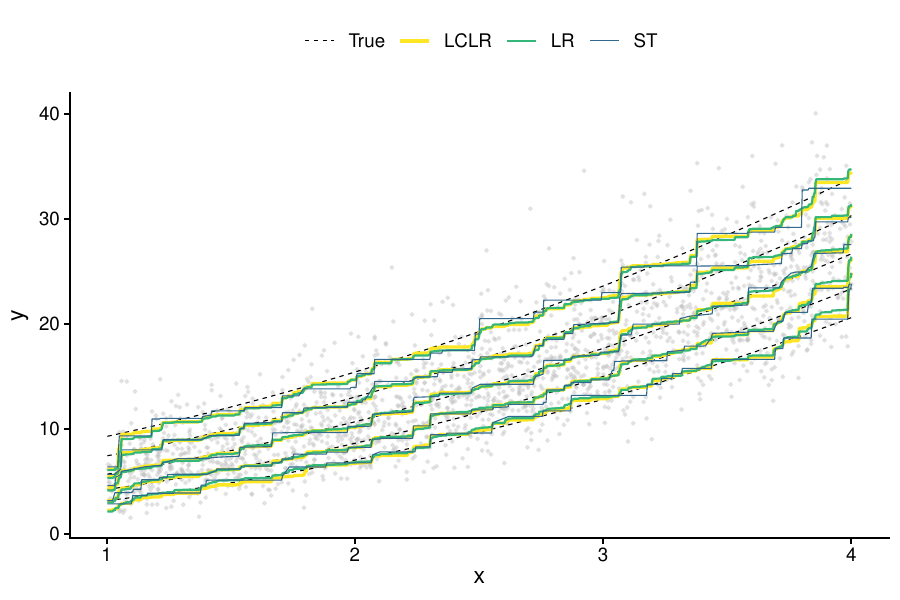}
\centering
\caption{Simulation of $n=2000$ data pairs (gray dots) with Gamma responses conditional on the covariate. The covariate is sampled from a discrete grid with $\ell_0 = 1000$. The quantile curves for $\beta \in \{0.1,0.25,0.5,0.75,0.9 \}$ are shown for the IDR methods LCLR (yellow), LR (green) and ST (blue). The quantile curves under the LR and ST constraint are displayed using a 'taut string' between their upper and lower quantiles. Since $1 \notin  \XX_0$, the value on the left boundary is obtained by constant extrapolation.}
\label{fig:Gamma}
\end{figure}

Since the true Gamma quantile curves are available in the simulation study, a straightforward way to assess the quality of the approaches is to sample $n = 2000$ data pairs with $\ell_0 = 1000$ and compare the quantile curves obtained by the three approaches to the true quantile curves. Figure~\ref{fig:Gamma} shows quantile curves for $\beta \in \{ 0.1,0.25,0.5,0.75,0.9\}$ for each of the three approaches as well as the true Gamma quantile curves. 

\begin{figure}[htbp]
\centering

\begin{subfigure}{0.49\textwidth}
\centering
\includegraphics[width=\linewidth]{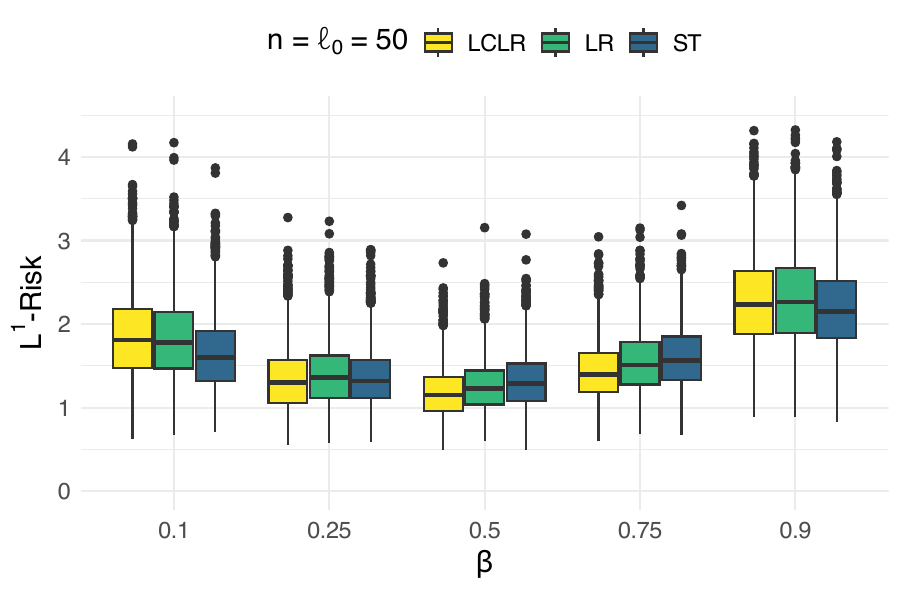}
\end{subfigure}
\hfill
\begin{subfigure}{0.49\textwidth}
\centering
\includegraphics[width=\linewidth]{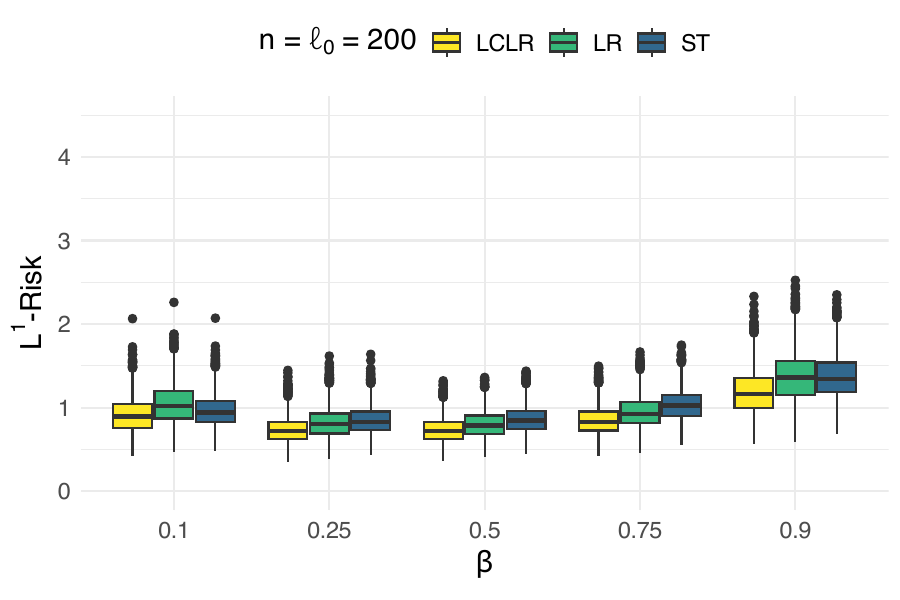}
\end{subfigure}


\begin{subfigure}{0.49\textwidth}
\centering
\includegraphics[width=\linewidth]{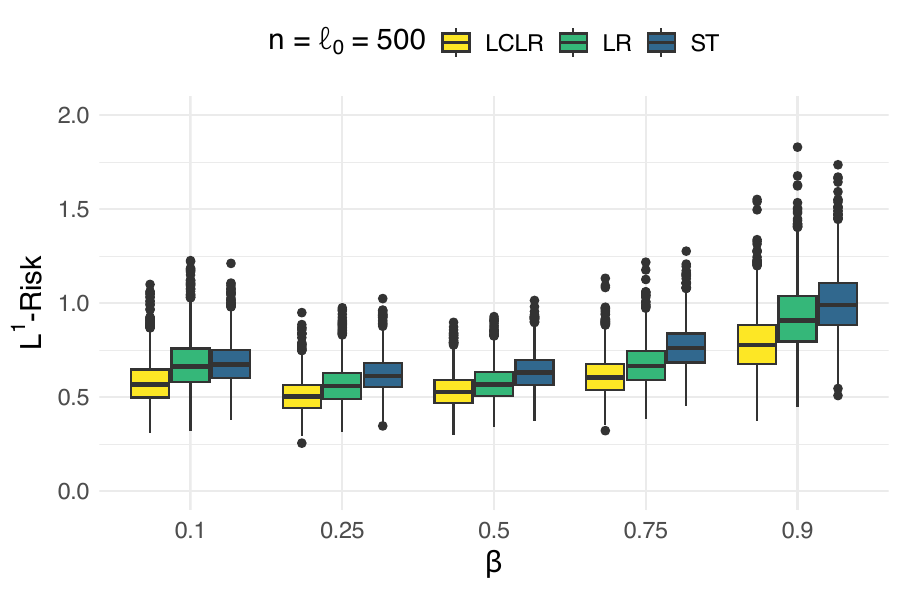}
\end{subfigure}
\hfill
\begin{subfigure}{0.49\textwidth}
\centering
\includegraphics[width=\linewidth]{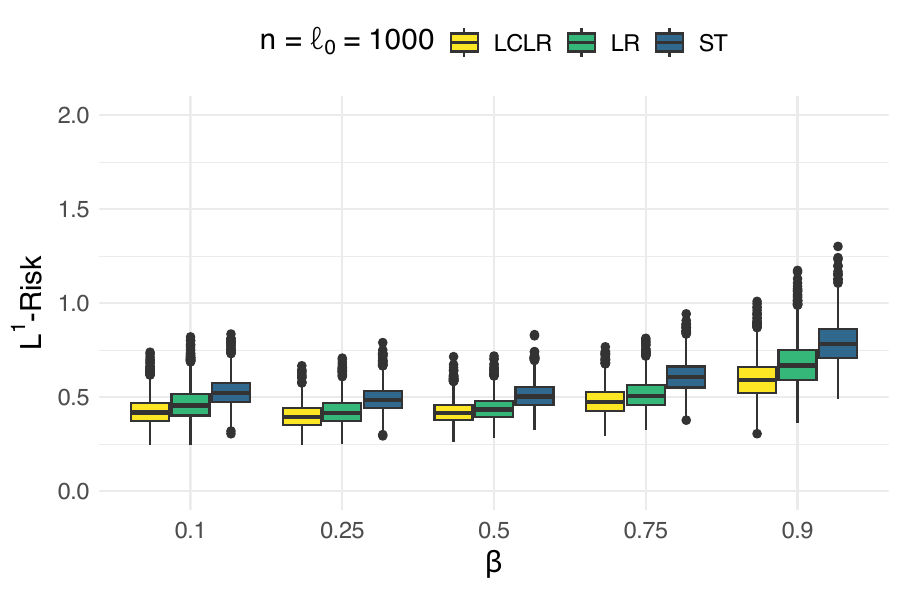}

\end{subfigure}

\caption{The box plots show the results for $2000$ iterations, where in each iteration the $L^1$-risk in \eqref{eq:L1_risk} of the quantile curves for $\beta \in \{0.1,0.25,0.5,0.75,0.9 \}$ was calculated for each of the IDR approaches LCLR, LR and ST (from left to right; see legend). Each panel corresponds to a different value $n = \ell_0 \in \{ 50, 200, 500, 1000\}$ as indicated above each panel. Note that the scale of the $y$--axis in the first row is different from the scale in the second row. }
\label{fig:L1_risk}
\end{figure}

A more quantitative method to evaluate the quality of the estimator is by comparing the $L^1$-risk of the estimated quantile curve for some fixed $\beta \in (0,1)$. This means computing the integrated absolute quantile error
\begin{align*}
    \int_{\XX_0} \lvert F_x^{-1}(\beta) - \tilde F^{-1}_x(\beta)| \, P(dx),
\end{align*}
where $\tilde F_x$ for $x \in \XX_0$ is the distribution function corresponding to the estimator $\tilde{\Q}$ and $P$ is the distribution of $X$. 
However, since the data $(X_k,Y_k)$ are generated by sampling the $X_k$ uniformly from the finite set $\mathcal{X}_0$, the above integral reduces to the sum
\begin{align}
\label{eq:L1_risk}
    \ell_0^{-1}\sum_{x \in \XX_0} \lvert F_x^{-1}(\beta) - \tilde F^{-1}_x(\beta)|. 
\end{align}
The box plots in Figure~\ref{fig:L1_risk} show the outcome for $2000$ simulation replications, where in each iteration the quantile curves for $\beta \in \{0.1,0.25,0.5,0.75,0.9 \}$ and their corresponding $L^1$-risks are calculated for each of the IDR approaches. We run these calculations for four different values $n = \ell_0$. For small values $n = \ell_0$ there is no substantial difference between the approaches, but as $n = \ell_0$ increases, it becomes more pronounced that the IDR under LCLR has the smallest risk for each $\beta$. Note also that the risk decreases for all approaches as $n = \ell_0$ increases.

\subsubsection*{Predictive Performance}
Each $\tilde Q_x$, for $x \in \XX$, can be interpreted as a probabilistic forecast, conditional on the information $X=x$, for the random variable $Y$. A probabilistic forecast is a probability distribution over the space of possible outcomes of the future event $Y$. Scoring rules are a tool for evaluating such forecasts by assigning a numerical score based on the predictive distribution and the realized outcome. In general, a scoring rule is just a function 
\[
S: \mathfrak{P} \times \YY \to [-\infty,+ \infty], \ (Q,y) \mapsto S(Q,y),
\]
where $\mathfrak{P}$ is a set of probability measures and $(\YY,\FF)$ is a measurable space, such that $y \mapsto S(Q,y)$ is quasi-integrable for each $Q \in \mathfrak{P}$, meaning
\[
S(Q,P) = \int_\YY S(Q,y) \, P(dy) \in [-\infty,+ \infty] 
\]
for all $P \in \mathfrak{P}$. A standard desirable property is that the scoring rule is proper in the sense that $S(P,P) \leq S(Q,P)$ for all $P,Q \in \mathfrak{P}$.
Note that the quantity $S(Q,P)$ can be viewed as the expected score, if we know that the future event $Y$ is distributed as $P$.
A popular and widely used proper scoring rule is the continuous ranked probability score (CRPS). For a set $\mathfrak{P}$ of probability measures on $\R$ with finite mean it is defined as the mapping $\text{CRPS}: \mathfrak{P} \times \R \to [0, \infty)$ with
\[
(Q,y) \mapsto \text{CRPS}(Q,y) = \int_\R (F(z) - \1_{\{ y \leq z\} })^2 \ dz,
\]
where $F$, defined by $F(z) = Q((-\infty,z])$ for $z \in \R$, is the distribution function of $Q \in \mathfrak{P}$.

We use the CRPS to compare the probabilistic forecasts $\tilde Q_x$ for $x \in \XX$ obtained by the IDR approaches. To better understand the behavior near the boundary of $\XX$, we also include the empirical distribution $Q^\text{EMP}_x$ for $x \in \XX$.

\begin{figure}[htbp]
\centering

\begin{subfigure}{0.49\textwidth}
\centering
\includegraphics[width=\linewidth]{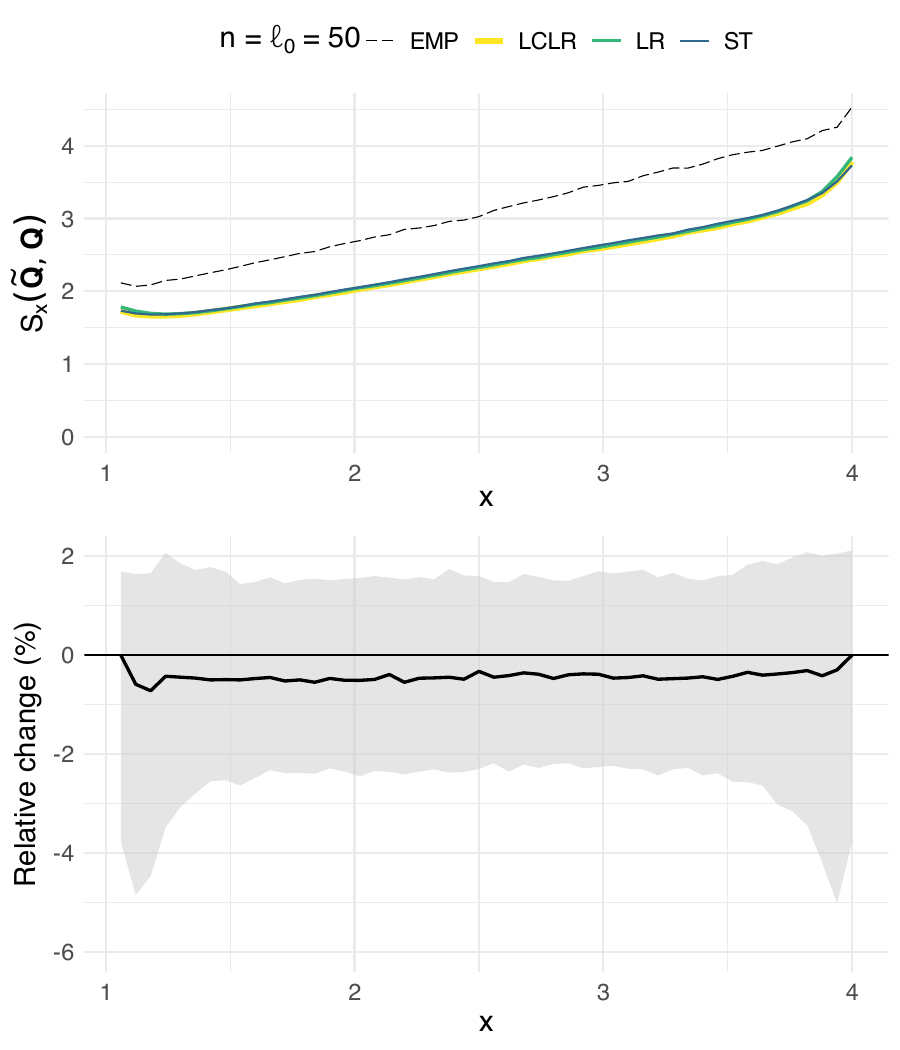}
\end{subfigure}
\hfill
\begin{subfigure}{0.49\textwidth}
\centering
\includegraphics[width=\linewidth]{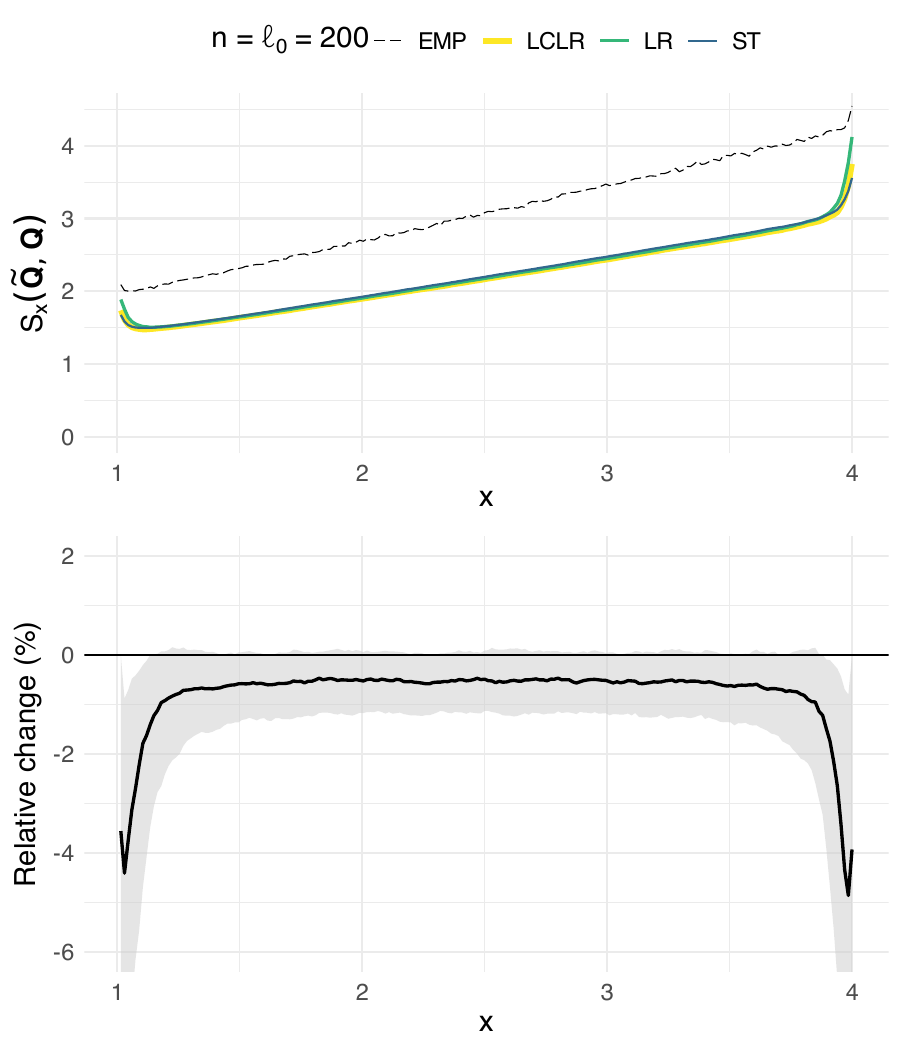}
\end{subfigure}


\begin{subfigure}{0.49\textwidth}
\centering
\includegraphics[width=\linewidth]{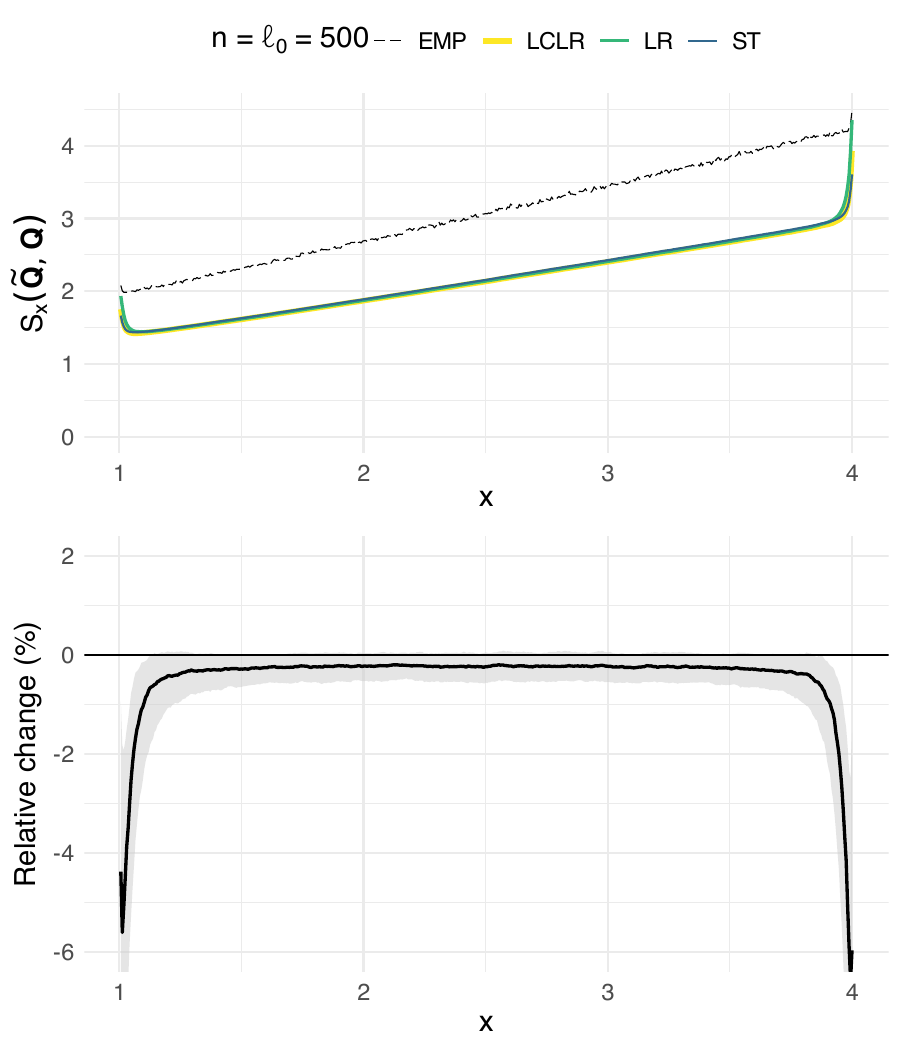}
\end{subfigure}
\hfill
\begin{subfigure}{0.49\textwidth}
\centering
\includegraphics[width=\linewidth]{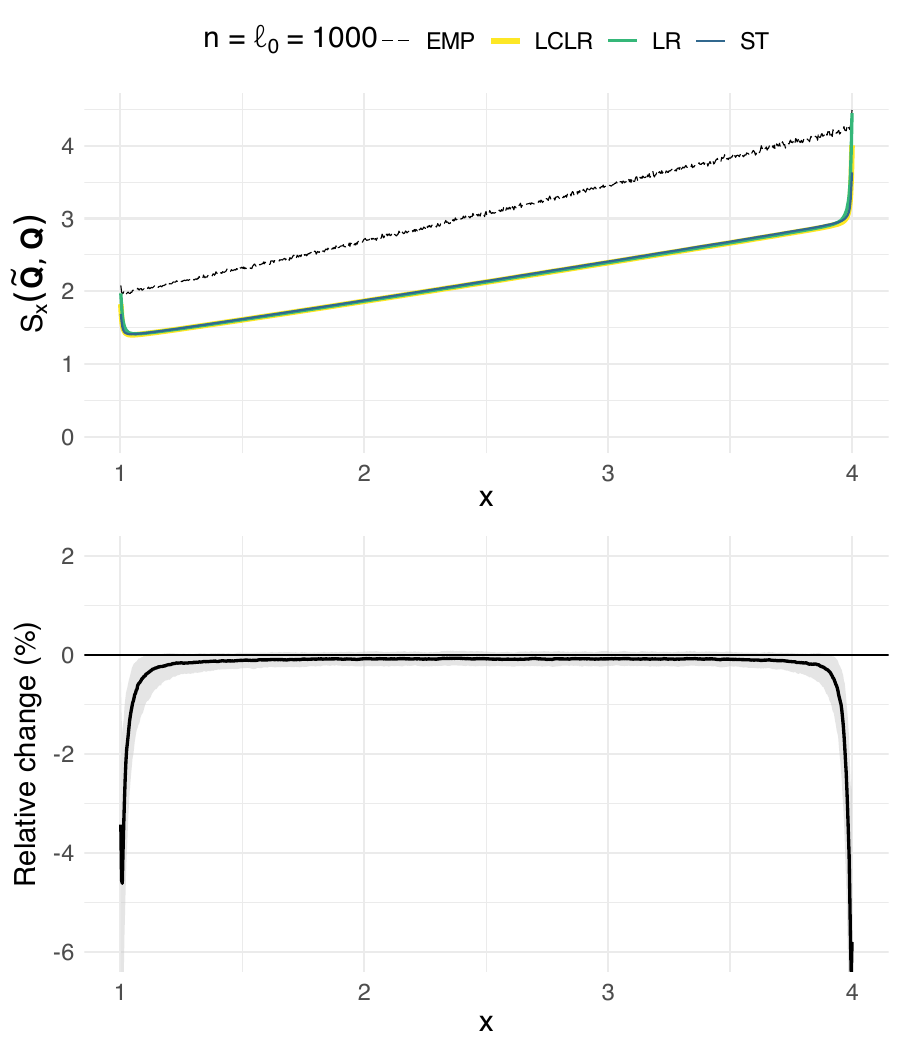}
\end{subfigure}
\caption{CRPS median curves and relative change from LR to LCLR for $n = \ell_0 \in \{50,200,500,1000 \}$ based on $N = 2000$ Gamma-distributed simulations. The upper panels show the median curves of the CRPS values for the empirical estimate (dotted, black), IDR under ST (dashed, blue), IDR under LR (long-dashed, green) and IDR under LCLR (solid, yellow). The curves for the IDR approaches are difficult to distinguish, so we present in the lower panels the corresponding relative change when adding log-concavity to the LR constraint. The median curve of the relative change (thick, black) is shown together with the area between the first and third quartile curves (light gray) of the relative change. The LCLR estimator generally yields smaller median CRPS than the LR estimator, especially near the boundaries.}
\label{fig:CRPS_Gamma}
\end{figure}

Since we know that the conditional distribution $\mathcal{L}(Y \mid X = x)$ follows the Gamma-distribution $Q_x = \text{Gamma}(a(x),b(x))$, we can compute the expected CRPS, i.e. we can compute the expected score curve
\[
x \mapsto S_x(\tilde{\Q},\Q) = \text{CRPS}(\tilde{Q}_x,Q_x).
\]
In the following we denote by $\tilde F_x$ the distribution function of some estimate $\tilde Q_x$ and by $F_x$ the distribution function of the true distribution $Q_x$.
Figure~\ref{fig:CRPS_Gamma} shows the results for four different values $n = \ell_0 $ and $N = 2000$ simulations. In the upper panels the median curves of the CRPS values are depicted and the lower panels show the corresponding median curves of the relative change
\[
100 \cdot \frac{ S_x(\Q^\text{LCLR},\Q) - S_x(\Q^\text{LR},\Q)}{ S_x(\Q^\text{LR},\Q)},
\]
when adding log-concavity to the LR constraint, together with the first and third quartile curves of the relative change. Note that negative percentages correspond to a smaller CRPS value under the LCLR constraint than under the LR constraint. The LCLR approach seems to perform overall better than the LR approach with a strong improvement near the boundaries of the covariate domain. See also \cite[Fig~5]{duembgen_moesching_2022b} for the relative change when imposing the LR constraint over the ST constraint (only the cases $n = \ell_0 =50$ and $n = \ell_0 =1000$ are presented).

\subsubsection*{Computational details}
Note first of all that
\begin{equation}
\label{eq:ECRPS}
    \begin{split}
    \text{CRPS}(\tilde Q_x,Q_x)
    &= \Ex_{Y \sim Q_x}[\text{CRPS}(\tilde Q_x,Y)] \\
    &= \int_\R \left( \int_\R (\tilde F_x(z) - \1_{\{ y \leq z\} })^2 \ dz\right) \ Q_x(dy) \\
    &= \int_\R (\tilde F_x(z) - F_x(z) )^2 \ dz +  \int_\R F_x(z)(1 - F_x(z) ) \ dz,
    \end{split}
\end{equation}
where the latter term can be written for independent random variables $Y,Y' \sim Q_x$ as 
\[
 \int_\R F_x(z)(1 - F_x(z) ) \ dz= \frac{1}{2} \Ex[|Y-Y'|] = \frac{b(x)}{ \sqrt{\pi}} \frac{\Gamma(a(x) +1/2)}{\Gamma(a(x))} = \frac{b(x)}{B(1/2,a(x))}.
\]

Since $Q_x^{\text{EMP}}$, $Q_x^{\text{ST}}$ and $Q_x^{\text{LR}}$ are discrete probability distributions, their corresponding distribution functions $\tilde F_x$ are piecewise constant, which makes the computation of the first term in \eqref{eq:ECRPS} for these methods easier. See \cite[Appendix]{duembgen_moesching_2022b} for an explicit calculation of the first term for piecewise constant distribution functions.
In the following we will denote by $\hat F_i := \hat F_{x_i}$ the distribution function of $Q_{x_i}^{\text{LCLR}}$ and by $ F_i := F_{x_i}$ the distribution function of the true distribution $Q_{x_i}$ for $1 \leq i \leq \ell_0$.
Note that $x_{i}, \ 1 \leq i \leq \ell_0$, indexes the full simulation grid $\XX_0$, so $\hat F_i$ might refer to an interpolated estimate described in Section~\ref{sec:Interpolation}.
For the computational details of the first term in \eqref{eq:ECRPS}, note that 
\begin{align*}
    \int_\R (\hat F_i(z) - F_i(z) )^2 \ dz 
    =  &\int_{0}^{y_{m_i}} F_i(z)^2\ dz + \int_{y_{M_i}}^\infty (1-F_i(z))^2\ dz \\ &+ \sum_{j=m_i+1}^{M_i} \int_{y_{j-1}}^{y_{j}} F_i(z)^2 - 2 \hat F_i(z) F_i(z) + \hat F_i(z)^2 \ dz \\
    = & \int_{0}^{y_{M_i}} F_i(z)^2\ dz + \int_{y_{M_i}}^\infty (1-F_i(z))^2\ dz \\ &+ \sum_{j=m_i+1}^{M_i} \left(- 2 \int_{y_{j-1}}^{y_{j}}  \hat F_i(z) F_i(z) \ dz + \int_{y_{j-1}}^{y_{j}}\hat F_i(z)^2 \ dz \right).
\end{align*}
The first two integrals in the above sum depend only on the distribution function $F_i$ and we evaluate these terms numerically. Numerical integration is carried out in \textsf{R} using the \texttt{stats::integrate} function.

For the remaining terms we get first of all that
\begin{align*}
    &\int_{y_{j-1}}^{y_{j}} \hat F_i(z)^2 \, dz \\
    &= \delta_j \hat F_i(y_{j-1})^2 + 2 \delta_j^2 \hat F_i(y_{j-1}) \int_0^1 t J(\alpha_{i,j}, \alpha_{i,j} + t \beta_{i,j}) \, dt + \delta_j^3 \int_0^1 t^2 J(\alpha_{i,j}, \alpha_{i,j} + t \beta_{i,j})^2 \, dt,
\end{align*}
where $\alpha_{i,j} := \hat \varphi_{i,j-1}$ and $\beta_{i,j} := \hat \varphi_{i,j} - \hat \varphi_{i,j-1}$ with $\hat \varphi_{i,j} := \hat \varphi_{x_i}(y_j)$.

The latter integrals can be computed via the formulae
\begin{align*}
    \int_0^s tJ(\alpha, \alpha + t \beta) \, dt &= 
    \begin{cases}
        e^\alpha s^2 \frac{e^{\beta s}-1-\beta s}{(\beta s)^2}  &, \ \beta \neq 0, \\
        \frac{e^{\alpha}s^2}{2} &, \ \beta = 0,
    \end{cases} \\
    \int_0^s t^2J(\alpha, \alpha + t \beta)^2 \, dt &= 
    \begin{cases}
       e^{2\alpha} s^3 \left( \frac{e^{2\beta s}-1}{2\beta s} - \frac{2(e^{\beta s}-1)}{\beta s} + 1\right)/(\beta s)^2 &, \ \beta \neq 0, \\
        \frac{e^{2\alpha}s^3}{3} &, \ \beta = 0,
    \end{cases}
\end{align*}
for $s \in [0,1]$, where the integrals vanish for $s = 0$. For $|\beta s| < 10^{-3}$ we use fourth-order Taylor approximations in zero for the fractions in the above formulae, in particular we use
\begin{align*}
    \frac{e^{x}-1-x}{x^2} &= \frac{1}{2} + \frac{x}{6} +\frac{x^2}{24} + \frac{x^3}{120} + \frac{x^4}{720}+ O\left( x^5 \right),\\
    \frac{e^{2x}-1}{2x^3}-\frac{2(e^x-1)}{x^3} + \frac{1
    }{x^2} &= \frac{1}{3} + \frac{x}{4} + \frac{7 x^2}{60} + \frac{x^3}{24} + \frac{31x^4}{2520} + O\left( x^5 \right).
\end{align*}

For the remaining integral it holds that
\begin{align*}
     \int_{y_{j-1}}^{y_{j}} \hat F_i(z) F_i(z) \, dz 
     &= \hat F_i(y_{j-1}) \int_{y_{j-1}}^{y_j} F_i(z) \, dz + \delta_j^2 \int_0^1 t J(\alpha_{i,j}, \alpha_{i,j} + t\beta_{i,j}) F_i(y_{j-1} + \delta_jt) \, dt \\
     &= \hat F_i(y_{j-1}) \int_{y_{j-1}}^{y_j} F_i(z) \, dz + \delta_j^2 e^{\alpha_{i,j}} \int_0^1 \frac{e^{t\beta_{i,j}}-1}{\beta_{i,j}} F_i(y_{j-1} + \delta_jt) \, dt.
\end{align*}
The first integral can be computed using the formula 
\begin{align*}
     \int_x^y F_{a,b}(z) \ dz &= y F_{a,b}(y) -  x F_{a,b}(x) - c_1(F_{a+1,b}(y) -  F_{a+1,b}(x)),
\end{align*}
where $c_1 := b \Gamma(a+1)/ \Gamma(a)$ and $F_{a,b}$ is the distribution function of a Gamma distribution with shape $a > 0$ and scale $b > 0$, for any $y > x > 0$. For the second integral we use again numerical integration with a fourth-order Taylor approximation in zero for $|\beta_{i,j}| < 10^{-3}$ to stabilize the integration, in particular we use that for $t>0$ it holds that
\begin{align*}
    \frac{e^{tx} -1}{x} = t + \frac{t^2x}{2} + \frac{t^3x^2}{6} + \frac{t^4x^3}{24} + \frac{t^5x^4}{120}+ O\left( x^5 \right).
\end{align*}

\subsection{Case Studies}
We present two case studies. One concerns children’s growth data, and the other concerns food expenditure in UK households. The true distribution $Q_x = \mathcal{L}(Y|X=x)$ for $x \in \XX$ is unknown for real-world data, so we cannot use the methods from the previous simulation study. 
However, to still compare the predictive performance of the approaches, we can use an empirical version of the expected score curves. Therefore, we use a leave--$n_{\text{test}}$--out cross--validation scheme to evaluate the predictive performance. To this end we split a given data set into $\bs D_{\text{train}}$ and $\bs D_{\text{test}}$, containing $n_{\text{train}}$ and $n_{\text{test}}$ observation pairs $(X,Y)$, respectively. We use the sample $\bs D_{\text{train}}$ to fit estimates $\tilde \Q = (\tilde Q_x)_{x \in \XX}$ for each of the three IDR approaches. The sample $\bs D_{\text{test}}$ is then used to calculate
\begin{align}
    \label{eq:sample.CRPS}
    \text{CRPS}\left( \tilde Q_x , \bs D_\text{test}\right) = \frac{\sum_{(X,Y) \in \bs D_\text{test} \mid X=x} \text{CRPS}(\tilde Q_x,Y)}{|\left\{ (X,Y) \in \bs D_\text{test} \mid X=x\right\}|},
\end{align}
which can be seen as an approximation of the expected CRPS from the previous part. We evaluate the predictive performance over $N = 2000$ random splits for each $x \in \XX$. The rare cases where the denominator is zero are omitted.

\subsubsection*{Computational details}
In order to determine the quantity in \eqref{eq:sample.CRPS}, we need to compute 
\[
\text{CRPS}(\tilde Q_x,y) =  \int_\R (\tilde F_x(z) - \1_{\{ y \leq z\} })^2 \ dz,
\]
where $\tilde Q_x$ is the estimate of the conditional distribution $Q_x$ with corresponding distribution function $\tilde F_x$. For the empirical distribution and IDR under ST and LR, the estimates $\tilde F_x$ are piecewise constant with possible jumps at $y_1, \ldots, y_m$, which results in
\[
\int_\R (\tilde F_x(z) - \1_{\{ y \leq z\} })^2 \ dz = \1_{\{y_1 > y\} }(y_1 - y) + \sum_{j=2}^{m} \int_{y_{j-1}}^{y_{j}} (\tilde F_x(z) - \1_{\{ y \leq z\} })^2 \, dz + \1_{\{y_m < y\} }(y - y_m)
\]
with
\begin{align*}
&\int_{y_{j-1}}^{y_{j}} (\tilde F_x(z) - \1_{\{ y \leq z\} })^2 \, dz \\ 
&= 
\begin{cases}
    (\tilde F_x(y_{j-1}) - 1)^2(y_{j} - y_{j-1}) &, \ y \leq y_{j-1}, \\
    (\tilde F_x(y_{j-1}) - 1)^2(y_{j} - y) + \tilde F_x(y_{j-1})^2(y - y_{j-1})&, \ y_{j-1} < y <  y_j, \\
    \tilde F_x(y_{j-1})^2(y_j - y_{j-1}) &, \ y \geq y_j.
\end{cases}
\end{align*}
Assume that $\XX = \{ x_1, \ldots, x_{\ell_0}\}$ for some fixed $\ell_0 \in \N$ with $x_1 < \ldots < x_{\ell_0}$. 
For IDR under LCLR, the estimated (or interpolated) log-density $\hat \varphi_{x_i}$ is piecewise linear with possible change of slope only at $y_1, \ldots, y_m$. Moreover, $\dom(\hat \varphi_{x_i}) = [y_{m_i}, y_{M_i}]$ for $1 \leq m_i \leq M_i \leq m$. 

We can use the same decomposition as above with the integral expressions 
\begin{align*}
    \int_{y_{j-1}}^{y_{j}} (\hat F_i(z) - \1_{\{ y \leq z\} })^2 \, dz
    &= \int_{y_{j-1}}^{y_{j}}  \left(\hat F_i(y_{j-1}) + J_{i,j}(z) - \1_{\{ y \leq z\} } \right)^2 \, dz 
\end{align*}
for $m_i < j \leq M_i$, where $J_{i,j}$ is defined for $y_{j-1} \leq z \leq y_{j}$ by
\begin{align*}
    J_{i,j}(z) 
    &:= 
    \begin{cases}
    \frac{\exp(\hat \varphi_{i,j-1})}{\hat \theta_{i,j}} ( \exp(\hat \theta_{i,j}(z-y_{j-1})) - 1 ) &, \ \hat \theta_{i,j} \neq 0, \\
    \exp(\hat \varphi_{i,j-1})(z-y_{j-1}) &, \ \hat \theta_{i,j} = 0, 
    \end{cases} \\
    &= (z-y_{j-1})J(\hat \varphi_{i,j-1}, \hat \varphi_{i,j-1} + \lambda(z) (\hat \varphi_{i,j} - \hat \varphi_{i,j-1})) 
\end{align*}
with $\lambda(z) := (z - y_{j-1})/(y_j - y_{j-1})$ and $\hat \theta_{i,j} := T(\bs{\hat \varphi})_{i,j}$.  
For the case $y_{j-1} \leq y \leq y_j$ we can split the integral into 
\begin{align*}
    \int_{y_{j-1}}^{y_{j}}  \left(\hat F_i(y_{j-1}) + J_{i,j}(z) - \1_{\{ y \leq z\} } \right)^2 \, dz 
    &= \ \int_{y_{j-1}}^{y}  \left(\hat F_i(y_{j-1}) + J_{i,j}(z) \right)^2 \, dz \\
    &\quad +  \int_{y}^{y_j}  \left(\hat F_i(y_{j-1}) + J_{i,j}(z) -1 \right)^2 \, dz
\end{align*}
and use 
\begin{align*}
    \ \int_{y_{j-1}}^{y}  \left(\hat F_i(y_{j-1}) + J_{i,j}(z) \right)^2 \, dz 
    \ =& \ \delta_j^3 \int_0^{\lambda(y)} t^2 J(\alpha_{i,j}, \alpha_{i,j} + t \beta_{i,j})^2 \, dt \\
    &+ 2\hat F_i(y_{j-1})\delta_j^2 \int_0^{\lambda(y)} t J(\alpha_{i,j},\alpha_{i,j} + t \beta_{i,j}) \, dt \\
    &+ \hat F_i(y_{j-1})^2 (y-y_{j-1})
\end{align*}
as well as 
\begin{align*}
    \int_{y}^{y_j}  \left(\hat F_i(y_{j-1}) + J_{i,j}(z) -1 \right)^2 \, dz
    \ =& \ \delta_j^3 \int_{\lambda(y)}^{1} t^2 J(\alpha_{i,j}, \alpha_{i,j} + t \beta_{i,j})^2 \, dt \\
        &+ 2(\hat F_i (y_{j-1})-1)\delta_j^2 \int_{\lambda(y)}^{1} t J(\alpha_{i,j}, \alpha_{i,j} + t \beta_{i,j}) \, dt \\
        &+ (\hat F_i(y_{j-1}) - 1)^2 (y_j - y).
\end{align*}
The constants $\alpha_{i,j}$ and $\beta_{i,j}$ are defined as specified in Section~\ref{subsec:simulation.study} and the corresponding integrals are evaluated using the analytical expressions derived therein. 

For the case $y \leq y_{j-1}$ we have
\begin{align*}
    \int_{y_{j-1}}^{y_j}  \left(\hat F_i(y_{j-1}) + J_{i,j}(z) - \1_{\{ y \leq z\} } \right)^2 \, dz
    =& \int_{y_{j-1}}^{y_j}  \left(\hat F_i(y_{j-1}) + J_{i,j}(z) - 1 \right)^2 \, dz
\end{align*}
and for $y \geq y_j$ we have
\begin{align*}
    \int_{y_{j-1}}^{y_j}  \left(\hat F_i(y_{j-1}) + J_{i,j}(z) - \1_{\{ y \leq z\} } \right)^2 \, dz
    =& \int_{y_{j-1}}^{y_j}  \left(\hat F_i(y_{j-1}) + J_{i,j}(z) \right)^2 \, dz,
\end{align*}
which can be computed with the previous formulae.

\subsubsection{NCHS Growth Data}
\begin{figure}[htbp]
\includegraphics[width=0.8\textwidth]{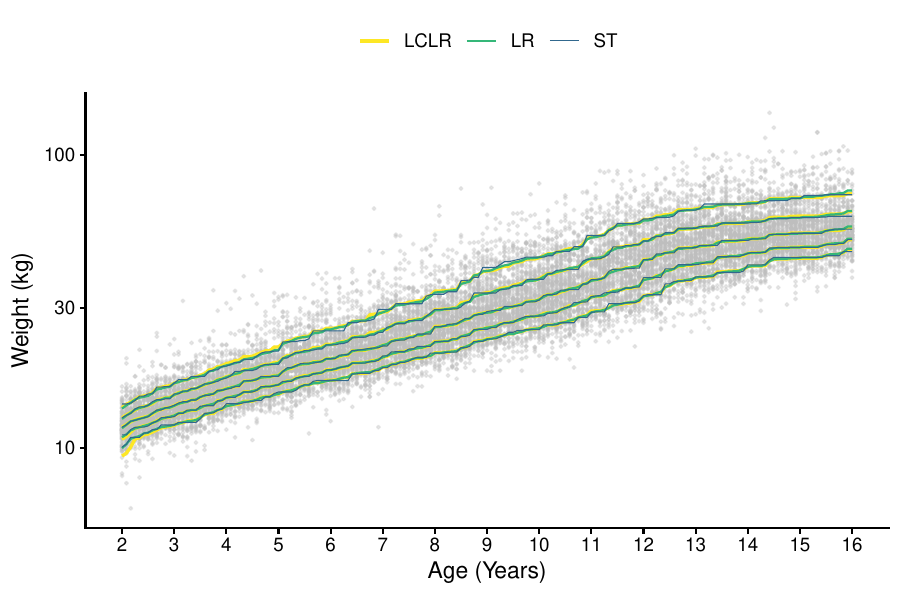}
\centering
\caption{NCHS growth data (gray dots) with a $\log_{10}$ transform of the y-scale. The quantile curves for $\beta \in \{0.1,0.25,0.5,0.75,0.9 \}$ are shown for the IDR methods LCLR (yellow), LR (green) and ST (blue).}
\label{fig:NHANES}
\end{figure}

For the first case study we use the growth data set of the NCHS (National Center for Health Statistics), already studied in \cite{duembgen_moesching_2020} and \cite{duembgen_moesching_2022b}, with weight as response ($Y = \text{Weight}$) and age as covariate ($X = \text{Age}$).  
The data set was publicly released as part of the National Health and Nutrition Examination Survey conducted in the US between 1963 and 1991 (data available from \url{www.cdc.gov}) and was initially analyzed in \cite{Kuczmarski2002}. 
It contains, among other measurements, the age and weight of $n = 16432$ girls whose age (in years) lies within $\XX = [2, 16]$. However, due to the precision of the weight measurements, there are only $m = 2094$ distinct $Y$--values. Figure~\ref{fig:NHANES} presents the data for the whole data set (gray dots) using a logarithmic $y$--axis. Additionally, it shows the quantile curves of the three estimates for $\beta \in \{0.1,0.25,0.5,0.75,0.9 \}$ when the whole data set is used. 
Note that the large sample size makes it difficult to distinguish between the estimated quantile curves.

\begin{figure}[htbp]
\centering

\begin{subfigure}{0.49\textwidth}
\centering
\includegraphics[width=\linewidth]{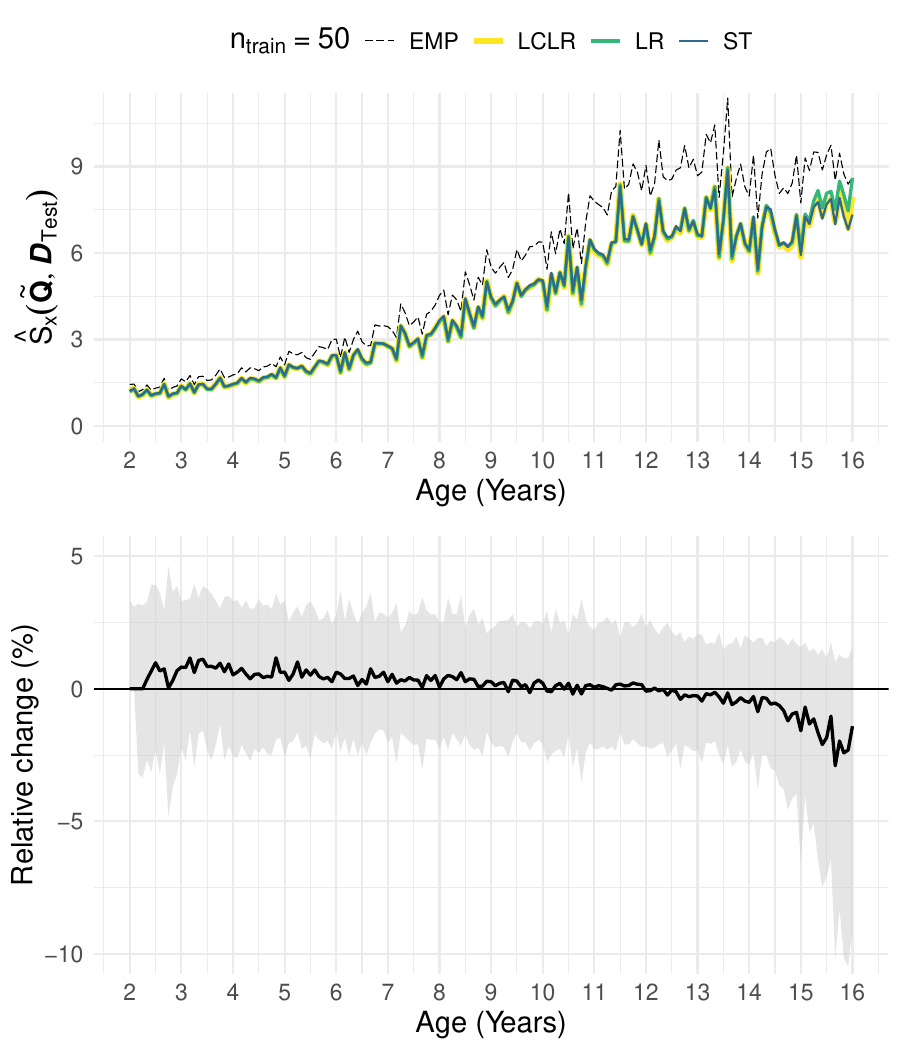}
\end{subfigure}
\hfill
\begin{subfigure}{0.49\textwidth}
\centering
\includegraphics[width=\linewidth]{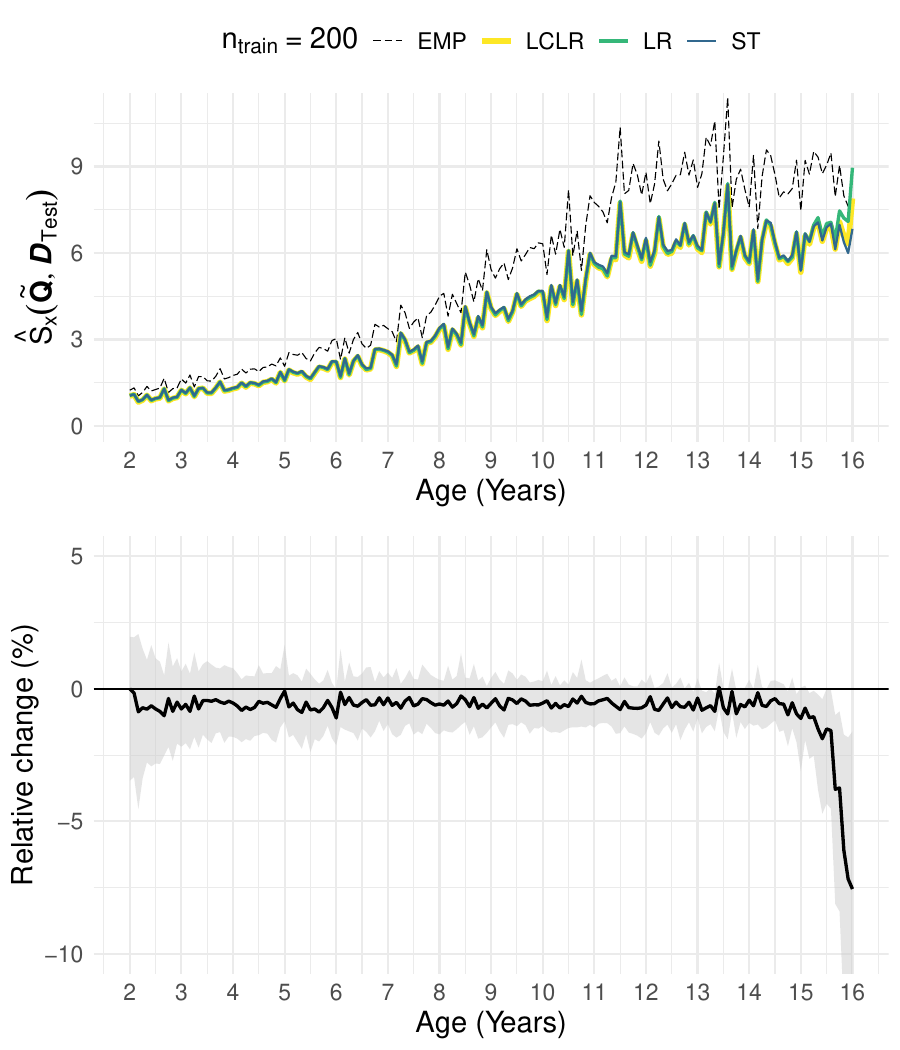}
\end{subfigure}


\begin{subfigure}{0.49\textwidth}
\centering
\includegraphics[width=\linewidth]{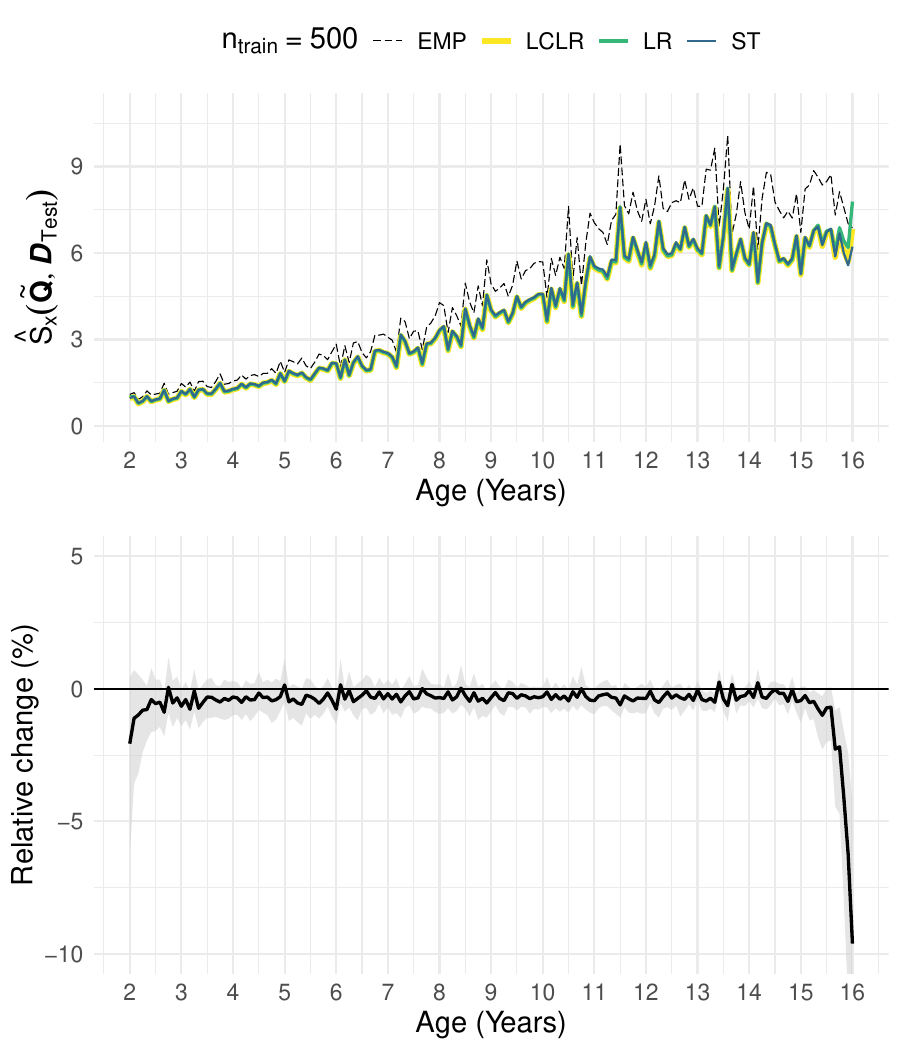}
\end{subfigure}
\hfill
\begin{subfigure}{0.49\textwidth}
\centering
\includegraphics[width=\linewidth]{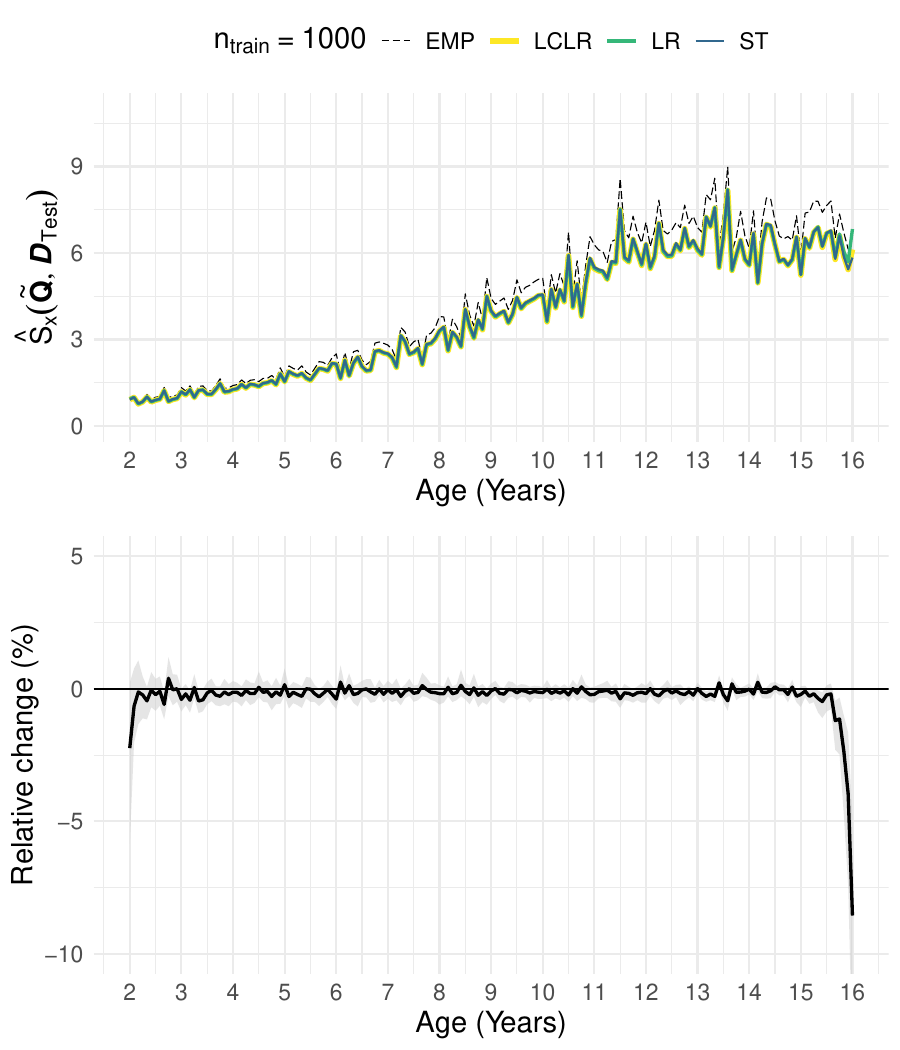}
\end{subfigure}
\caption{CRPS median curves and relative change from LR to LCLR for $n_{\text{train}} \in \{50,200,500,1000 \}$ based on $N = 2000$ random train/test splits of the NCHS data for girls between 2 and 16 years of age. The upper panels show the median curves of the CRPS values for the empirical estimate (dotted, black), IDR under ST (dashed, blue), IDR under LR (long-dashed, green) and IDR under LCLR (solid, yellow). The curves for the IDR approaches are difficult to distinguish, so we present in the lower panels the corresponding relative change when adding log-concavity to the LR constraint. The median curve of the relative change (thick, black) is shown together with the area between the first and third quartile curves (light gray) of the relative change.}
\label{fig:CRPS_NHANES}
\end{figure}

To compare the predictive performance of the three approaches, we use the empirical version \eqref{eq:sample.CRPS} of the expected CRPS in \eqref{eq:ECRPS} to obtain the (empirical) score curves
\[
x \mapsto  \hat S_x\left( \tilde \Q , \bs D_\text{test}\right) = \text{CRPS}\left( \tilde Q_x , \bs D_\text{test}\right).
\]
Figure~\ref{fig:CRPS_NHANES} shows the results when $n_{\text{train}} \in \{ 50,200,500,1000\}$ observations are used for the training and the remaining $n_{\text{test}}  = n - n_{\text{train}} $ observations for the calculation in \eqref{eq:sample.CRPS}. The plots follow the same structure as Figure~\ref{fig:CRPS_Gamma} and demonstrate that the improvement obtained by adding log-concavity to the LR constraint, previously observed in the simulation study, is also evident in this case study. In particular, for values near the boundary of $\XX$, the improvement is especially pronounced.
For a direct comparison between the LR and ST constraints in terms of relative change, see also \cite[Figure~7]{duembgen_moesching_2022b}. 
 
\subsubsection{UK Household Data}

\begin{figure}[htbp]
\includegraphics[width=0.8\textwidth]{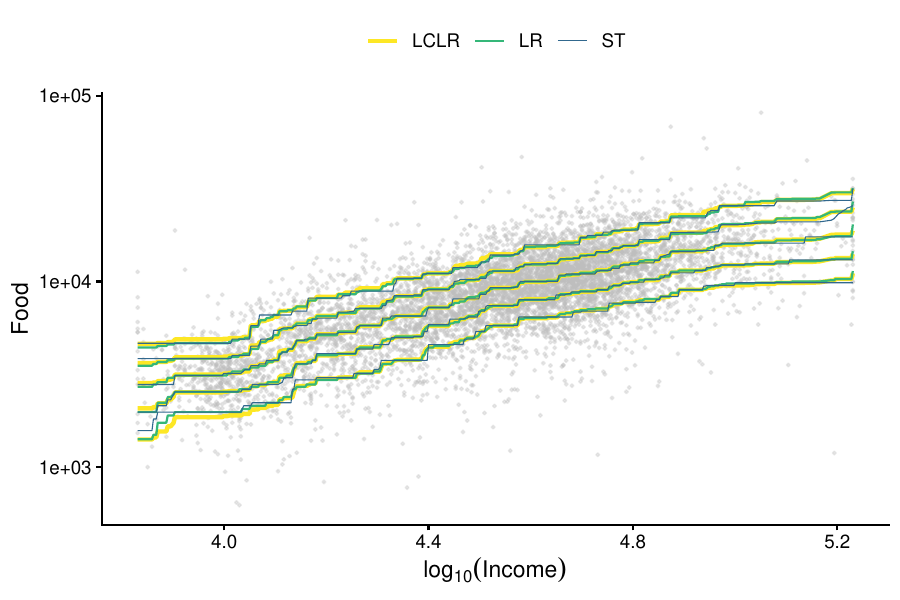}
\centering
\caption{UK Household Data (gray dots) with a $\log_{10}$ transform of the income and a $\log_{10}$ transform of the y-scale. The quantile curves for $\beta \in \{0.1,0.25,0.5,0.75,0.9 \}$ are shown for the IDR methods LCLR ( solid, yellow), LR (long-dashed, green) and ST (dashed, blue). The two observations with the least food expenditures are not displayed.}
\label{fig:UK}
\end{figure}

For the second case study, we use a data set containing measurements from $n = 7125$ households in the United Kingdom collected in 1973. The data set is part of the Family Expenditure Survey (1968--1983), which was originally studied in \cite{Haerdle1991}. As the independent variable we use the $\log_{10}$ transform of the annual income ($X = \log_{10}(\text{Income})$) and as the dependent variable we use the annual food expenditure ($Y = \text{Food}$). Note that the log-transformation of the $X$--values preserves the likelihood ratio order, but we leave the $Y$--values untransformed so as not to interfere with the log-concavity assumption.
Given the wide range of $X$--values and the sparsity of observations near the boundaries, we first clip the data as follows:
\begin{align*}
X_k :=
\begin{cases}
    \log_{10}(6750) &, \ \text{if} \ X_k \leq \log_{10}(6750), \\
    \log_{10}(170000) &, \ \text{if} \ X_k \geq \log_{10}(170000).
\end{cases}
\end{align*}
Then, the $X$--values are allocated to one of $500$ income groups spanning the range of the $X$--values, where $x_i$ for $i \in [\ell_0]$ denotes the midpoint of the corresponding bin. Owing to gaps in the income distribution, particularly at very low and very high levels, some bins contain no observations, implying that $\ell_0 \leq 500$.

To reduce the computational effort when performing the computations on the whole data set, we discretize the possible $Y$--values.
Therefore, we take a grid of $1000$ values between $y_1 = \min_{k=1,\ldots,n} Y_k$ and $y_m = \max_{k=1,\ldots,n} Y_k$ and split the observation $(X_k,Y_k)$ with weight $1$ as follows: 
for $y_j < Y_k < y_{j+1}$ the observation $(X_k,Y_k)$ is split into the two observations
\begin{align*}
    (X_k,y_{j}) \quad &\text{with weight} \quad (y_{j+1} - Y_k)/(y_{j+1}-y_j) \\
    (X_k,y_{j+1}) \quad &\text{with weight} \quad (Y_k - y_j)/(y_{j+1}-y_j).
\end{align*}
Figure~\ref{fig:UK} presents the transformed UK Household Data (gray dots), using a logarithmic $y$--axis for visualization. Additionally, it shows the quantile curves of the three estimates for $\beta \in \{0.1,0.25,0.5,0.75,0.9\}$ when the whole transformed data set is used. 

\begin{figure}[htbp]
\centering

\begin{subfigure}{0.49\textwidth}
\centering
\includegraphics[width=\linewidth]{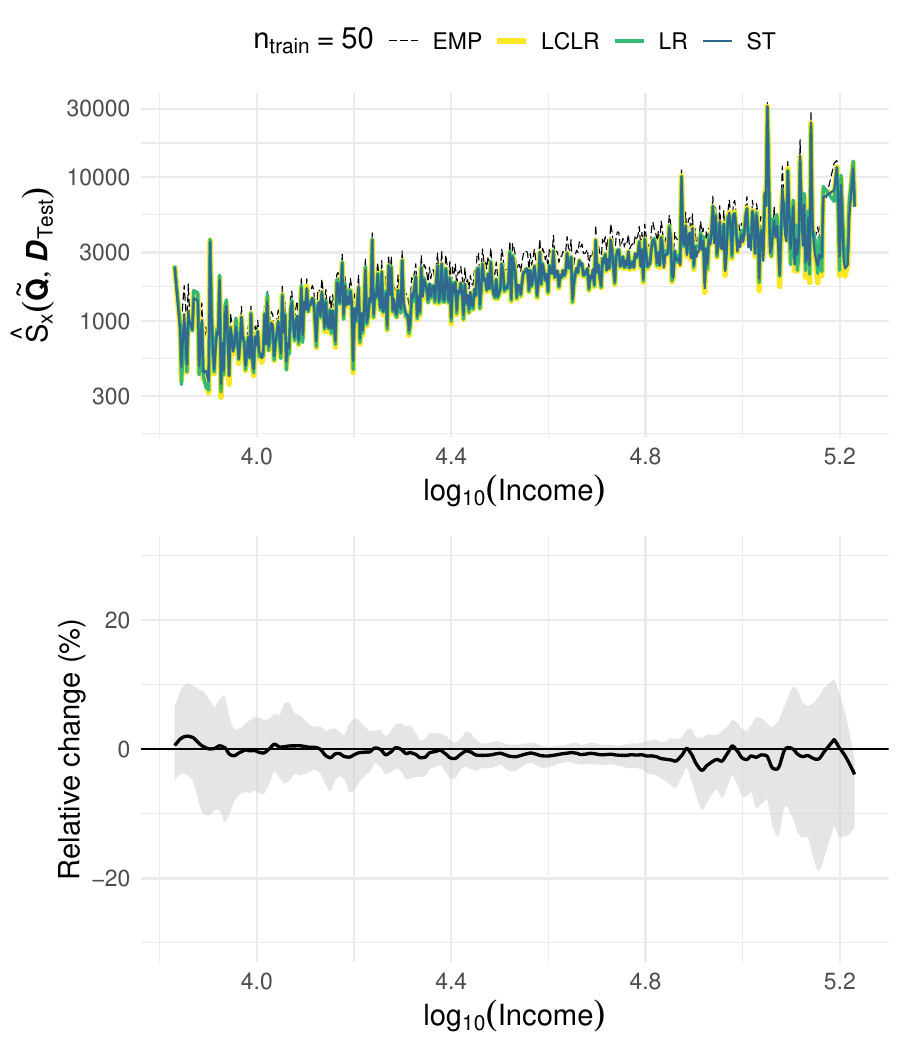}
\end{subfigure}
\hfill
\begin{subfigure}{0.49\textwidth}
\centering
\includegraphics[width=\linewidth]{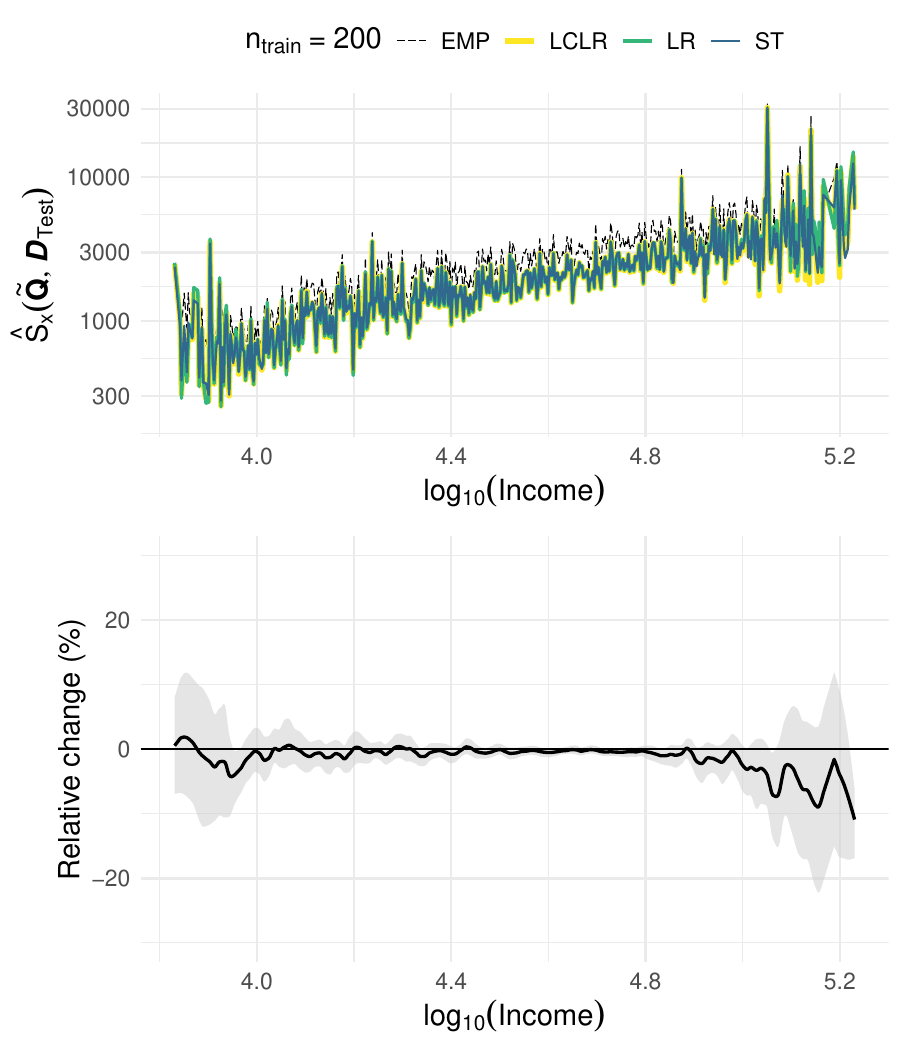}
\end{subfigure}


\begin{subfigure}{0.49\textwidth}
\centering
\includegraphics[width=\linewidth]{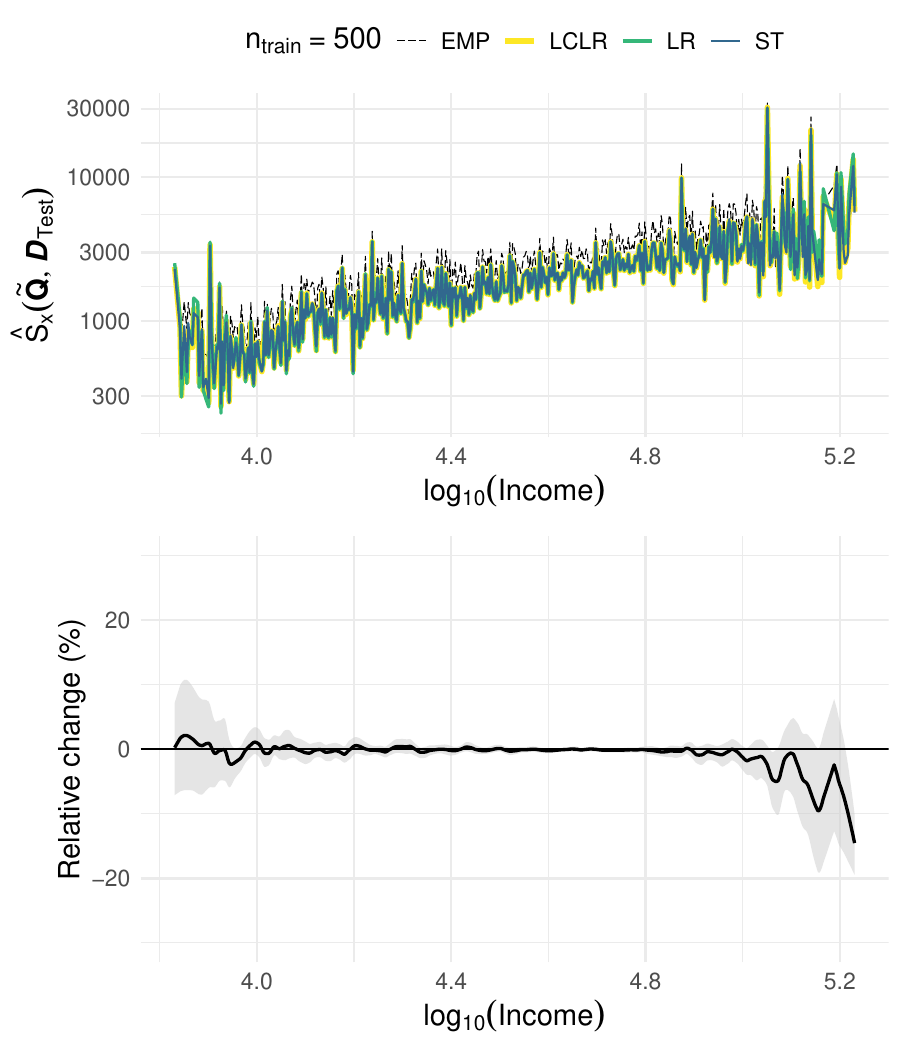}
\end{subfigure}
\hfill
\begin{subfigure}{0.49\textwidth}
\centering
\includegraphics[width=\linewidth]{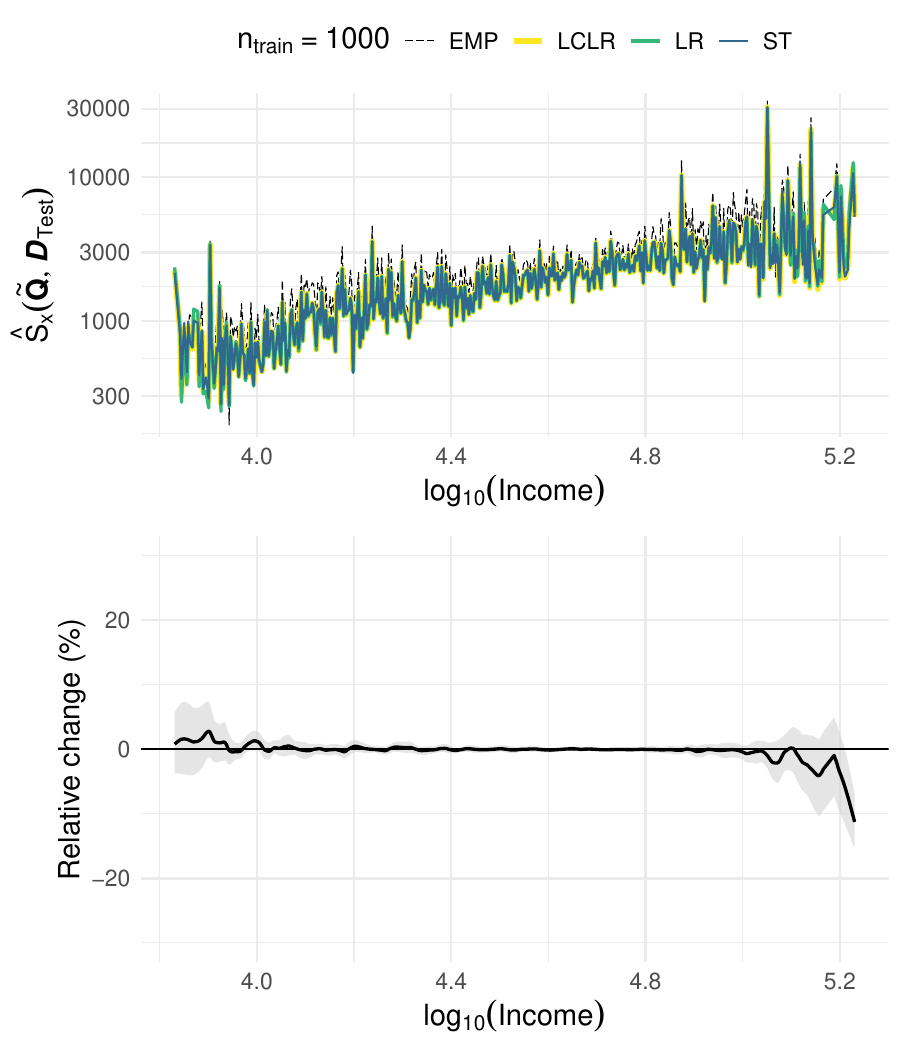}
\end{subfigure}
\caption{CRPS median curves and relative change from LR to LCLR for $n_{\text{train}} \in \{50,200,500,1000 \}$ based on $N = 2000$ random train/test splits of the UK Household Data. The upper panels show the median curves of the CRPS values for the empirical estimate (dotted, black), IDR under ST (dashed, blue), IDR under LR (long-dashed, green) and IDR under LCLR (solid, yellow), using a logarithmic $y$--axis. The curves for the IDR approaches are difficult to distinguish, so we present in the lower panels the corresponding relative change when adding log-concavity to the LR constraint. The median curve of the relative change (thick, black) is shown together with the area between the first and third quartile curves (light gray) of the relative change.}
\label{fig:CRPS_UK}
\end{figure}

For the comparison of the predictive performance, we only consider sample sizes $n_{\text{train}} \in \{ 50,200,500,1000\}$. Therefore, we retain the original $Y$--values instead of using the previous discretization on a grid.
Figure~\ref{fig:CRPS_UK} follows the same structure as Figure~\ref{fig:CRPS_NHANES} and shows the (empirical) score curves. Note that the median CRPS curve for the empirical distribution is close to the other median curves in the boundary region of $\XX$. This similarity, together with the pronounced fluctuations of the median CRPS curves, including high peaks relative to the observed $Y$--values, suggests that no IDR method performs well in the boundary region. The behavior might be due to violations of the order constraints or to the relative sparsity of observations near the boundary, where extreme outliers may occur more frequently and be more severe.
For visualization purposes, the relative change curves are smoothed by locally weighted quadratic regression, as implemented in the \texttt{loess()} function in R, with a span parameter of $0.05$.
The plots indicate that imposing the additional log-concavity constraint still leads to a reduction in the score. While there is also a tendency toward lower scores near the boundary of $\XX$, this effect is less pronounced than in Figure~\ref{fig:CRPS_NHANES}. 

\section*{Supplementary material}
The procedure is implemented in the \texttt{R} package LCLRDistReg and is available in the first author's GitHub repository (\url{https://github.com/philipstange/LCLRDistReg}).

\section*{Acknowledgments}
This work was supported by the Swiss National Science Foundation. Calculations were mostly performed on UBELIX (\url{https://id.unibe.ch/hpc}), the high-performance computing cluster of the University of Bern.

\newpage
\bibliography{reference}
\bibliographystyle{abbrv}

\newpage 

\appendix
\section{Appendix}
\subsection{Computation of the Partial Derivatives of the Loss}
\label{sec:partial.derivatives}
To compute the partial derivatives of $\tilde L$, we first record derivatives of the function $J$ from Remark~\ref{rem:finite.dim.problem} denoted by
\begin{align*}
    J_{ab}(r,s) := \frac{\partial^{a+b}}{\partial^ar\partial^bs}J(r,s) = \int_0^1 (1-\lambda)^a\lambda^b\exp((1-\lambda)r + \lambda s) \ d\lambda, \quad \text{for} \ a,b \in \N_0.
\end{align*}
As noted in \cite{DuembgenMoeschingStraehl2021}, we can utilize the fact that $J(r,s) = J(s,r)=\exp(r)J(0,s-r)$, where
\[
J(0,y) = \begin{cases}
    (\exp(y)-1)/y &, \ \text{if} \ y\neq 0, \\
    1 &, \ \text{if} \ y= 0,
\end{cases}
\]
with partial derivatives
\begin{align*}
    J_{10}(0,y) &= \frac{\exp(y)-1-y}{y^2}, \\
    J_{20}(0,y) &= \frac{2(\exp(y)-1-y - \frac{y^2}{2})}{y^3}, \\
    J_{11}(0,y) &= \frac{y(\exp(y)+1) - 2(\exp(y)-1)}{y^3},
\end{align*}
to calculate the partial derivatives $J_{ab}(r,s) = J_{ba}(s,r) = \exp(r)J_{ab}(0,s-r)$. The displayed fractions are interpreted by continuous extension at zero, meaning $J_{10}(0,0) = 1/2$, $J_{20}(0,0) = 1/3$ and $J_{11}(0,0) = 1/6$.
Note that the integral representation shows that $J_{ab}(r,s)>0$ for all $r,s\in\mathbb R$ and $a,b\in\mathbb N_0$.
Unfortunately, direct evaluation of the displayed fractions is numerically unstable for $|s-r|$ close to $0$. In \cite[Appendix~A.2]{DuembgenMoeschingStraehl2021} the authors give numerically stable approximations with small approximation error for $|s-r|$ close to zero. These approximations are used in the implementation.

The computation of the partial derivatives of $\tilde{L}$ is simplified by the identities 
\begin{align*}
    J(r,s) 
    &= J_{10}(r,s) + J_{01}(r,s) \\
    &= J_{20}(r,s) + J_{02}(r,s) + 2 J_{11}(r,s).
\end{align*}
Let $i \in [\ell]$ be fixed and assume $m_i < M_i$. The first-order partial in \eqref{eq:abbrev.part.deriv.} are given by
\begin{align*}
    \partial^{(1)}_{i,m_i}(\bs \theta) 
    = \ - \overline{w}_{i,m_i} + \exp \left( \theta_{i,m_i} \right) \overline{w}_{i,m_i} \sum_{j = m_i+1}^{M_i} \delta_j J\left( S_{i,j-1}, S_{i,j}\right),
\end{align*}
\begin{align*}
    \partial^{(1)}_{i,j}(\bs \theta) 
    =& \ - \overline{w}_{i,j} + \exp(\theta_{i,m_i}) \overline{w}_{i,m_i} \delta_j \Biggl(  \delta_j J_{01}(S_{i,j-1},S_{i,j}) +  \sum_{k=j+1}^{M_i} \delta_k  J(S_{i,k-1},S_{i,k}) \Biggr),
\end{align*}
for $m_i < j <M_i$, and 
\begin{align*}
    \partial^{(1)}_{i,M_i}(\bs \theta) 
    =& \ - \overline{w}_{i,M_i} + \exp \left( \theta_{i,m_i} \right) \overline{w}_{i,m_i} \delta^2_{M_i} J_{01}(S_{i,M_i-1},S_{i,M_i}).
\end{align*}
The diagonal second-order partial derivatives in \eqref{eq:abbrev.part.deriv.} are given by
\begin{align*}
    \partial^{(2)}_{i,m_i}(\bs \theta) 
    = \exp \left( \theta_{i,m_i} \right) \overline{w}_{i,m_i} \sum_{j = m_i+1}^{M_i} \delta_j J\left( S_{i,j-1}, S_{i,j}\right),
\end{align*}
\begin{align*}
    \partial^{(2)}_{i,j} (\bs \theta) 
    =& \ \exp(\theta_{i,m_i}) \overline{w}_{i,m_i} \delta^2_j \Biggl(  \delta_j J_{02}(S_{i,j-1},S_{i,j}) 
  +  \sum_{k=j+1}^{M_i} \delta_k J(S_{i,k-1},S_{i,k})\Biggr), 
\end{align*}
for $m_i < j < M_i$, and 
\begin{align*}
    \partial^{(2)}_{i,M_i}(\bs \theta) 
    = \exp \left( \theta_{i,m_i} \right) \overline{w}_{i,m_i} \delta^3_{M_i} J_{02}\left( S_{i,M_i-1}, S_{i,M_i}\right).
\end{align*}

\subsection{Bimonotone Regression Algorithm}
\label{sec:BiRegAlg}
For $\ell,m >1$, let $(m_i), (M_i) \in [m]^\ell$ be two nondecreasing vectors with $m_i \leq M_i$ and define the index set $\mathcal{P} := \{ (i,j) \in [\ell] \times [m]: m_i \le j \le M_i\}$.
Let $Y = (y_{ij}) \in \R^{\mathcal{P}}$ be the data matrix and $W = (w_{ij}) \in (0,\infty)^{\mathcal{P}}$ be the weight matrix.

A matrix $X=(x_{ij}) \in \R^{\mathcal{P}}$ is said to be bimonotone if
\begin{align*}
x_{ij} &\le x_{i'j}
    &&\text{for all } i \le i'
    \text{ and }
    \max(m_i,m_{i'}) \le j \le \min(M_i,M_{i'}),\\
x_{ij} &\ge x_{ij'}
    &&\text{for all } i \in [\ell]
    \text{ and }
    m_i \le j \le j' \le M_i.
\end{align*}
A binary matrix $E = (e_{ij}) \in \{0,1\}^{\mathcal{P}}$ with these properties is called a bimonotone binary
matrix.
We seek a bimonotone matrix $X \in \R^\mathcal{P}$, minimizing the weighted least squares criterion
\begin{align}
\label{eq:algorithm_objective}
  f(X) 
  := \sum_{\substack{(i,j) \in \mathcal{P}}} w_{ij}\,(y_{ij} - x_{ij})^{2}
  =  \sum_{i \in [\ell]} \sum_{m_i  \le j \le M_i} w_{ij}\,(y_{ij} - x_{ij})^{2}.
\end{align}
Denote by $\mathbb{K}_\mathcal{P}$ the set of all bimonotone matrices in $\R^{\mathcal{P}}$. Then $K_{\mathcal P}$ is a closed convex cone in $\mathbb R^{\mathcal P}$. Moreover, any $X \in \mathbb{K}_\mathcal{P}$ can be written as
\[
X = a_0 \1_\mathcal{P} + \sum_{E \in \mathcal{E}_\mathcal{P}} \lambda_E E
\]
with coefficients $a_0 \in \R$ and $\lambda_E \geq 0$ for all $E \in  \mathcal{E}_\mathcal{P} := \mathbb{K}_\mathcal{P} \cap \{0, 1\}^\mathcal{P}$. This is a straightforward consequence of \cite[Lemma~3.1]{BeranDuembgen2010}. The algorithm described below can be seen as a generalization of the algorithm in \cite{BeranDuembgen2010} (for the weighted least squares functional) from weight matrices $W$ having support on the whole rectangle $[\ell] \times [m]$ to weight matrices having support only on a subset of the form $\mathcal{P}$.
The algorithm terminates after finitely many steps and returns the solution to \eqref{eq:algorithm_objective}. This follows analogously to the arguments given at the end of \cite[Section~3]{BeranDuembgen2010} with basic procedure 2c.

\subsubsection*{Dynamic Program}
Given $A = (a_{ij}) \in \R^{\mathcal{P}}$, we solve
\begin{align*}
  \min_{E \in \mathcal{E}_\mathcal{P}} \sum_{(i,j) \in \mathcal{P}} a_{ij}\,e_{ij}.
\end{align*}
Define the $(\ell \times (m+1))$ matrix $B$ for each row $i \in [\ell]$ by the 
entries
\[
  b_{i,j} = 
  \begin{cases}
      0 &, \ 1 \leq j \leq m_i, \\
      \sum_{k=m_i}^{j-1} a_{ik} &, \ m_i < j\leq M_i, \\
      \sum_{k=m_i}^{M_i} a_{ik} &, \ M_i < j \leq m+1.
  \end{cases}
\]
Define the $(\ell+1) \times (m+1)$ auxiliary matrix $H = (h_{ij})$ with $h_{\ell+1,j} = 0$ for all $j \in [m+1]$, and fill it by the backward recurrence, for $i = \ell, \ell-1,\ldots,1$:

\begin{itemize}
  \item[1.] (\textit{Right boundary.})
    For $j = M_i + 1, \ldots, m+1$, set
    \[
      h_{i,j} = \min\!\left(
        \sum_{i' = i}^{\ell} b_{i',m+1},\;
        b_{i,m+1} + h_{i+1,j}
      \right).
    \]
  \item[2.] (\textit{Interior columns.})
    For $j = M_i, M_i - 1, \ldots, m_i$, set
    \[
      h_{i,j} = \min\!\left(h_{i,j+1},\; b_{i,j} + h_{i+1,j}\right).
    \]
  \item[3.] (\textit{Left padding.})
    For $j = m_i - 1, \ldots, 1$, set $h_{i,j} = h_{i,m_i}$.
\end{itemize}
Then,
\[
h_{1,1} =  \min_{E \in \mathcal{E}_\mathcal{P}} \sum_{(i,j) \in \mathcal{P}} a_{ij}\,e_{ij}.
\]
An optimal $E\in\mathcal E_{\mathcal P}$ can be recovered using the following algorithm:
\begin{algorithm}[H]
\caption{\textsc{DynamicProgram}$(A)$}
\begin{algorithmic}[1]
  \State $E \leftarrow \mathbf{0}_{\mathcal{P}}$
  \State $i \leftarrow 1$, $j \leftarrow 1$
  \While{$i \le \ell$ \textbf{and} $j \le m$}
    \If{$h_{i,j+1} = h_{i,j}$ \textbf{and} $j \le M_i$}
      \State $e_{i',j} \leftarrow 1$ for all $i' \geq i$ with $(i',j) \in \mathcal{P}$
      \State $j \leftarrow j + 1$
    \Else
      \State $i \leftarrow i + 1$
      \If{$i \le \ell$} 
        \State $j \leftarrow \max(m_i, j)$ 
      \EndIf
    \EndIf
  \EndWhile
  \State \Return $(E,H)$
\end{algorithmic}
\end{algorithm}

\subsubsection*{Improved Isotonic Fit via Modified PAVA}
Given matrices $Y$, $W$ and a bimonotone matrix $X$, the function $\operatorname{ImprovedFit}$
returns the matrix $\hat{X}$ minimizing
\[
  \sum_{(i,j) \in \mathcal{P} }  w_{ij}\,(y_{ij} - \hat{x}_{ij})^{2}
\]
subject to $\hat{x}_{ij} \le \hat{x}_{i'j'}$, whenever $x_{ij} \le x_{i'j'}$ and $(i,j), (i',j') \in \mathcal{P}$.

Every required bimonotonicity comparison for $X$ is therefore inherited by $\hat X$.
The algorithm extracts all admissible entries, meaning all entries indexed by $\mathcal P$, sorts them by the values of $X$, applies the Pool-Adjacent-Violators algorithm (PAVA) and inverts the sorting permutation. For completeness, Algorithm~\ref{alg:ImpFit} gives pseudocode for the PAVA.

\begin{algorithm}[H]
\caption{\textsc{ImprovedFit}$(Y, W, X)$}
\label{alg:ImpFit}
\begin{algorithmic}[1]
  \State Extract $\{(y_s, w_s, x_s)\}_{s=1}^{d}$, the triples $(y_{ij}, w_{ij}, x_{ij})$
         with $d = |\mathcal{P}|$, and sort by $x_s$ in increasing order.
  \State Initialize: $k \leftarrow 1$, $c \leftarrow 0$.
  \While{$c < d$}
    \State $c \leftarrow c + 1$; initialize block with $(w_c, w_c y_c)$
    \While{$c<d$ \textbf{and} $x_{c+1}=x_c$}
      \State  $c \leftarrow c + 1$; add $(w_c, w_c y_c)$ to the current block
    \EndWhile
    \State Push new block onto stack with block mean
           $\bar{y}_k \leftarrow \sum_{\text{block}} w_s y_s \,/\, \sum_{\text{block}} w_s$; $k\gets k+1$
   \While{stack has $k\ge 2$ blocks and $\bar y_{k-1}\ge\bar y_k$}
      \State Merge top two blocks: combine weights and weighted sums, update $\bar y_k$; $k \gets k-1$ 
    \EndWhile
  \EndWhile
  \State Assign each sorted entry its block mean; invert the sorting permutation.
  \State \Return $\hat{X}$ with $\hat{x}_{ij} = $ assigned value
\end{algorithmic}
\end{algorithm}

\subsubsection*{Main Algorithm}
In the following we denote by $\odot$ the \textit{Hadamard product}: $A \odot B := (a_{ij}b_{ij})$ for $A,B \in \R^\mathcal{P}$.

\begin{algorithm}[H]
\caption{\textsc{BimonotoneRegr}$(Y, W)$}
\label{alg:BiMonoReg}
\begin{algorithmic}[1]
  \Require $\ell \times m$ observation matrix $Y$ and weight matrix $W$; Assume  $w_{i,j} > 0$ with entries indexed by $\mathcal{P}$
  \Ensure  Bimonotone matrix $\hat{X}$ minimizing $f$ in \eqref{eq:algorithm_objective}.

  \State Initialize $X$: $x_{ij} \leftarrow \dfrac{\sum_{\mathcal{P}} w_{i'j'}\, y_{i'j'}}
                                           {\sum_{\mathcal{P}} w_{i'j'}}$
         , for $(i,j) \in \mathcal{P}$ 
         \Comment{$x_{ij} \gets \texttt{NA}$, else}
  \State $(E, H) \leftarrow \textsc{DynamicProgram}(W \odot (X - Y))$
  \State $\delta \leftarrow -h_{1,1}$
  \State $f_{\mathrm{old}} \leftarrow +\infty$,\quad
         $f \leftarrow \sum_{\mathcal{P}} w_{ij}(y_{ij} - x_{ij})^2$

  \While{$\delta > 0$ \textbf{and} $f_{\mathrm{old}} > f$}
    \State $f_{\mathrm{old}} \leftarrow f$

    \State $\alpha \leftarrow \dfrac{\delta}{\sum_{\mathcal{P}} e_{ij}w_{ij}}$

    \State $X \leftarrow X + \alpha\, E$

    \State $X \leftarrow \textsc{ImprovedFit}(Y, W, X)$

    \State $f \leftarrow \sum_{\mathcal{P}} w_{ij}(y_{ij} - x_{ij})^2$
    \State $(E, H) \leftarrow \textsc{DynamicProgram}(W \odot (X - Y))$ 
    \State $\delta \leftarrow -h_{1,1}$
  \EndWhile

  \State \Return $X$
\end{algorithmic}
\end{algorithm}
The step size
\[
\alpha = \frac{\sum_{\mathcal{P}} e_{ij} w_{ij}(y_{ij} - x_{ij})}
                 {\sum_{\mathcal{P}} e_{ij} w_{ij}} = \frac{\delta}
                 {\sum_{\mathcal{P}} e_{ij} w_{ij}}
\]
in line~7 is the exact minimizer of $f(X + \alpha E)$ over $\alpha \ge 0$ for $E \in \mathcal{E}_{\mathcal{P}}$ fixed, since $E$ minimizes $\sum_{\mathcal{P}} a_{ij}e_{ij}$ with $A = W \odot (X - Y)$,
so $h_{1,1} = \sum_{\mathcal{P}} e_{ij}w_{ij}(x_{ij}-y_{ij})$.

\subsection{Least Concave Majorants}
\label{sec:LCM}
Given a real vector space $\X$, let $h:\X \to [-\infty,\infty)$ with $\dom(h) := \{ h > -\infty\} \neq \emptyset$ be an arbitrary function that is bounded from above by some affine function $L:\X \to \R$.
\begin{lemma}
    For $\x \in \X$, let 
    \[
    \psi(\x) := \sup \left\{ \sum^m_{i=1} \lambda_i h(\x_i) : m \in \N, \ \lambda_i \geq 0, \ \x_i \in \X, \ \sum^m_{i=1} \lambda_i(\x_i,1) = (\x,1) \right\},
    \]
    with the convention $0\cdot (-\infty) = 0$.
    Then $\psi: \X \to [-\infty, \infty)$ is the smallest concave function such that $\psi \geq h$ and is called the least concave majorant (LCM) of $h$. Moreover, $\psi \leq L$, and $\dom(\psi) = \conv(\dom(h))$.
\end{lemma}
\begin{proof}
    Since $L$ is an affine function, it holds for arbitrary $m \in \N$, $\lambda_1,...,\lambda_m \geq 0$ and $\x_1,...,\x_m$ with $\sum_{i=1}^m \lambda_i(\x_i,1) = (\x,1)$ that
    \[
    \sum_{i=1}^m \lambda_ih(\x_i) \leq \sum_{i=1}^m \lambda_iL(\x_i) = L(\x),
    \]
    so $\psi \leq L$. Considering $m=1$ in the definition of $\psi$ yields that $\psi \geq h$. Moreover, $\psi(\x) > -\infty$ if and only if $\sum^m_{i=1} \lambda_i(\x_i,1) = (\x,1)$ for suitable $m \geq 1$, $\lambda_i \geq 0$ and $\x_i \in \dom(h)$, which is equivalent to $\x$ lying in the convex hull of $\dom(h)$.

    To show that $\psi$ is concave, let $\x = \sum^m_{i=1} \lambda_i \x_i$ and $\y = \sum^n_{j=1} \mu_j \y_j$ with $1 =  \sum^m_{i=1} \lambda_i =  \sum^n_{j=1} \mu_j$, $\lambda_i,\mu_j \geq 0$ and $\x_i,\y_j \in \X$. For $t \in (0,1)$, we can write $(1-t)\x + t\y = \sum_{k=1}^N \gamma_k \z_k$ with $N = m+n$ and 
    \begin{align*}
        (\gamma_k, \z_k) = \begin{cases}
            ((1-t)\lambda_k,\x_k) &, k \leq m, \\
            (t \mu_{k-m},\y_{k-m}) &, k > m.
        \end{cases}
    \end{align*}
    Thus, by definition of $\psi$,
    \begin{align*}
        \psi((1-t)\x + t\y) \geq \sum_{k=1}^N \gamma_kh(\z_k) =(1-t)  \sum_{i=1}^m \lambda_i h(\x_i) + t  \sum_{j=1}^n \mu_j h(\y_j)
    \end{align*}
    and the right hand side can be arbitrarily close to $(1-t) \psi(\x) + t\psi(\y)$.

    To see that $\psi$ is the smallest concave function, let $\phi: \X \to [-\infty,\infty)$ be an arbitrary concave function with $\phi \geq h$. Then for $\x \in \X$,
    \begin{align*}
        \psi(\x) 
        &= \sup \left\{ \sum^m_{i=1} \lambda_i h(\x_i) : m \in \N, \ \lambda_i \geq 0, \ \x_i \in \X, \ \sum^m_{i=1} \lambda_i(\x_i,1) = (\x,1) \right\} \\
        &\leq \sup \left\{ \sum^m_{i=1} \lambda_i \phi(\x_i) : m \in \N, \ \lambda_i \geq 0, \ \x_i \in \X, \ \sum^m_{i=1} \lambda_i(\x_i,1) = (\x,1) \right\} \\
        &= \phi(\x),
    \end{align*}
    by concavity of $\phi$.
\end{proof}

In the following assume that $\X$ is a finite-dimensional vector space. Without loss of generality we may assume that $\X = \R^d$. Recall that a function $f: \R^d \to [-\infty,\infty)$ is coercive, if $f(\x) \to -\infty$ as $\|\x\| \to \infty$ and strongly coercive, if $f(\x)/\| \x\| \to - \infty$ as $\| \x \| \to \infty$.
\begin{lemma}
    Let $\X = \R^d$ and $\psi$ be the LCM of $h$.
    \begin{itemize}
        \item[(a)] It holds that
        \begin{align}
        \label{eq:LCM_fin.dim}
            \psi(\x) 
            = \sup \left\{ \sum^{d+1}_{i=1} \lambda_i h(\x_i) :  \lambda_i \geq 0, \ \x_i \in \X, \ \sum^{d+1}_{i=1} \lambda_i(\x_i,1) = (\x,1) \right\}.
        \end{align}

        \item[(b)] The LCM $\psi$ is coercive if and only if
        \[
        \limsup_{\| \x \| \to \infty}\frac{h(\x)}{\| \x \|} < 0.
        \]
        In the latter case,
        \[
        \limsup_{\| \x \| \to \infty}\frac{h(\x)}{\| \x \|} = \limsup_{\| \x \| \to \infty}\frac{\psi(\x)}{\| \x \|}.
        \]

        \item[(c)] If $h$ is u.s.c. and strongly coercive, then the supremum in \eqref{eq:LCM_fin.dim} is a maximum, and the LCM $\psi$ is also u.s.c.
    \end{itemize}
\end{lemma}
\begin{proof}
    \begin{itemize}
        \item[(a)]
        For fixed $\x \in \R^d$ and $m \in \N$,
        \[
        \psi_m(\x) := \sup \left\{ \sum^m_{i=1} \lambda_i h(\x_i) :  \lambda_i \geq 0, \ \x_i \in \X, \ \sum^m_{i=1} \lambda_i(\x_i,1) = (\x,1) \right\}
        \]
        is isotonic in $m$, so it suffices to show that $\psi_m(\x) \leq \psi_{d+1}(\x)$ for any fixed $m \geq d+2$. To this end, note that for fixed $\x_1,\ldots,\x_m \in \R^d$ and $\x \in \conv(\x_1,\ldots,\x_m)$, 
        \[
        C_m := \left\{  \bs{\lambda} \in [0,\infty)^m : \sum_{i=1}^m \lambda_i(\x_i,1) = (\x,1) \right\}
        \]
        is a compact convex subset of $\R^m$. Hence, it is the convex hull of its extremal points. In particular, since $\bs{\lambda} \mapsto \sum^{m}_{i=1} \lambda_i h(\x_i)$ is linear,
        \[
        \max_{\bs{\lambda} \in C_m} \sum^{m}_{i=1} \lambda_i h(\x_i) = \max_{\bs{\lambda} \in \text{extr}(C_m)} \sum^{m}_{i=1} \lambda_i h(\x_i).
        \]
        Let $J(\bs{\lambda}) := \{i \in [m] : \lambda_i > 0 \}$. If we can show that $| J(\bs{\lambda}) | \leq d+1$ for any extremal point $\bs{\lambda}$ of $C_m$, then
        \[
        \max_{\bs{\lambda} \in \text{extr}(C_m)} \sum^{m}_{i=1} \lambda_i h(\x_i) \leq \psi_{d+1}(\x),
        \]
        and this entails that $\psi_m \leq \psi_{d+1}$. To prove the bound on $| J(\bs{\lambda}) |$, assume that $\bs{\lambda}$ is an extremal point of $C_m$, but $| J(\bs{\lambda}) | > d+1$. Then the vectors $ (\x_i,1), i \in J(\bs{\lambda}),$ are linearly dependent, so there exists a nonzero tuple $\bs{\gamma} \in \R^m$ with $\gamma_i = 0$ for $i \not \in J(\bs{\lambda})$, such that $\sum_{i=1}^m \gamma_i(\x_i,1) = (\bs{0},0)$. In particular, for sufficiently small $\varepsilon > 0$, $\bs{\lambda} \pm \varepsilon \bs{\gamma} \in C_m$ and $\bs{\lambda}$ is the average of these two vectors, so it cannot be an extremal point of $C_m$.

        \item[(b)] Suppose first that $\limsup_{\| \x \| \to \infty} h(\x)/\| \x \| \geq 0$. Then there exists a sequence $(\x_k)_{k \in \N}$ in $\R^d \setminus \{ \bs{0}\}$ such that $\lim_{k \to \infty} \| \x_k \| = \infty$ and $\liminf _{k \to \infty }h(\x_k)/\| \x_k \| \geq 0$. With the unit vectors $\bs{u}_k := \| \x_k \|^{-1}\x_k$, concavity of $\psi$ and $\psi \geq h$ imply that for any fixed $r>0$,
        \begin{align*}
            \sup_{\| \bs{u} \| = 1} \psi(r \bs{u}) 
            &\geq \liminf_{k \to \infty} \psi(r \bs{u}_k) \\
            & \geq \liminf_{k \to \infty} \left( \left( 1-\frac{r}{\| \x_k\|}\right)h(\bs{0}) + \frac{r}{\| \x_k\|} h(\x_k)\right) \\
            &\geq h(\bs{0}) + 0,
        \end{align*}
        so $\psi$ is not coercive. 

        Now suppose that $\gamma_* := \limsup_{\| \x \| \to \infty} h(\x)/\| \x \| < 0$. Note that $\gamma_* = \lim_{r \to \infty} \gamma(r)$, where
        \[
        \gamma(r) := \sup \left\{ \frac{h(\x)}{\| \x \|} : \| \x \| > r \right\}
        \]
        is non-increasing in $r \geq 0$. For arbitrary $\x \in \R^d$ and $\varepsilon \in (0,1)$ any representation $\x = \sum_{i=1}^{d+1} \lambda_i \x_i$ with $\lambda_i \geq 0$, $\x_i \in \R^d$ and $\sum_{i=1}^{d+1} \lambda_i = 1$ satisfies 
        \[
        \| \x \| \leq \varepsilon\| \x \| + \sum_{i=1}^{d+1} \1_{\left[ \| \x_i \| >\varepsilon \| \x \| \right]} \lambda_i \| \x_i \|,
        \]
        so 
        \[
        \sum_{i=1}^{d+1} \1_{\left[ \| \x_i \| >\varepsilon \| \x \| \right]} \lambda_i \| \x_i \| \geq (1-\varepsilon) \| \x \|.
        \]
        Consequently, for $\| x\|$ large enough,
        \begin{align*}
            \sum_{i=1}^{d+1} \lambda_i h(\x_i) 
            &\leq \max(0,\sup(h)) + \sum_{i=1}^{d+1} \1_{\left[ \| \x_i \| >\varepsilon \| \x \| \right]} \lambda_i h(\x_i) \\
            &\leq \max(0,\sup(h)) + (1-\varepsilon) \| \x \| \gamma(\varepsilon \|\x\|), 
        \end{align*}
        whence
        \[
        \frac{h(\x)}{\| \x \|} \leq \frac{\psi(\x)}{\| \x \|} \leq \frac{\max (h)}{\| \x \|} + (1-\varepsilon) \gamma(\varepsilon \|\x\|)
        \]
        and the right hand side converges to $(1-\varepsilon)\gamma_*$ as $\| \x \| \to \infty$. 

        \item[(c)] Let $(\x^{(k)})_{k \in \N}$ be a sequence in $\dom(\psi)$ such that 
        \[
        \x = \lim_{k \to \infty} \x^{(k)} \in \R^d \quad \text{and} \quad \psi_* = \lim_{k \to \infty} \psi(\x^{(k)}) \in \R.
        \]
        It suffices to show that $\psi_* \leq \sum_{i=1}^m \lambda_i h(\x_i)$ for some $m \leq d+1$ and $\lambda_i \geq 0$, $\x_i \in \R^d$ such that $(\x,1) = \sum_{i=1}^m \lambda_i(\x_i,1)$. 
        For $k \in \N$, let $(\x^{(k)},1) = \sum_{i=1}^{d+1} \lambda^{(k)}_i(\x^{(k)}_i,1)$ with $\lambda^{(k)}_i \geq 0$ and $\x^{(k)}_i \in \dom(h)$ such that
        \[
        \sum_{i=1}^{d+1} \lambda_i^{(k)} h(\x^{(k)}_i) \geq \psi(\x^{(k)}) - \frac{1}{k}.
        \]
        We may assume without loss of generality that $\| \x^{(k)}_i\|$ is isotonic in $i$. By compactness, we may even assume that for each $i \in [ d+1]$, as $k \to \infty$,
        \[
        \lambda_i^{(k)} \to \lambda_i \geq 0
        \]
        and
        \[
        \begin{cases}
            \x^{(k)}_i \to \x_i \in \R^d &, \ i \leq m, \\
            \| \x^{(k)}_i\| \to \infty &, \ m < i \leq d+1.
        \end{cases}
        \]
        If $m = d+1$, then 
        \[
        \psi_* =  \limsup_{k \to \infty} \sum_{i=1}^{d+1} \lambda_i^{(k)} h(\x^{(k)}_i) \leq \sum_{i=1}^{d+1} \lambda_i h(\x_i)
        \]
        by the upper semicontinuity of $h$. If $m < d+1$, then as $k \to \infty$,
        \[
        \gamma_k := \sup \left\{ \frac{h(\x)}{\| \x\|} : \| \x \| \geq \| \x_{m+1}^{(k)} \| \right\} \to - \infty
        \]
        and by upper semicontinuity of $h$,
        \begin{align*}
            \psi_* 
            &=\lim_{k \to \infty} \sum_{i=1}^{d+1} \lambda_i^{(k)} h(\x^{(k)}_i) \\
            &\leq \liminf_{k \to \infty} \left( \sum_{i=1}^{m} \lambda_i^{(k)} h(\x^{(k)}_i) + \gamma_k\sum_{i=m+1}^{d+1} \lambda_i^{(k)} \| \x^{(k)}_i \| \right) \\
            &\leq \limsup_{k \to \infty} \sum_{i=1}^{m} \lambda_i^{(k)} h(\x^{(k)}_i) - \limsup_{k \to \infty}|\gamma_k|\sum_{i=m+1}^{d+1} \lambda_i^{(k)} \| \x^{(k)}_i \|  \\
            &\leq \sum_{i=1}^{m} \lambda_i h(\x_i) - \limsup_{k \to \infty}|\gamma_k|\sum_{i=m+1}^{d+1} \lambda_i^{(k)} \| \x^{(k)}_i \|,
        \end{align*}
        so 
        \[
        \psi_* \leq \sum_{i=1}^{m} \lambda_i h(\x_i) \quad \text{and} \quad \lim_{k \to \infty} \sum_{i=m+1}^{d+1} \lambda_i^{(k)} \| \x^{(k)}_i \| = 0.
        \]
        In particular, $\lambda_i = 0$ for $m < i \leq d+1$, whence $\sum_{i=1}^m\lambda_i(\x_i,1) =(\x,1)$. 
    \end{itemize}
\end{proof}

\begin{remark}
    \label{rem:LCM.derivatives}
    Recall that a function $f: \R \to [-\infty,\infty)$ is concave and u.s.c. if and only if $\dom(f)$ is an interval, and if there exists a non-increasing function $f':\R \to \widebar{\R}$ such that $f'$ is real-valued on the interior of $\dom(f)$ and
    \[
    f(b) - f(a) = \int_a^b f'(x) \, dx
    \]
    for arbitrary $a < b$ with at least one in $\dom(f)$. In particular, $f'(x) = \infty$ for $x < \dom(f)$, $f'(x) = -\infty$ for $x > \dom(f)$, and for any $x \in \dom(f)$,
    \[
    \lim_{y \to x\pm} \frac{f(y) - f(x)}{y-x} = f'(x\pm) \in \widebar{\R}.
    \]
    Moreover, the following are equivalent for concave and u.s.c. functions $f,g: \R \to [-\infty,\infty)$ with non-empty domains:
    \begin{itemize}
        \item[(i)] $g-f$ is isotonic on $\dom(f) \cup \dom(g)$. 
        \item[(ii)] $f'(x) \leq g'(x)$ for all but at most countably many $x \in \R$.
        \item[(iii)] $f'(x \pm) \leq g'(x\pm)$ for all $x \in \R$.
    \end{itemize}
\end{remark}

\begin{lemma}
    \label{lem:LCM_1d}
    Let $h: \R \to [-\infty, \infty)$ be u.s.c. and strongly coercive with $\dom(h) \neq \emptyset$. Then its LCM $\psi$ is also u.s.c. and strongly coercive, and it is given by
    \[
    \psi(x) = \max \left( \{ h(x)\} \cup \left\{ \frac{b-x}{b-a} h(a) + \frac{x-a}{b-a}h(b) : a<x<b \right\}\right)
    \]
    with $\dom(\psi) = \conv(\dom(h))$. Moreover, for $x \in \dom(\psi)$,
    \[
    \psi'(x+) = \min_{a \in \dom(h): a \leq x} \sup_{b > x} \frac{h(b) - h(a)}{b-a} \quad \text{and} 
    \quad 
    \psi'(x-) = \max_{b \in \dom(h): b \geq x} \inf_{a < x} \frac{h(b) - h(a)}{b-a}.
    \]
\end{lemma}
\begin{proof}
    The first part already follows from the previous lemma and for symmetry reasons we only prove the claim for $\psi'(x+)$.

    Suppose that $x = \max (\dom(\psi))$. Then $\psi'(x+) = -\infty$ and the claim follows by $(h(b) - h(a))/(b-a) = -\infty$ for any $a \in \dom (h)$ with $a \leq x$ and $b > x$.

    Suppose that $x < \sup( \dom(\psi))$ and $\psi(x) = h(x)$. Concavity of $\psi$ and $\psi \geq h$ lead to
    \[
    \psi'(x+) = \sup_{b > x} \frac{\psi(b) - \psi(x)}{b-x} \geq \sup_{b > x} \frac{h(b) - h(x)}{b-x} =: \gamma.
    \]
    But the previous inequality is an equality, because $\gamma < \psi'(x+)$ would imply that
    \[
    \tilde \psi(y) := \begin{cases}
        \psi(y) &, \ y \leq x, \\
        h(x) + \gamma(y-x) &, \ y > x,
    \end{cases}
    \]
    is a concave majorant of $h$ with $\tilde \psi \leq \psi$ and strict inequality for some $y > x$. The claim follows now by the fact that for $a \in \dom(h)$ with $a < x$,
    \begin{align*}
        \sup_{b > x} \frac{h(b) - h(a)}{b-a}
        &= \sup_{b > x} \left( \frac{h(b) - h(x)}{b-a} + \frac{h(x) - h(a)}{b-a}\right) \\
        &\geq \sup_{b > x} \left( \frac{h(b) - h(x)}{b-a} + \frac{\psi(x) - \psi(a)}{b-a}\right) \\
        &\geq \sup_{b > x} \left( \frac{b-x}{b-a}\frac{h(b) - h(x)}{b-x} + \frac{x-a}{b-a} \psi'(x+)\right) \\
        &\geq \sup_{b>x} \min \left(\frac{h(b) - h(x)}{b-x}, \psi'(x+) \right) \\
        &= \psi'(x+).
    \end{align*}

    Finally, suppose that $x \in \dom(\psi)$ and $\psi(x) > h(x)$. The formula for $\psi$ implies that for suitable $a,b \in \dom(h)$ with $a < b$,
    \[
    \psi(x) = \frac{b-x}{b-a}h(a) + \frac{x-a}{b-a}h(b) \leq \frac{b-x}{b-a}\psi(a) + \frac{x-a}{b-a}\psi(b) \leq \psi(x),
    \]
    since $\psi \geq h$ and $\psi$ is concave. Hence $\psi(a) = h(a)$, $\psi(b) = h(b)$, and $\psi$ is affine on $[a,b]$ with slope
    \[
    \psi'(x+) = \frac{h(b) - h(a)}{b-a}.
    \]
    On the one hand, for arbitrary $b' > x$,
    \begin{align*}
        \psi(x) 
        &= h(a) + \psi'(x+)(x-a) \\
        &\geq \frac{b'-x}{b'-a} h(a) + \frac{x-a}{b'-a} h(b') \\
        &= h(a) + \frac{h(b') - h(a)}{b'-a}(x-a)
    \end{align*}
    with equality if $b'=b$, whence
    \[
    \psi'(x+) = \sup_{b' > x} \frac{h(b') - h(a)}{b'-a}.
    \]
    On the other hand, for arbitrary $a' \in \dom(h)$ with $a' \leq x$,
    \begin{align*}
        \psi(x) 
        &= h(b) - \psi'(x+)(b-x) \\
        &\geq \frac{b-x}{b-a'} h(a') + \frac{x-a'}{b-a'} h(b) \\
        &= h(b) - \frac{h(b) - h(a')}{b-a'}(b-x),
    \end{align*}
    whence 
    \[
    \psi'(x+) \leq \frac{h(b) - h(a')}{b-a'} \leq \sup_{b'>x}\frac{h(b') - h(a')}{b'-a'}
    \]
    with equality in case of $a' = a$.
\end{proof}


\end{document}